\documentclass[reqno,11pt]{amsart}
\usepackage{amsmath,amssymb,mathrsfs,amsthm}
\usepackage[margin=1.35in]{geometry}
\usepackage[colorlinks=true,linkcolor=blue,citecolor=blue,urlcolor=blue]{hyperref}
\usepackage{tikz}
\usepackage{tikz-3dplot}
\usepackage{float}

\numberwithin{equation}{section}
\theoremstyle{plain} 
\newtheorem{theorem}{Theorem}[section]
\newtheorem*{theorem*}{Theorem}
\newtheorem{proposition}[theorem]{Proposition}
\newtheorem{lemma}[theorem]{Lemma}

\newtheorem{corollary}[theorem]{Corollary}

\newtheorem{definition}[theorem]{Definition}

\title[Nondegeneracy for double crown solution]{Nondegeneracy for double-crown nodal solution of Yamabe equation}
\author{Zheyu Liu}
\address{State Key Laboratory of Mathematical Sciences, Academy of Mathematics and Systems Science, Chinese Academy of Sciences, Beijing 100190, China.}

\email{liuzheyu@amss.ac.cn}
\author{Liming Sun}
\email{lmsun@amss.ac.cn}
\date{\today}
\keywords{Yamabe problem, Entire solutions, nondegeneracy}
\subjclass[2020]{35J60, 35B25, 35J15}

\begin{document}
\begin{abstract}
For the double-crown nodal solution of Yamabe equation constructed by Medina-Musso and Li-Sun, we prove the nondegeneracy for both of them when the dimension $n \geq 4$.  The result answers an open problem of Medina-Musso. We establish a uniform invertibility of linearize operator, and reduce the problem to 
a finite dimensional space spanned by local kernels.  Via cyclic Fourier transform, the nondegeneracy is proved through the invertibility of Fourier frequency matrix. The method here could also give a proof for the crown solution constructed by 
del Pino-Musso-Pacard-Pistoia.
\end{abstract}
\maketitle

\tableofcontents

\section{Introduction}\label{sec:configurations}
\subsection{Motivations}
Consider the problem
\begin{equation}\label{main-Yamabe}
    -\Delta u=\gamma_n|u|^{p-1}u\quad \text{in}\quad \mathbb{R}^n
\end{equation}
where $n\geq3$, $p:=\frac{n+2}{n-2}$, $\gamma_n:=\frac{n(n-2)}4$ and 
\[u \in D^{1,2}(\mathbb{R}^n)=\{u\in L^{p+1} (\mathbb{R}^n):\nabla u\in L^2(\mathbb{R}^n)\}.\]

When $u>0$, problem \eqref{main-Yamabe} arises in the classical Yamabe problem or extremal equation for Sobolev inequality. The positive solutions to \eqref{main-Yamabe} are well understood, thanks to classical works by Aubin, Talenti and Caffarelli–Gidas–Spruck (see \cite{AUBIN1976,CGS1989,TALENTI1976}), in which they prove that all positive solutions can be written as 
\begin{align}\label{def:U}
    U_{\mu,\xi}(y)=\left(\frac{2\mu}{\mu^2+|y-\xi|^2}\right)^{\frac{n-2}2}.
\end{align}
These functions are called \textit{Aubin-Talenti bubbles}. Denote $U := U_{1,0}$ for short.

In the study of  energy-critical focusing nonlinear wave/Schrödinger equation, the solution of problem \eqref{main-Yamabe} serves as the steady state of them. To obtain a complete description of these stationary states, it is necessary to study sign-changing, or nodal, solutions of the Yamabe equation as well as positive ones.

In contrast to the positive solutions, much less is known about sign-changing solutions. In 1986, Ding established the existence of such solutions invariant under $O(2)\times O(n-2)$ using the Ljusternik-Schnirelman category method in \cite{DING1986}, but the work did not present any further information on the solution.

Since 2010, several semi-explicit nodal solutions have been constructed. del Pino-Musso-Pacard-Pistoia \cite{DELPINO10} build many nodal solutions on $\mathbb{S}^n$ which exhibit concentration patterns of their energy densities along special manifolds of $S^n$. By stereographic projection,  \cite{DELPINO10} yields many solutions on $\mathbb{R}^n$. The construction does not include the 3-dimensional case. In a subsequent paper \cite{DELPINO2011}, they focus on a particular case which concentrates on a great circle. Their ansatzes consist of the standard bubble $U$ (cf.\,\eqref{def:U}) surrounded by sufficiently large $k$ negative scaled copies of $U$ arranged along the vertices of a $k$-regular polygon in $x_1x_2$-plane.
As $k\to \infty$, the nodal solution concentrates at the unit circle in $x_1x_2$-plane.  It is called \textit{crown solution} in \cite{DELPINO2011}. It adopts the inner-outer gluing method and is able to cover the 3-dimensional case. Musso-Wei \cite{MUSSO15} show that the crown solution is non-degenerate in the sense of Duychaerts-Kenig-Merle (see \cite{Duy16}). Such three dimensional crown solution plays an important role in the Brezis-Nirenberg problem (see \cite{sun2025brezis,sun2025small}).

Now we introduce the notation for rank and nondegeneracy. By a straightforward calculation, we see that equation \eqref{main-Yamabe} is invariant under the Kelvin transform. Generally, the equation is invariant under the so-called M\"obius group. M\"obius group $\text{Mob}(n)$ also known as the conformal group, is generated by the following transformations:
\begin{itemize}
    \item translation, $x\to x+a,\text{ where } a\in \mathbb{R}^n$;
    \item scaling, $x\to \lambda x,\text{ where } \lambda\in\mathbb R^+$;
    \item inversion (with respect to the unit ball), $x\to x/|x|^2$ ;
    \item orthogonal transformation, $x\to Ox,\text{ where } O\in \mathbb{O}(n)$ the orthogonal group.
\end{itemize}
Also recall that the M\"obius group $\text{Mob}(n)$, has the dimension of $\frac12(n+1)(n+2)$. 

For any $\Phi\in \text{Mob}(n)$, if $u\in \mathcal{D}^{1,2}(\mathbb{R}^n)$ solves the equation, then $\Phi_*u$ also solves the equation, where $\Phi_* u$ is defined as
\[\Phi_*u=|\det D\Phi|^{\frac{n-2}{2n}}u\circ \Phi.\]
Differentiating this  family of solutions near $u$ with respect to each parameter, we obtain the basis for the tangent space
\begin{equation*}
T_u(\text{Orb}_u(\text{Mob}(n)))=
\text{span}\left\{
\begin{aligned}
    &(2-n)x_ju+|x|^2\partial_ju-2x_jx\cdot \nabla u,\ \partial_ju,\ 1\leq j\leq n\\
    & x_i\partial_ju-x_j\partial_iu,\ 1\leq i<j\leq n,\ \frac{n-2}2u+x\cdot\nabla u
\end{aligned}
\right\}.
\end{equation*}
Here the basis vectors are obtained by differentiating the action of
one-parameter families of M\"obius transformations on $u$, corresponding
to conjugate translations, translations, rotations, and scaling,
respectively. A conjugate translation is a translation conjugated by
the Kelvin transformation.

Naturally, $T_u(\text{Orb}_u(\text{Mob}(n)))\subset \ker L_u$, where
$L_u\psi:=\Delta\psi+p\gamma_n|u|^{p-1}\psi$ is the linearized operator at $u$ and
\begin{align*}
\ker L_u:=\{\psi\in D^{1,2}(\mathbb{R}^n): L_u \psi=0\}.
\end{align*}
\begin{definition}
    For a solution $u$, if 
    \begin{align*}
        \mathbf{Rank}(u):=\dim T_u(\mathbf{Orb}_u(\mathbf{Mob}(n)))=\frac{(n+1)(n+2)}2,
    \end{align*}
then it is said to be \textit{of maximal rank}. If $\ker L_u=T_u(\mathbf{Orb}_u(\mathbf{Mob}(n)))$, then $u$ is said to be \textit{non-degenerate} in the sense of Duychaerts-Kenig-Merle.
\end{definition}

The crown solution does not have maximal rank. Two subsequent works find the maximal-rank nodal solutions.  The first one is Medina-Musso-Wei \cite{MEDINA2019}, which uses the ansatzes with the configuration of grids on $S^1\times S^1$ . Such solution has maximal rank in $\mathbb{R}^4$. 
The second one is by Medina-Musso \cite{medina-musso}. They place satellite bubbles on two $k$-regular polygons, one is above $x_1x_2$-plane and the other one is below.  Such is solution is maximal rank in $\mathbb R^3$, however, its nondegeneracy remains open. 

Li and Sun construct two types of nodal solutions by placing satellite bubbles on two regular polygons in the $x_1x_2$-plane, with the vertices of the two polygons either aligned or staggered. Via conformal mappings, these two types of nodal solutions exhibit conformal ``leap frogging" phenomenon. The aligned one is conformally equivalent to the one constructed by Medina-Musso. The stagger one is new. Since both of these two types of solutions have two crowns, we will call them \textit{double-crown nodal solution}.

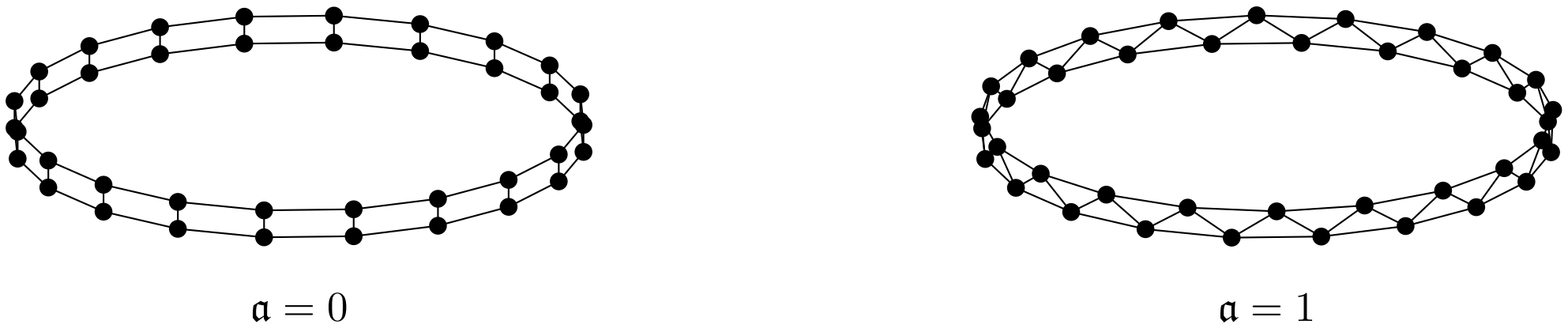
\begin{figure}[ht]
  \centering
  \tdplotsetmaincoords{70}{25}

  \begin{minipage}{0.45\textwidth}
    \centering
    \begin{tikzpicture}[tdplot_main_coords, scale=1.6]
      \def\R{1.5}
      \def\hght{0.15} 

      \draw
        ({\R*cos(0)},{\R*sin(0)},0)
        \foreach \k in {1,...,19} {
          -- ({\R*cos(360*\k/20)},{\R*sin(360*\k/20)},0)
        }
        -- cycle;

      \foreach \k in {0,...,19} {
        \pgfmathsetmacro{\ang}{360*\k/20}
        \draw
          ({\R*cos(\ang)},{\R*sin(\ang)},0)
          --
          ({\R*cos(\ang)},{\R*sin(\ang)},\hght);
      }

      \draw
        ({\R*cos(0)},{\R*sin(0)},\hght)
        \foreach \k in {1,...,19} {
          -- ({\R*cos(360*\k/20)},{\R*sin(360*\k/20)},\hght)
        }
        -- cycle;

      \foreach \k in {0,...,19} {
        \pgfmathsetmacro{\ang}{360*\k/20}
        \filldraw[black] ({\R*cos(\ang)},{\R*sin(\ang)},0) circle (1.2pt);
        \filldraw[black] ({\R*cos(\ang)},{\R*sin(\ang)},\hght) circle (1.2pt);
      }
    \end{tikzpicture}

    \par\vspace{1ex}
    {\small  $\mathfrak a=0$}
  \end{minipage}
  \hfill
  \begin{minipage}{0.45\textwidth}
    \centering
    \begin{tikzpicture}[tdplot_main_coords, scale=1.6]
      \def\R{1.5}
      \def\hght{0.15} 

      \draw
        ({\R*cos(0)},{\R*sin(0)},0)
        \foreach \k in {1,...,19} {
          -- ({\R*cos(360*\k/20)},{\R*sin(360*\k/20)},0)
        }
        -- cycle;

      \foreach \k in {0,...,19} {
        \pgfmathsetmacro{\angB}{360*\k/20}
        \pgfmathsetmacro{\angT}{360*(\k+0.5)/20}
        \pgfmathtruncatemacro{\prev}{mod(\k+19,20)}
        \pgfmathsetmacro{\angTprev}{360*(\prev+0.5)/20}

        \draw
          ({\R*cos(\angB)},{\R*sin(\angB)},0)
          --
          ({\R*cos(\angTprev)},{\R*sin(\angTprev)},\hght);

        \draw
          ({\R*cos(\angB)},{\R*sin(\angB)},0)
          --
          ({\R*cos(\angT)},{\R*sin(\angT)},\hght);
      }

      \draw
        ({\R*cos(360*0.5/20)},{\R*sin(360*0.5/20)},\hght)
        \foreach \k in {1,...,19} {
          -- ({\R*cos(360*(\k+0.5)/20)},{\R*sin(360*(\k+0.5)/20)},\hght)
        }
        -- cycle;

      \foreach \k in {0,...,19} {
        \pgfmathsetmacro{\angB}{360*\k/20}
        \pgfmathsetmacro{\angT}{360*(\k+0.5)/20}
        \filldraw[black] ({\R*cos(\angB)},{\R*sin(\angB)},0) circle (1.2pt);
        \filldraw[black] ({\R*cos(\angT)},{\R*sin(\angT)},\hght) circle (1.2pt);
      }
    \end{tikzpicture}

    \par\vspace{1ex}
    {\small $\mathfrak a=1$}
  \end{minipage}
\par\vspace{2ex}
\caption{The configurations of two types of double-crown solution.}
\label{figconfig}
\end{figure}

 Let us discribe these two types of solutions more precisely. We index each
satellite bubble by $(\mathsf{j},\sigma)$, where the sans-serif index $\mathsf{j}\in\{1,\ldots,k\}$
gives the position on the polygon and $\sigma\in\{+1,-1\}$ denotes the upper or lower ring, respectively. The type is $\mathfrak a\in\{0,1\}$, with $\mathfrak a=0$ for the aligned configuration and
$\mathfrak a=1$ for the staggered configuration. Their ansatz is
\begin{align}\label{medina-1}
    u_{*,k}=U-\sum_{\mathsf{j}=1}^k\sum_{\sigma\in\{\pm 1\}}U_{\mathsf{j},\sigma}.
\end{align}
where $U_{\mathsf{j},\sigma}(x)=\mu^{-(n-2)/2}U((x-\xi_{\mathsf{j},\sigma})/\mu)$ and
\begin{equation}\label{eq:double-centers}
\begin{split}
\xi_{\mathsf{j},\sigma}=(r e^{i\theta_{\mathsf{j},\sigma}},\sigma\tau,0),\qquad
\theta_{\mathsf{j},+}=\frac{2\pi(\mathsf{j}-1)}k,\qquad \theta_{\mathsf{j},-}=\frac{2\pi(\mathsf{j}-1+\mathfrak a/2)}k,
\end{split}
\end{equation}
Here $\mu,r,\tau$ are positive numbers, whose dependence on $\mathfrak a$ is implicit. In the following, we will omit the type $\mathfrak a$ if the argument applies to both. See figure \ref{figconfig} for illustration. 

The construction in Medina-Musso and Li-Sun gives the existence of $\mu,r, \tau$ satisfying $\mu^2+r^2+\tau^2 = 1$ and nonlinear correction $\tilde \phi_k$ such that $ u_k = u_{*,k} + \tilde \phi_k$ is an exact solution of the Yamabe equation. Moreover,
\[\mu\asymp k^{-2},\qquad \tau\asymp k^{-(n-3)/(n-1)}.\]

We are interested in the nondegeneracy of these double-crown nodal solutions.
Nondegeneracy is a key ingredient in gluing constructions that use entire
solutions as building blocks, as illustrated by recent applications of
crown solutions to the Brezis--Nirenberg problem
\cite{sun2025brezis,sun2025small}. It also plays an important role in
the study of the associated evolution equations. In particular,
Duyckaerts, Kenig, and Merle \cite{Duy16} establish a rigidity theorem
for solutions of the energy-critical focusing nonlinear wave equation
with the compactness property under a nondegeneracy assumption on
the associated stationary solution.

We use $L_k = L_{u_k}$ denote the linearized operator of $u_k$, and $\ker L_k$ is the kernel of this linearized operator.
Let us introduce the following $4n-2$ functions. The left column explains the conformal transformations to differentiate. \begin{align*}
    \text{dilation} &:\quad z_0 (x) = \tfrac{n - 2}{2} u_k (x) + \nabla u_k (x) \cdot x
\\
    \text{translation on } x_\alpha &:\quad z_\alpha (x) = \partial_{x_\alpha} u_k(x),\quad \text{for } \alpha =1,\cdots, n
\\
   \text{conjugate translation on } x_1 &:\quad z_{n + 1}(x) = - 2 x_1 z_0 (x) + |x|^2 z_1 (x),
\\
   \text{conjugate translation on } x_2 &:\quad z_{n + 2}(x) = - 2 x_2 z_0(x) + |x|^2 z_2(x),
\\
    {\text{conjugate translation on } x_3}
    &:\quad z_{n + 3}(x)=-2x_3z_0(x)+|x|^2z_3(x),
\\
    \text{rotation on }x_1x_\alpha &:\quad z_{n + \alpha + 2}(x) = - x_\alpha z_1 (x) + x_1 z_\alpha (x),
\\
     \text{rotation on }x_2x_\beta &:\quad z_{2n + \beta}(x) = -x_\beta z_2(x) + x_2 z_\beta (x),
\\
    \text{rotation on } x_3x_\beta
    &:\quad z_{3n+\beta-3}(x)=-x_\beta z_3(x)+x_3z_\beta(x).
\end{align*}
The index ranges are $2\leq\alpha\leq n$ for $x_1x_\alpha$, $3\leq\beta\leq n$ for $x_2x_\beta$, and
$4\leq\beta\leq n$ for $x_3x_\beta$.

Let $\mathscr Z$ be the geometric kernel space
\begin{equation*}
\mathscr Z=\operatorname{span}_{\mathbb C}\{z_0,\ldots,z_{4n-3}\}.
\end{equation*}
Differentiation of the conformal action gives $\mathscr Z\subset\ker L_k$. The fields are independent for
sufficiently large $k$ by Lemmas~\ref{lem:central-coefficient-isomorphism} and
\ref{lem:geometric-kernel-projections}. The resulting dimension $4n-2$ agrees with the conformal rank in
\cite[Theorem~2]{li-sun}, so these fields span the full conformal tangent space. Here is main result of this paper.

\begin{theorem}\label{thm:double-main}
For either type and every $n\geq4$, there is $k_0(n)$ such that for $k\geq k_0(n)$,
\begin{equation*}
\ker L_k=\mathscr Z=\operatorname{span}_{\mathbb C}\{z_0,\ldots,z_{4n-3}\}.
\end{equation*}
\end{theorem}

Due to the length of this paper, we will deal with the case $n = 3$ in the forthcoming paper \cite{liu-sun-3}. 

In addition to the crown solutions discussed above, other families of nodal solutions to \eqref{main-Yamabe} have been obtained through variational methods and symmetry reductions on the round sphere $\mathbb{S}^n$.
For instance, Clapp--Pistoia--Weth \cite{Clapp2019} constructed solutions in suitable equivariant classes for every $n\geq3$ and established explicit upper bounds for the least energy among nodal solutions.
Fern'andez--Petean \cite{FernandezPetean2020} constructed isoparametric solutions whose nodal sets on $\mathbb{S}^n$ consist of a prescribed number of connected isoparametric hypersurfaces.
More recently, Neves--Pistoia \cite{NevesPistoia2026} studied the nondegeneracy of a particular symmetric isoparametric solution with exactly two nodal domains.
They proved its nondegeneracy in the sense of Duyckaerts--Kenig--Merle in all sufficiently large odd dimensions.
Their proof uses separation of variables and a detailed analysis of the resulting singular ordinary differential equations.

\subsection{Sketch of proof and organization of this paper}
\label{sec:proof-sketch}

Our proof uses the cyclic symmetry of the double-crown solutions to reduce
the interaction matrix to Fourier blocks, following the approach of Musso
and Wei \cite{MUSSO15} for the single-crown solution. Double-crown solution has exchange symmetry and creates new difficulty. However, the crucial estimates related to Green function and interaction matrix developed here are genuinely new. It could give a proof for the single-crown problem.

We use $Z_{\alpha l }$, where $0\leq \alpha \leq n$ and $0\leq l\leq 2k$, to denote the kernels of central bubbles and satellites.  We will make a orthogonal change of $Z_{\alpha l}$ to $Y_{\alpha l}$, exploiting the Kelvin invariance of $u_k$ (cf.\,\eqref{def:Yaj}). We denote $\mathscr Z_{loc} = \text{span}_{\mathbb C}\{Y_{\alpha l }: 0\leq \alpha \leq n, 0\leq l\leq 2k\}$.

In Section~\ref{sec:linear-theory}, we establish linear theory of the projected equation in $D^{1,2}$
 \[L_k v= h + \sum c_{\alpha j}U_j^{p-1}Y_{\alpha j}, \quad v\perp \mathscr Z_{loc}.\]
 For any $h \in D^{1,2}$, we prove the existence of a unique solution operator
$v= \mathscr Rh$ for the projected equation, and its coefficient map $c_{\alpha j}=\mathscr C(h)_{\alpha j}$. The solution operator is bounded by 
\[|\mathscr Rh(x)|\leq C_n\mathcal N|h|(x)\]
 this is crucial in the interaction estimates in Section \ref{sec:transverse} , where $\mathcal N$ is the Newtonian potential operator
(cf. Proposition~\ref{prop:project-linear}). The above estimate is established through Green function of $L_k$. The a prior estimates is proved by standard blow up argument, and the neck regions is the most difficult case, as in work of Deng-Sun-Wei \cite{deng2025sharp}.

In Section \ref{sec:reduction}, we define a projection operator  $Q: D^{1,2} \to \mathscr Z_{loc}$ and $\mathcal Y(q) = \sum q_{\alpha l }Y_{\alpha l}$ for any coefficient vector $q \in \mathbb C^{(n+1)(2k+1)}$.  Then, for any $\psi\in\ker L_k$, we can  decompose it into $\psi = \mathcal Y(q) + \psi^\perp$ for a unique $q = \mathcal Y^{-1}(Q(\psi))$ and $\psi^\perp \in \mathscr Z_{loc}^\perp$. Moreover, $L_k \psi= 0$ implies $L_k \psi^\perp = -L_k \mathcal Y(q)$. The uniqueness of linear theory from previous section leads to $\psi^\perp = \Psi(q):=\mathscr R(-L_k\mathcal Y(q))$, and $\mathcal C(q):= \mathscr C(-L_k \mathcal Y(q))=0$. Thus
\begin{equation*}
\psi=\mathcal Y(q)+\Psi(q),\qquad \mathcal C(q)=0,
\end{equation*}
Introduce the geometric coefficient space $\mathscr G:=\{q_z:z\in\mathscr Z\}$.
The nondegeneracy of $L_k$ is reduced to a finite-dimension problem,  showing that (cf.\,Lemma~\ref{lem:finite-dimensional-reduction})
\[\ker \mathcal C = \mathscr G.\]
Next, we define the projection of whole coefficient space to central bubble coefficient, that is $P_{\mathrm c}(q) = (q_{00}, q_{10}, \cdots, q_{n0})$. With respect to it, $\mathscr Z = \mathscr Z_{\mathrm c}\oplus\mathscr Z_{\mathrm r}$, where $\mathscr Z_{\mathrm c} = \text{span}_{\mathbb{C}}\{z_0,\cdots,z_{n}\}$ and $\mathscr Z_{\mathrm r} = \{z: q_z \in \ker P_{\mathrm c}\}$ (cf. Lemma \ref{lem:geometric-direct-sum}). By the surjectivity of $P_{\mathrm c}$ onto central bubble coefficients, the nondegeneracy is equivalent to show $\ker \mathcal C \cap \ker P_{\mathrm c} = \mathscr G\cap \ker P_{\mathrm c}$.

In Section \ref{sec:fourier}, we restrict to the subspace $\ker P_{\mathrm c}$ and define the linear operator $\mathbf S:\ker P_{\mathrm c}\to\ker P_{\mathrm c}$ by 
\[\langle\mathbf Sq,r\rangle=\mathcal B(\mathcal Y(q)+\Psi(q), \mathcal Y(r)+\Psi(r))\]
 where $\langle \cdot \rangle$ is the inner product on $\ker P_{\mathrm c}\simeq\mathbb C^{(n+1)2k}$ and $\mathcal B(v,w):=\int_{\mathbb R^n}L_kv\,\overline w$. Lemma~\ref{lem:pairing-nondegeneracy-equivalence} shows that $\ker\mathbf S=\ker\mathcal C\cap\ker P_{\mathrm c}$. Thus it reduces to study $\ker \mathbf S$.
Cyclic symmetry implies $\mathbf S$ is circulant matrix, thus we can use the cyclic Fourier transform to decompose $\mathbf S$ into $k$
matrices $\mathcal S_m^{\mathrm r}$ of order $2(n+1)$, one for each frequency $m=0,\ldots,k-1$.
The symmetry exchanging the two rings splits each matrix into two blocks
$\mathcal S_{m,\epsilon}^{\mathrm r}$ of order $n+1$, with $\epsilon\in\{1,-1\}$. Kelvin and
reflection symmetries further separate the scalar coordinates $\beta\in\{0,4,\ldots,n\}$ from the
coupled coordinates $1,2,3$. Fortunately, the projection of one basis of $\mathscr Z_{\mathrm r}$ mostly live on a single frequency, and this could give exact zeros and kernel
vectors of $\mathcal S_{m,\epsilon}^{\mathrm r}$ (Corollary~\ref{cor:geometric-symbol-zeros}). The nondegenearcy is equivalent to show these are the only kernel vectors.

To characterize the kernel vectors of $\mathcal S_{m,\epsilon}^{\mathrm r}$, one needs to know $s_{ij}^{\alpha\beta}
:=\langle\mathbf S\mathbf e_{\beta j},\mathbf e_{\alpha i}\rangle
=\mathcal B\bigl(Y_{\beta j}+\Psi(\mathbf e_{\beta j}),Y_{\alpha i}+\Psi(\mathbf e_{\alpha i})\bigr)$. Section~\ref{sec:transverse} is spent to doing these extensive computations.  The strategy is splitting $s_{ij}^{\alpha\beta}=n_{ij}^{\alpha\beta}+t_{ij}^{\alpha\beta}$ where $n_{ij}^{\alpha\beta}:=\mathcal B(Y_{\beta j},Y_{\alpha i})$ and 
$t_{ij}^{\alpha\beta}:=\mathcal B(\Psi(\mathbf e_{\beta j}),Y_{\alpha i})$. Fortunately, using the bound $|\mathscr Rh(x)|\leq C_n\mathcal N|h|(x)$, one can show $t_{ij}^{\alpha\beta}$ are higher order term. $n_{ij}^{\alpha\beta}$ can be computed using the explicit form of $Y_{\alpha l}$.

Section \ref{sec:pfmain} proves the main theorem by excluding additional zeros of $\mathcal S_{m,\epsilon}^{\mathrm r}$. We do it by frequency $m = 0$, $m = 1$, and $1\leq m \leq k/2$. There is one exceptional frequency $m^2=n-1$, the leading term will vanish, one needs to expand it further. 

Appendix \ref{app-1:Green} is used to establish the uniform Green estimate which is needed for the linear theory. Appendix \ref{sec:single-weight-estimates} is used to compute $t^{\alpha \beta}_{ij}$. Appendix  \ref{sec:matrix-estimates} is used to compute $n^{\alpha \beta}_{ij}$. Appendix~\ref{sec:double-resonant} treats the exceptional frequency $m^2=n-1$. 

\subsection{Notation conventions} We will use the following notations throughout this paper.
\begin{enumerate}
\item[$\bullet$] The single indices $i,j,l$ run over all $2k$ satellites. The pairs
$(\mathsf{i},\sigma),(\mathsf{j},\sigma),(\mathsf{l},\sigma)$ give the position of a satellite in the ring and which ring the satellite is in, respectively. Thus $\theta_i=\theta_{\mathsf{i},\sigma}$ and
$B_{i,k}=B_{\mathsf{i},\sigma,k}$. The central bubble has index $0$.
\item[$\bullet$] For any two satellite indices write $d_{ij}:=\xi_i-\xi_j$ and $r_j(x):=|x-\xi_j|$.
In pair notation,
\begin{equation*}
d_{\mathsf{i}\mathsf{j}}^{\sigma\sigma'}:=d_{(\mathsf{i},\sigma),(\mathsf{j},\sigma')}=\xi_{\mathsf{i},\sigma}-\xi_{\mathsf{j},\sigma'}.
\end{equation*}
\item[$\bullet$]  Let $\mathcal R_\theta$ denote rotation through angle $\theta$ in the
first two coordinates. In short, $\mathcal R_{l} = \mathcal R_{\theta_l}$ and $\mathcal R = \mathcal R_{2\pi/k}$. The reflection in the coordinate $x_\beta$ is denoted by
$\mathcal J_\beta$. Kelvin transformation $\mathcal K v(x):=|x|^{2-n}v\left({x}/{|x|^2}\right)$.

\item[$\bullet$]
The physical core of $U_l$ is $B_{l,k}=B(\xi_l,\eta\sqrt\mu)$. The outer domain is
$\Omega=\mathbb R^n\setminus\bigcup_{j=1}^{2k}B_{j,k}$. We usually use $x$ to denote the physical variable and $y$ to denote the rescaled coordinates. 
In the rescaled coordinates $x=\xi_l+\mu\mathcal R_l y$ we have
\begin{equation*}
x\in B_{l,k}\quad
\Longleftrightarrow \quad y\in B_{R_k}(0) \text{ where }
R_k:=\eta\mu^{-\frac12}
\end{equation*}

\end{enumerate}

\section{Preliminary on double-crown nodal solutions}\label{sec:preliminary}

Recall that the double-crown nodal solution 
\begin{equation*}
    u_k(x):=u_{*,k}(x)+\widetilde\phi_k(x),
\end{equation*}
where $U_{*,k}$ is defined in \eqref{medina-1} and $\tilde \phi_k$ is the nonlinear correction term. The ansatz $u_{*,k}$ has  the following three kinds of symmetries. The uniqueness of in the construction implies $\tilde \phi_k$ also satisfies them. Therefore $u_k$ inherit those symmetries.
\begin{itemize}
\item Rotation symmetry: $u_k \circ \mathcal R = u_k$.
\item Kelvin symmetry: $\mathcal K u_k = u_k$. This follows from $\mu^2+ r^2+\tau^2 = 1$.
\item Reflection symmetry: $ u_k \circ \mathcal J_{\beta} = u_k$, for $\beta \in\{2, 4,\cdots,n\}$.
\item Exchange symmetry: $ u_k \circ \mathcal T= u_k$ where 
\begin{equation}\label{eq:exchange}
\mathcal T(\hat x,x_3,x')=(e^{i\mathfrak a\pi/k}\hat x,-x_3,x').
\end{equation}
\end{itemize}
Those symmetries play an important role in the simplification of computation.



We introduce the following functions
\begin{equation*}
    Z_0(x)=\frac{n-2}{2}U(x)+x\cdot\nabla U(x),\qquad
    Z_\alpha(x)=\partial_{x_\alpha}U(x),\quad 1\leq\alpha\leq n.
\end{equation*}
They span the kernel of the linearized operator $L_U=\Delta+p\gamma_n U^{p-1}$ of the central bubble $U$ in
$ D^{1,2}$, for instance, see \cite[Appendix~D]{rey1990green}.

At the satellite $i$ with pair $(\mathsf{i},\sigma)$, we define the unit directions for the translation fields
\begin{equation*}
\begin{aligned}
e_{1i}&=\rho^{-1}(r e^{i\theta_{\mathsf{i},\sigma}},\sigma\tau,0),
\\
e_{2i}&=(i e^{i\theta_{\mathsf{i},\sigma}},0,0),\qquad
 e_{3i}=\rho^{-1}(-\sigma\tau e^{i\theta_{\mathsf{i},\sigma}},r,0),
\end{aligned}
\end{equation*}
and the coordinate vectors $e_{\alpha i}=e_\alpha$ for $4\leq\alpha\leq n$. Here $\rho = \sqrt{1-\mu^2}$.
Set 
\begin{align}
Z_{0i}&=\frac{(n-2)}{2}U_i+(x-\xi_i)\cdot\nabla U_i\\
Z_{\alpha i}&=\mu e_{\alpha i}\cdot\nabla U_i,\quad 1\leq\alpha\leq n
\end{align}
and call them local kernel functions.\\
 All local kernel functions now have the same rescaling
\begin{equation*}
\mu^{\frac{n-2}{2}}Z_{\alpha j}(\xi_j+\mu\mathcal R_j y)=Z_\alpha(y),
\qquad 0\leq\alpha\leq n .
\end{equation*}
Therefore $|Z_{\alpha j}|\leq C_n U_j$ for every satellite index $j$. 

Introduce the local kernel space
\begin{align}
\mathscr Z_{loc} = \text{span}_{\mathbb C}\{Z_\alpha, Z_{\alpha l }:  0\leq \alpha \leq n, 1\leq l\leq 2k\}.
\end{align}
For every satellite index $1\le j\le k$, we define
\begin{equation}
\label{def:Yaj}
\begin{aligned}
Y_{0j}&:=\mu Z_{0j}+\rho Z_{1j},
\\
Y_{1j}&:=\rho Z_{0j}-\mu Z_{1j},
\\
Y_{\alpha j}&:=Z_{\alpha j}\quad(2\leq\alpha\leq n).
\end{aligned}
\end{equation}
Since $\mu^2+\rho^2=1$, the transformation from $(Z_{0j},Z_{1j})$ to
$(Y_{0j},Y_{1j})$ is orthogonal. In pair notation, $Y_{\alpha,\mathsf{j},\sigma}=Y_{\alpha j}$.
For the central index, set
\begin{equation*}
Y_{\alpha0}=Z_\alpha,\quad 0\leq\alpha\leq n.
\end{equation*}
These functions form a basis of $\mathscr Z_{loc}$. We will call the $\alpha$ in $(\alpha,j)$ the type of the index.

\begin{lemma}
\label{lem:exact-Kelvin-matrix-identities}
For every satellite index $j$,
\begin{align}\label{Kelvin-id}
\mathcal K Y_{0j} = - Y_{0j}\quad\text{and}\quad \mathcal K Y_{\alpha j} = Y_{\alpha j},\quad 1\leq\alpha\leq n.
\end{align}
\end{lemma}

\begin{proof}
Recall that
\begin{equation*}
Z_{0j}
=-\mu\,\partial_\mu U_{\mu,\xi_j},
\quad
Z_{1j}
=-\mu\left.\partial_r U_{\mu,r e_{1j}}\right|_{r=\rho} .
\end{equation*}
We also have
\begin{align}\label{eq:Kelvin-bubble-radial-parameters}
(\mathcal K U_{\lambda,\xi})(x) =U_{\lambda/(\lambda^2 + |\xi|^2),\,\xi/(\lambda^2 + |\xi|^2)}(x).
\end{align}
Applying $-\lambda\partial_\lambda$ to
\eqref{eq:Kelvin-bubble-radial-parameters} at $\lambda = \mu$ and $\xi = \xi_j$ yields
\begin{align*}
\mathcal K Z_{0j}
&=-\mu\left[
   -\frac{Z_{0j}}\mu(\rho^2-\mu^2)
   +2\rho Z_{1j}
\right]=(1-2\mu^2)Z_{0j}-2\mu\rho Z_{1j}.
\end{align*}
Similarly, applying $-\mu\partial_r$ at $\lambda=\mu$ and $r=\rho$ gives
\begin{align*}
\mathcal K Z_{1j}
&=-\mu\left[
   2\rho Z_{0j}
   -\frac{Z_{1j}}\mu(\mu^2-\rho^2)
\right]=-2\mu\rho Z_{0j}-(1-2\mu^2)Z_{1j}.
\end{align*}
For $2\leq\beta\leq n$, differentiating \eqref{eq:Kelvin-bubble-radial-parameters} along the center direction
$e_{\beta j}$ gives $\mathcal K Z_{\beta j}=Z_{\beta j}$, since $e_{\beta j}\cdot\xi_j=0$ and
$\mu^2+|\xi_j|^2=1$.
We reorganize these identities to get \eqref{Kelvin-id}.

\end{proof}
We will use the following fact frequently in the rest of this paper. For any real $b$, uniformly in the choice of a center $\xi_i$ on either ring, one has
\begin{equation}\label{eq:packing}
\sum_{\xi_j\ne\xi_i}|\xi_i-\xi_j|^{-b}
\leq C_b
\begin{cases}
k,& b<1,
\\
k\log k,&b=1,
\\
k^b,&b>1 .
\end{cases}
\end{equation}

We will also use the following fact frequently.
\begin{lemma}
\label{lem:ring-core-background}
For each satellite $j$, set $x=\xi_j+\mu\mathcal R_j y$ and define
\begin{equation}\label{def:ring-core-total-background}
\Theta_j(y):=\mu^{\frac{n-2}{2}}u_k(x)+U(y).
\end{equation}
Then there exist constants $\eta_0>0$, $k_0\geq1$, and $C>0$,
independent of $j$ and $k$, such that, for every $1\leq j\leq 2k$,
$0<\eta\leq\eta_0$, and $k\geq k_0$,
\begin{equation}
\label{eq:ring-core-background-input}
|\Theta_j(y)|
\leq
C\mu^{\frac{n-2}{2}},
\qquad
|\Theta_j(y)|
\leq
\frac12U(y),
\qquad
|y|\leq R_k.
\end{equation}
In dimension four, we have an improved estimate
\begin{equation}\label{eq:four-core-normalization}
\lim_{k\to\infty}\max_{1\leq j\leq 2k}\sup_{|y|\leq R}\frac{|\Theta_j(y)|}{\mu}=0
\qquad\text{for every fixed }R>0.
\end{equation}
\end{lemma}

\begin{proof}
It suffices to prove the case where $j=1$. 
Write $\Theta_1:=\Upsilon_1+\Phi_1$, where $\Phi_1(y):=\mu^{\frac{n-2}{2}}\widetilde\phi(x)$ and
\begin{equation*}
\Upsilon_1(y):=\mu^{\frac{n-2}{2}}\left(U(x)-\sum_{j=2}^{2k}U_j(x)\right).
\end{equation*}
For $|y|\leq R_k$ and sufficiently small $\eta$, we have $|x-\xi_j|\geq |d_{1j}|/2$ for $j\ne1$.
The expression of $U_j$ and \eqref{eq:packing} then give
\begin{align}
\mu^{\frac{n-2}{2}}\sum_{j=2}^{2k}U_j(x)&\leq C\mu^{n-2}\sum_{j=2}^{2k}|d_{1j}|^{2-n}\leq C\mu^{\frac{n-2}{2}}.
\label{eq:ring-core-foreign-bubbles}
\end{align}
Since $U$ is bounded, we find
\begin{equation}
\label{eq:ring-core-Upsilon-bound}
|\Upsilon_1(y)|
\leq
C\mu^{\frac{n-2}{2}},
\qquad |y|\leq R_k.
\end{equation}

Recall the decomposition furnished by the crown construction,
\begin{equation*}
\widetilde\phi
=
\sum_{j=1}^{2k}\widetilde\phi_j+\psi,
\end{equation*}
where $\widetilde\phi_j$ is the local correction at $\xi_j$ and $\psi$ is the outer correction.
Set $\varphi_j(y):=\mu^{\frac{n-2}{2}}\widetilde\phi_j(\xi_j+\mu\mathcal R_j y)$.
For some fixed $q\in(n/2,n)$, we have already derived that
\begin{align}
\begin{split}\label{eq:ring-core-correction-decay}
|\varphi_j(y)|\leq Ck^{-n/q}(1+|y|)^{2-n},
\qquad
|\psi(x)|\leq Ck^{1-n/q}(1+|x|)^{2-n}.
\end{split}
\end{align}
On $|y|\leq R_k$, \cite[Proposition~10, equation~(40)]{li-sun} gives
\begin{equation}\label{eq:ring-core-improved-correction-decay}
|\varphi_j(y)|\leq \frac{C}{k}\mu^{\frac{n-2}{2}}
\begin{cases}
(1+|y|)^{-2}, & n\geq5,
\\
(1+|y|)^{-1}, & n=4.
\end{cases}
\end{equation}
The decomposition of $\widetilde\phi$ gives
\begin{equation*}
\Phi_1(y)=\varphi_1(y)+\mu^{\frac{n-2}{2}}\sum_{j=2}^{2k}\widetilde\phi_j(x)+\mu^{\frac{n-2}{2}}\psi(x).
\end{equation*}
The improved estimate \eqref{eq:ring-core-improved-correction-decay}
implies $|\varphi_1(y)|\leq C\mu^{\frac{n-2}{2}}/k$ throughout its core. Using \eqref{eq:ring-core-correction-decay} and
\eqref{eq:ring-core-foreign-bubbles}, we obtain
\begin{align*}
\mu^{\frac{n-2}{2}}\sum_{j=2}^{2k}|\widetilde\phi_j(x)|
&\leq Ck^{-n/q}\mu^{\frac{n-2}{2}}\sum_{j=2}^{2k}U_j(x)
=o(\mu^{\frac{n-2}{2}}).
\end{align*}
Therefore
\begin{equation*}
|\Phi_1(y)|
\leq
C\mu^{\frac{n-2}{2}},
\qquad |y|\leq R_k.
\end{equation*}
Together with \eqref{eq:ring-core-Upsilon-bound}, this proves the
first estimate in \eqref{eq:ring-core-background-input}. Moreover, for $|y|\leq R_k$,
\begin{align*}
\frac{|\Theta_1(y)|}{U(y)}
&\leq
C\mu^{\frac{n-2}{2}}(1+|y|)^{n-2} \leq C\mu^{\frac{n-2}{2}} + C\eta^{n-2}.
\end{align*}
Choosing $\eta_0>0$ sufficiently small and $k_0$ large gives the second estimate in
\eqref{eq:ring-core-background-input}.

Suppose now that $n=4$ and fix $R>0$. By \eqref{eq:ring-core-improved-correction-decay},
$|\widetilde\phi_1(x)|\leq C/k$ for $|y|\leq R$ and $k$ sufficiently large. The bounds above for the other $\widetilde\phi_j$ and for $\psi$ imply $\mu^{-1}\Phi_1=o(1)$ uniformly on $B_R(0)$.
On $B(\xi_1,R\mu)$, differentiating $U$ and $U_j$ and using \eqref{eq:packing} gives
\begin{equation*}
|\nabla U(x)|+\sum_{j=2}^{2k}|\nabla U_j(x)|\leq C+C\mu\sum_{j=2}^{2k}|d_{1j}|^{-3}\leq C(1+\mu k^3).
\end{equation*}
Hence $\sup_{|y|\leq R}|\Upsilon_1(y)-\Upsilon_1(0)|/\mu\leq C_R\mu(1+\mu k^3)=o(1)$. Moreover, $\Upsilon_1(0)/\mu$ are bounded by \eqref{eq:ring-core-Upsilon-bound}. Now we show that they actually converge to zero. 
Otherwise, we can take a subsequence along which they converge to $c$. We may as well denote the subsequence by $\{u_k\}$. The functions $v_k:=\Theta_1/\mu$ converge
locally uniformly to the constant $c$. Substituting $\mu u_k(x)=-U(y)+\mu v_k(y)$ into the
equation $-\Delta u_k=\gamma_4 u_k^3$ gives
\begin{equation*}
\Delta v_k+3\gamma_4 U^2v_k=3\gamma_4\mu Uv_k^2-\gamma_4\mu^2v_k^3.
\end{equation*}
Passing to the limit in distributions gives $3\gamma_4 U^2c=0$, implying $c=0$. This is a contradiction.
\end{proof}


\section{Linear theory}
\label{sec:linear-theory}
We prove projected injectivity on the subspace of $D^{1,2}$ with zero local moments.
We then solve the projected equation and control the solution by the Newtonian potential of the source.

We denote the Newtonian kernel by $\Gamma$ and its potential operator by $\mathcal N$:
\begin{equation*}
\Gamma(x,y)=\frac{|x-y|^{2-n}}{(n-2)|\mathbb S^{n-1}|},
\qquad
\mathcal Nh(x)=\int_{\mathbb R^n}\Gamma(x,y)h(y)\,dy.
\end{equation*}
Define the local moment map $\mathcal M : D^{1,2}(\mathbb R^n) \to \mathbb C^{(n+1)(2k+1)}$ as
\begin{equation*}
\mathcal M (\psi)_{\alpha l} := \int_{\mathbb R^n} U_l^{p-1}Y_{\alpha l}\psi, \qquad 0\leq\alpha\leq n,\quad 0\leq l\leq 2k.
\end{equation*}
\begin{proposition}
\label{prop:full-Green}
Let $n\geq4$. There exist $k_0(n)$ and $C_n>0$ such that, for
all $k\geq k_0(n)$, the following holds. There exists a projected Green kernel $G(x,\zeta)$ of
$L_k=\Delta+p\gamma_n|u_k|^{p-1}$ and its coefficients
$b_{\alpha j}(\zeta)\in\mathbb R$ characterized by
\begin{equation}
\label{eq:projected-Green-equation}
\begin{aligned}
(\Delta_x + p\gamma_n|u_k|^{p-1})G(x,\zeta)
&=\delta_\zeta(x)+
\sum_{j=0}^{2k}U_j(x)^{p-1}
\sum_{\alpha=0}^nb_{\alpha j}(\zeta)Y_{\alpha j}(x),
\\
\mathcal M (G(\cdot,\zeta))
&=0.
\end{aligned}
\end{equation}
The first equation holds in distributions. The kernel is symmetric $G(x,\zeta) = G(\zeta,x)$. Uniqueness
holds among pairs $(G,b)$ for which
$\sup_{x\ne\zeta}|G(x,\zeta)|/\Gamma(x,\zeta)<\infty$.

More importantly, the following two bounds hold for every $\zeta\in\mathbb R^n$, with constants
independent of $k$, $\zeta$, $\alpha$, and $j$.
\begin{equation}
\label{eq:projected-Green-uniform-bounds}
|G(x,\zeta)|\leq C_n\Gamma(x,\zeta),\qquad x\ne\zeta,
\end{equation}
and
\begin{equation}
\label{eq:projected-Green-coefficient-bound}
|b_{\alpha j}(\zeta)|\leq C_nU_j(\zeta),\qquad 0\leq\alpha\leq n,\quad 0\leq j\leq 2k.
\end{equation}

\end{proposition}
To continue the main thread of the nondegenearcy, the proof is given in Appendix~\ref{app-1:Green}.

\begin{proposition}
\label{prop:project-linear}
Let $n\geq4$. For all sufficiently large $k$ and every $h\in L^{2n/(n+2)}(\mathbb R^n)$, there exist
unique $\mathscr Rh\in\mathcal D^{1,2}(\mathbb R^n)$ and $\mathscr C(h)\in\mathbb C^{(n+1)(2k+1)}$
satisfying
\begin{equation*}
L_k\mathscr Rh=h+\sum_{\alpha=0}^n\sum_{l=0}^{2k}\mathscr C(h)_{\alpha l}U_l^{p-1}Y_{\alpha l},
\qquad \mathcal M(\mathscr Rh)=0 .
\end{equation*}
The first equation holds in distributions, and the solution satisfies
\begin{equation}
\label{eq:original-domination}
|\mathscr Rh(x)|\leq C_n\mathcal N|h|(x)\qquad\text{for almost every }x\in\mathbb R^n .
\end{equation}
\end{proposition}

\begin{proof}
Using the Green pair from Proposition~\ref{prop:full-Green}, set
\begin{equation*}
\begin{aligned}
\mathscr Rh(x)&:=\int_{\mathbb R^n}G(x,\zeta)h(\zeta)\,d\zeta,
\qquad
(\mathscr C(h))_{\alpha j}
:=\int_{\mathbb R^n}b_{\alpha j}(\zeta)h(\zeta)\,d\zeta.
\end{aligned}
\end{equation*}
The Newtonian potential maps $L^{2n/(n+2)}$ into $\mathcal D^{1,2}$, and the Sobolev embedding gives
    $\mathcal N|h|\in L^{2n/(n-2)}$. The bound \eqref{eq:projected-Green-uniform-bounds} therefore gives absolute convergence of the integral
for $\mathscr Rh$ almost everywhere, as well as \eqref{eq:original-domination} and
$\mathscr Rh\in L^{2n/(n-2)}$. The coefficient integrals converge absolutely since
$|b_{\alpha j}|\leq C_nU_j$ and $U_j\in L^{2n/(n-2)}$.

To verify the equation directly, take $\varphi\in C_c^\infty(\mathbb R^n)$.
By the bound \eqref{eq:original-domination},
\begin{equation*}
\iint_{\mathbb R^n\times\mathbb R^n}
|G(x,\zeta)h(\zeta)L_k\varphi(x)|\,dx\,d\zeta
\leq C_n\int_{\mathbb R^n}|L_k\varphi(x)|\mathcal N|h|(x)\,dx<\infty.
\end{equation*}
Fubini's theorem and \eqref{eq:projected-Green-equation} give
\begin{equation*}
\begin{aligned}
\int_{\mathbb R^n}(\mathscr Rh)L_k\varphi
&=\int_{\mathbb R^n} h(\zeta)
\left(\int_{\mathbb R^n}G(x,\zeta)L_k\varphi(x)\,dx\right)\,d\zeta
\\
&=\int_{\mathbb R^n}h\varphi
+\sum_{j=0}^{2k}\sum_{\alpha=0}^n
(\mathscr C(h))_{\alpha j}\int_{\mathbb R^n}U_j^{p-1}Y_{\alpha j}\varphi.
\end{aligned}
\end{equation*}
This is the projected equation in distributions. Now we show that $\mathcal M(\mathscr Rh)=0$. Indeed $|Y_{\alpha j}|\leq C_nU_j$ and the
bound \eqref{eq:original-domination} give
\begin{equation*}
\begin{aligned}
\iint_{\mathbb R^n\times\mathbb R^n}
U_j^{p-1}(x)|Y_{\alpha j}(x)G(x,\zeta)h(\zeta)|\,dx\,d\zeta
&\leq C_n\int_{\mathbb R^n}\mathcal N(U_j^p)(\zeta)|h(\zeta)|\,d\zeta
\\
&=\frac{C_n}{\gamma_n}\int_{\mathbb R^n}U_j|h|<\infty.
\end{aligned}
\end{equation*}
Fubini's theorem and \eqref{eq:projected-Green-equation} therefore give $\mathcal M(\mathscr Rh)=0$.

Now we show that $\mathscr Rh\in \mathcal D^{1,2}$. The projected equation gives $\Delta\mathscr Rh\in L^{2n/(n+2)}$. Indeed, $p\gamma_n|u_k|^{p-1}\in L^{n/2}$ for
fixed $k$, $\mathscr Rh\in L^{2n/(n-2)}$, and each $U_j^{p-1}Y_{\alpha j}$ lies in $L^{2n/(n+2)}$.
The function $\mathscr Rh+\mathcal N(\Delta\mathscr Rh)$ is harmonic and belongs to $L^{2n/(n-2)}$.
Hence it vanishes by the mean-value property. Thus $\mathscr Rh=-\mathcal N(\Delta\mathscr Rh)\in\mathcal D^{1,2}$. The difference of two projected solutions satisfies the hypotheses of
Lemma~\ref{lem:projected-injectivity}, which gives uniqueness of the solution and the coefficients.

\end{proof}

\section{Finite-dimensional reduction}\label{sec:reduction}

In this section we decompose $\psi$ into its local kernel part and
its locally orthogonal part. Using the linear theory, we can establish a one-to-one correspondence between $\ker L_k$ and a subset of $\mathbb C^{(n+1)(2k+1)}$, which reduces the problem to a finite dimensional one.  

For a column vector $q = (q_{\alpha l})_{ 0\leq\alpha\leq n,\, 0\leq l\leq 2k} \in \mathbb C^{(n+1)(2k+1)}$, we interpret the index to
\begin{align}
\label{def:coefficient-indexing}
q = (q_{00},\cdots, q_{n 0}, q_{01}, \cdots q_{n 1},\cdots, q_{0,2k},\cdots, q_{n,2k})^T
\end{align}
equipped with the standard $\ell^2$ norm. We will call $\mathbb C^{(n+1)(2k+1)}$ the coefficient space.

\begin{definition}
\label{def:local-kernel-map}
We define the coefficient map $\mathcal Y$ from the coefficient space $\mathbb C^{(n+1)(2k+1)}$ to local kernel space $\mathscr Z_{loc}$
\begin{equation*}
\mathcal Y(q) := \sum_{l=0}^{2k}\sum_{\alpha=0}^n q_{\alpha l}Y_{\alpha l}
\end{equation*}
and the local Gram matrix $\mathcal A$ by
\begin{align}\label{def:local-gram-matrix}
\mathcal A_{\alpha l,\beta j} := \int_{\mathbb R^n} U_l^{p-1}Y_{\alpha l}Y_{\beta j}, \qquad 0\leq \alpha,\beta\leq n, \quad 0\leq l,j\leq 2k .
\end{align}
Note that $\mathcal Y$ is a bijection and that $\mathcal A$ is a square matrix with dimension $(n + 1)(2k + 1)$. Each row and column is indexed by a pair, ordered in the form of \eqref{def:coefficient-indexing}.
\end{definition}
The single-bubble equation that $U_l$ satisfies gives
$p\gamma_n\mathcal A_{\alpha i,\beta j}=\int\nabla Y_{\alpha i}\cdot\nabla Y_{\beta j}$,
so the Gram matrix is symmetric.

In order to extract coefficients from local moments and define a set of bubbles from coefficients, we need to establish the following lower and upper bound of $l^2$-norms of the local Gram matrix.
\begin{lemma}
\label{lem:local-Gram-matrix}
There exist $k_0\geq3$ and constants $C(n)>1$ such that, for every $k\geq k_0$ and every
$q\in\mathbb C^{(n + 1)(2k + 1)}$,
\begin{equation*}
C(n)^{-1}\|q\|_{\ell^2}
\leq
\|\mathcal Aq\|_{\ell^2}
\leq
C(n)\|q\|_{\ell^2}.
\end{equation*}
\begin{equation*}
C(n)^{-1}\|q\|_{\ell^\infty}
\leq
\|\mathcal Aq\|_{\ell^\infty}
\leq
C(n)\|q\|_{\ell^\infty}.
\end{equation*}
\end{lemma}
\begin{proof}
The proof is based on the weak interaction of bubbles.

Decompose $\mathcal A$ according to the central bubble and the ring bubbles.
\begin{equation*}
\mathcal A=
\begin{pmatrix}
  A_{\mathrm c\mathrm c}&A_{\mathrm c\mathrm r}
\\
  A_{\mathrm r\mathrm c}&A_{\mathrm{rr}}
\end{pmatrix},
\end{equation*}
where 
\begin{align*}
A_{cc}&:=(\mathcal A_{\alpha 0,\beta 0}), 0\le\alpha,\beta\le n,\\
A_{rc}&:=(\mathcal A_{\alpha l,\beta 0}), 0\le\alpha,\beta\le n, 1\le l\le 2k,\\
A_{cr}&:=(\mathcal A_{\alpha 0,\beta j}), 0\le\alpha,\beta\le n, 1\le j\le 2k,\\
A_{rr}&:=(\mathcal A_{\alpha l,\beta j}), 0\le\alpha,\beta\le n, 1\le l,j\le 2k.
\end{align*}
Direct calculation gives a constant $C(n)>0$ such that
\begin{equation*}
(A_{\mathrm c\mathrm c})_{\alpha\beta} :=\int_{\mathbb R^n}U^{p-1}Z_\alpha Z_\beta = C(n)\delta_{\alpha \beta}, \qquad 0\leq\alpha,\beta\leq n,
\end{equation*}
where $\delta_{\alpha\beta}=1$ when $\alpha=\beta$ and $\delta_{\alpha\beta}=0$ when $\alpha\ne\beta$.
Similarly, the rescaling $x=\xi_l+\mu y$ gives
\begin{equation*}
\int_{\mathbb R^n}U_l^{p-1}Z_{\alpha l}Z_{\beta l}=C(n)\delta_{\alpha\beta},\quad 1\leq l \leq 2k.
\end{equation*}
By the definition \eqref{def:Yaj}, we have
\begin{equation*}
\int_{\mathbb R^n}U_l^{p-1}Y_{\alpha l}Y_{\beta l}=C(n)\delta_{\alpha\beta}.
\end{equation*}
Thus every diagonal block of $\mathcal A$ is $C(n)I_{n+1}$. Therefore we can write
\begin{equation*}
\mathcal A=C(n)I_{(n+1)(2k+1)}+\mathbf E, \qquad \mathbf E= \begin{pmatrix} 0&A_{\mathrm c\mathrm r}\\ A_{\mathrm r\mathrm c}&E_{\mathrm{rr}} \end{pmatrix}.
\end{equation*}

For distinct indices $l,j\ne 0$, the elementary convolution estimate in \cite[Lemma A.3]{deng2025sharp}
gives, uniformly in $l,j,k$,
\begin{align}\label{eq:bubble-interaction}
\int_{\mathbb R^n} U_l^{p-1}|Z_{\alpha l}||Z_{\beta j}| \leq C \int_{\mathbb R^n}U_l^{p} U_j \leq C \frac{\mu^{n - 2}} {|\xi_l - \xi_j|^{\,n-2}}.
\end{align}
By \eqref{def:local-gram-matrix} and \eqref{eq:bubble-interaction},
\begin{align*}
|(A_{\mathrm c\mathrm r})_{\alpha0,\beta j}|
&\leq
C\int_{\mathbb R^n}U_0^pU_j
\leq C\mu^{\frac{n - 2}{2}},
\quad
|(A_{\mathrm r\mathrm c})_{\alpha l,\beta0}|
\leq
C\int_{\mathbb R^n}U_l^pU_0
\leq C\mu^{\frac{n - 2}{2}}.
\end{align*}
Both $A_{cr}$ and $A_{rc}$ has exactly $2(n+1)^2k$ entries.  Then
\begin{equation}
\label{eq:Gram-l2-mixed-block-norms}
\|A_{\mathrm c\mathrm r}\|_{\ell^2\to\ell^2}
+
\|A_{\mathrm r\mathrm c}\|_{\ell^2\to\ell^2}
\leq  C\sqrt{k}\,\mu^{\frac{n - 2}{2}}.
\end{equation}

For
$l\neq j$,
equation \eqref{eq:bubble-interaction} yields
\begin{equation*}
|(E_{\mathrm{rr}})_{\alpha l,\beta j}|
\leq
C\left(\frac{\mu}{|\xi_l-\xi_j|}\right)^{n-2}.
\end{equation*}
By \eqref{eq:packing}, every row sum and every column sum of $E_{\mathrm{rr}}$ is bounded by
$C(\mu k)^{n-2}=O(\mu^{(n-2)/2})$. Thus
\begin{equation*}
\|E_{\mathrm{rr}}\|_{\ell^2\to\ell^2}
\leq C \mu^{\frac{n - 2}{2}}\to 0.
\end{equation*}
Together with \eqref{eq:Gram-l2-mixed-block-norms}, this gives $\|\mathbf E\|_{\ell^2\to\ell^2}=o(1)$
and proves the two-sided bound. The $\ell^\infty$ bound is similar.
\end{proof}

Having established the nondegeneracy of $\mathcal A$, we can decompose $\psi$ into its local kernel part and
its locally orthogonal part. 
\begin{definition}
\label{def:local-projections}
For $\psi\in\mathcal D^{1,2}$, define $Q:\mathcal D^{1,2}\to\mathscr Z_{\mathrm{loc}}$ and $Q^\perp$ by
\begin{align}
Q (\psi) = \mathcal Y(\mathcal A^{-1} \mathcal M (\psi))\quad \text{and}\quad Q^\perp(\psi) = \psi -  Q(\psi).
\end{align}
\end{definition}
Since $\mathcal A=\mathcal M\mathcal Y$, $Q^2=Q$ and $\mathcal M(Q^\perp(\psi))=0$. Therefore $Q$ is the orthogonal projection from $\mathcal D^{1,2}$ onto $\mathscr Z_{loc}$ with respect to the inner product $(u,v):=\int_{\mathbb R^n}\nabla u\cdot\nabla v$.

Using the linear theory established, we can show that every function in $\ker L_k$ can be determined by its local kernel part.
\begin{lemma}\label{lem:local-decomp}
$Q$ is injective on the kernel space $\ker L_k$.
\end{lemma}
\begin{proof}
Since $\ker L_k\subset \mathcal D^{1,2}$ by definition, if $\psi\in\ker L_k$ and
$Q(\psi)=0$, then $\mathcal M(\psi)=0$, so Lemma~\ref{lem:projected-injectivity} gives $\psi=0$.

\end{proof}

Define the geometric coefficient space
\begin{equation*}
\mathscr G:=\{\mathcal A^{-1}\mathcal M(z):z\in\mathscr Z\}.
\end{equation*}
Since $Q|_{\mathscr Z}$ is injective, we have $\dim\mathscr G=\dim\mathscr Z$.

\begin{definition}
\label{def:effective-coefficient-map}
For each fixed $k$ sufficiently large, and any $q\in\mathbb C^{(n+1)(2k+1)}$, we define
\begin{equation*}
\Psi (q) := \mathscr R\bigl(-L_k\mathcal Y(q)\bigr),\quad \mathcal C(q):=\mathscr C\bigl(-L_k\mathcal Y(q)\bigr).
\end{equation*}
\end{definition}
This is well defined, since $-L_k\mathcal Y(q)$ is continuous and decays as
$O(|x|^{-n-2})$, hence it belongs to $L^{2n/(n+2)}$ and Proposition~\ref{prop:project-linear} applies.
Moreover, 
\begin{align*}
L_k\bigl(\mathcal Y(q)+\Psi(q)\bigr)
&=\sum_{l=0}^{2k}\sum_{\alpha=0}^n
\mathcal C(q)_{\alpha l}U_l^{p-1}Y_{\alpha l},\qquad
\mathcal M\bigl(\Psi(q)\bigr)=0.
\end{align*}

To prove nondegeneracy, it remains to establish the
following finite-dimensional statement.

\begin{lemma}[Finite-dimensional reduction]
\label{lem:finite-dimensional-reduction}
We have
\begin{align}\label{GinC}
\mathscr G\subset\ker\mathcal C.
\end{align}
Nondegeneracy is equivalent to proving
\begin{align}\label{C=G}
\ker\mathcal C=\mathscr G.
\end{align}
\end{lemma}
\begin{proof}
For every exact geometric Jacobi field $z\in\mathscr Z$, define its exact coefficient vector by
$q_z:=\mathcal A^{-1}\mathcal M(z)$.
Since $L_k z=0$, we have
\begin{equation*}
L_k(z-Qz)=-L_kQz=-L_k\mathcal Y(q_z).
\end{equation*}
Thus by the uniqueness of $\Psi(q_z)$ and $\mathcal C(q_z)$, we have
\begin{equation*}
\mathscr R\bigl(-L_k\mathcal Y(q_z)\bigr)=z-Qz\in\ker Q,\qquad \mathcal C(q_z)=0
\end{equation*}
solves the projected problem. Hence $q_z\in\ker\mathcal C$.
This proves \eqref{GinC}.

Assume that $L_k\psi=0$. Set $q:=\mathcal A^{-1}\mathcal M(\psi)$ and write
$\psi=\mathcal Y(q)+\psi^\perp$ where $\psi^\perp\in\ker Q$.
Then
\begin{equation*}
L_k\psi^\perp=-L_k\mathcal Y(q).
\end{equation*}
By uniqueness of the projected problem,
$\mathscr R\bigl(-L_k\mathcal Y(q)\bigr)=\psi^\perp$ and
$\mathcal C(q)=0$.
Therefore $q\in\ker\mathcal C$.
If we have \eqref{C=G},
then there exists $z\in\mathscr Z$ such that $q=q_z$.
Hence
\begin{equation*}
Q\psi=\mathcal Y(q)=\mathcal Y(q_z)=Qz.
\end{equation*}
Since $Q$ is injective on $\ker L_k$, then $\psi=z\in\mathscr Z$. This proves $\ker L_k=\mathscr Z$.

\end{proof}

Next we can do some simplifications. We split the $q$ of $\psi$ to center bubble part and ring bubbles part.
To that end, we define
\begin{equation}
\label{def:central-coefficient-projection}
P_{\mathrm c}:\mathbb C^{(n+1)(k+1)}\longrightarrow\mathbb C^{n+1}, \qquad P_{\mathrm c}q:=(q_{00},q_{10},\ldots,q_{n0}),
\end{equation}
to be the projection onto the coefficients associated with the central
bubble.  We also introduce
\begin{equation}
\label{def:central-geometric-spaces}
\mathscr Z_{\mathrm c} = \text{span}_{\mathbb C}\{z_0,z_1,z_2,z_3,\cdots, z_n\},\qquad \mathscr G_{\mathrm c} = \{\mathcal A^{-1}\mathcal M(z): z\in \mathscr Z_{\mathrm c}\}.
\end{equation}

By the weak interactions between the central bubble and the ring bubbles, we can reduce the problem to the ring bubble part. 
\begin{lemma}\label{lem:central-coefficient-isomorphism} For sufficiently large $k$, $P_{\mathrm c} :\mathscr G_{\mathrm c} \to \mathbb C^{n + 1}$ is an isomorphism.
\end{lemma}

\begin{proof}
For every $\zeta\in \{z_0,z_1,z_2,z_3,\cdots, z_n\}$, let $X_\zeta$ be the
corresponding infinitesimal conformal generator.  More precisely,
\begin{equation*}
X_{z_0} = \frac{n-2}{2}+x\cdot\nabla, \qquad X_{z_\alpha}=\partial_{x_\alpha}, \quad 1\leq\alpha\leq n.
\end{equation*}
Denote $\pi_\zeta=X_\zeta\widetilde\phi$. Using $z_\alpha=X_{z_\alpha}u_{*,k}+\pi_{z_\alpha}$, $P_c\mathcal A^{-1}\mathcal M(X_{z_\alpha}U_j)=\delta_{j0}\mathbf e_{\alpha0}$, we obtain
\begin{equation*}
\begin{aligned}
P_{\mathrm c}\mathcal A^{-1}\mathcal M(z_\alpha)
&=\mathbf e_{\alpha0}+P_{\mathrm c}\mathcal A^{-1}\mathcal M(\pi_{z_\alpha}),\qquad 0\leq\alpha\leq n.
\end{aligned}
\end{equation*}

Therefore, it suffices to show that $\|P_{\mathrm c}\mathcal A^{-1}\mathcal M(\pi_{z_\alpha})\|_{\ell^2}=o(1)$. 
Write $\mathcal M(\pi_\zeta)=(\mathcal M_{\mathrm c}(\pi_\zeta),\mathcal M_{\mathrm r}(\pi_\zeta))^T$ and $\mathcal A^{-1}\mathcal M(\pi_\zeta)=(d_{\mathrm c},d_{\mathrm r})^T$. 
Using the block decomposition of $\mathcal A$,
\begin{align*}
A_{\mathrm c\mathrm c}d_{\mathrm c}+A_{\mathrm c\mathrm r}d_{\mathrm r}
&=\mathcal M_{\mathrm c}(\pi_\zeta),
\\
A_{\mathrm r\mathrm c}d_{\mathrm c}+A_{\mathrm{rr}}d_{\mathrm r}
&=\mathcal M_{\mathrm r}(\pi_\zeta).
\end{align*}
Solving the second equation for $d_{\mathrm r}$ and substituting into
the first gives
\begin{equation}
P_{\mathrm c}\mathcal A^{-1}\mathcal M (\pi_\zeta) = d_{\mathrm c}
=
S_{\mathrm c}^{-1}
\left(
\mathcal M_{\mathrm c}(\pi_\zeta)
-
A_{\mathrm c\mathrm r}A_{\mathrm{rr}}^{-1}\mathcal M_{\mathrm r}(\pi_\zeta)
\right),
\end{equation}
where
$S_{\mathrm c} = A_{\mathrm c\mathrm c} - A_{\mathrm c \mathrm r}A_{\mathrm r\mathrm r}^{-1}A_{\mathrm r\mathrm c}$.
The estimate in Lemma~\ref{lem:local-Gram-matrix} gives $\|A_{\mathrm{rr}}^{-1}\|\leq C$ and $\|S_{\mathrm c}^{-1}\|\leq C$.
Therefore, to show that $\|P_{\mathrm c}\mathcal A^{-1}\mathcal M(\pi_{z_\alpha})\|_{\ell^2}=o(1)$, it suffices to prove
\begin{equation}\label{eq:Mc-central-geometric-bound}
\|\mathcal M_{\mathrm c}(\pi_\zeta)\|_{\mathbb C^{n+1}}=o(1),\qquad
\|A_{\mathrm c\mathrm r}A_{\mathrm{rr}}^{-1}\mathcal M_{\mathrm r}(\pi_\zeta)\|_{\mathbb C^{n+1}}=o(1).
\end{equation}

We have already derived 
\begin{equation}
\label{eq:central-geometric-phi-quantitative}
|\widetilde\phi(x)|
\leq
 Ck^{1-\frac nq}U_0(x)
 +Ck^{-\frac nq}\sum_{j=1}^{2k}U_j(x),
\end{equation}
for some $n/2<q<n$.

Let $X_\zeta^\dagger$ denote the formal $L^2$-adjoint of $X_\zeta$.
For example, $(X_{z_\alpha})^\dagger=-\partial_{x_\alpha}$ for $1\leq\alpha\leq n$,
while $(X_{z_0})^\dagger = -\frac{n+2}{2}-x\cdot\nabla$.
Integration by parts gives
\begin{equation}
\label{eq:central-geometric-integration-by-parts}
\mathcal M(\pi_\zeta)_{\alpha l}
=
\int_{\mathbb R^n}
U_l^{p-1}Y_{\alpha l}X_\zeta\widetilde\phi
=
\int_{\mathbb R^n}
X_\zeta^\dagger (U_l^{p-1}Y_{\alpha l})\,\widetilde\phi.
\end{equation}
Direct differentiation gives, for $0\leq \alpha \leq n$
\begin{align}
\label{eq:central-adjoint-profile}
\left|X_\zeta^\dagger (U_0^{p - 1}Y_{\alpha 0})\right|
&\leq CU_0^p,\qquad
\left|X_\zeta^\dagger (U_l^{p - 1}Y_{\alpha l})\right|
\leq C\mu^{-1}U_l^p,
\quad 1\leq l\leq 2k.
\end{align}

We first prove the first part of \eqref{eq:Mc-central-geometric-bound}. By
\eqref{eq:central-geometric-integration-by-parts},
\eqref{eq:central-adjoint-profile}, and
\eqref{eq:central-geometric-phi-quantitative},
\begin{align*}
\left|
\mathcal M(\pi_\zeta)_{\alpha0}
\right|
&\leq
Ck^{1-\frac nq}\int_{\mathbb R^n}U_0^{p+1}
+Ck^{-\frac nq}
\int_{\mathbb R^n}
U_0^p\sum_{j=1}^{2k}U_j\leq Ck^{1-\frac nq}.
\end{align*}
There are $n+1$ central indices. Hence
\[
    \|\mathcal M_c(\pi_\zeta)\|_{\mathbb C^{n+1}}\le \sqrt{n+1}\max_{0\le\alpha\le n}|\mathcal M(\pi_\zeta)_{\alpha 0}|\le Ck^{1-\frac nq}.
\]

For a ring index $1\leq l\leq 2k$, it is easy to see
\begin{align*}
\left|
\mathcal M(\pi_\zeta)_{\alpha l}
\right|
&\leq
C\mu^{-1}k^{1-\frac nq}
\int_{\mathbb R^n}U_l^pU_0
+
C\mu^{-1}k^{-\frac nq}
\int_{\mathbb R^n}
U_l^p\sum_{j=1}^{2k}U_j \leq
C\left(
\mu^{\frac{n-4}{2}}k^{1-\frac nq}
+
\mu^{-1}k^{-\frac nq}
\right).
\end{align*}
There are $2k(n+1)$ ring indices, and therefore
\begin{equation*}
\|\mathcal M_{\mathrm r}(\pi_\zeta)\|_{\ell^2} \leq C\sqrt{k}
\left(
\mu^{\frac{n-4}{2}}k^{1-\frac nq}
+
\mu^{-1}k^{-\frac nq}
\right).
\end{equation*}
Applying \eqref{eq:Gram-l2-mixed-block-norms} and $\|A_{\mathrm r\mathrm r}^{-1}\|\leq C(n)$, we get
\begin{align*}
 \|
 A_{\mathrm c\mathrm r}A_{\mathrm{rr}}^{-1}
 \mathcal M_{\mathrm r}(\pi_\zeta)
 \|_{\mathbb C^{n + 1}}
 &\leq
 Ck\mu^{\frac{n-2}{2}}
 \left(
 \mu^{\frac{n-4}{2}}k^{1-\frac nq}
 +
 \mu^{-1}k^{-\frac nq}
 \right)
\\
 &=
 C\left(
 k^{2-\frac nq}\mu^{n-3}
 +
 k^{1-\frac nq}\mu^{\frac{n-4}{2}}
 \right)\le Ck^{1-\frac nq}.
\end{align*}
This proves the second part of
\eqref{eq:Mc-central-geometric-bound}.
\end{proof}

For $i=1,2,3$ write $z_i^-:=z_i-\mathcal K z_i$. Kelvin invariance of $u_k$ gives the following identity by differentiating
$\mathcal K u_k=u_k$
\begin{equation*}
\mathcal K (\partial_{x_i}u_k)
=|x|^2\partial_{x_i}u_k
-2x_i\bigl(\alpha_nu_k+x\cdot\nabla u_k\bigr)
=z_{n+i}.
\end{equation*}
Therefore
\begin{equation}\label{eq:geometric-Kelvin}
\mathcal K z_i^-=-z_i^-.
\end{equation}

Define
\begin{equation*}
\begin{aligned}
\mathscr Z_{\mathrm r}=\operatorname{span}_{\mathbb C}\{&
 z_{n+4},\, z_1^-\pm iz_2^-,\, z_3^-,\, z_{n+5}\pm iz_{2n+3},\,
z_{n+\beta+2}\pm iz_{2n+\beta},\, z_{3n+\beta-3}:4\leq\beta\leq n\}.
\end{aligned}
\end{equation*}
Then apparently $\mathscr Z=\mathscr Z_c+\mathscr Z_r$. By Lemma~\ref{lem:local-decomp} and Lemma~\ref{lem:central-coefficient-isomorphism}, $P_c\mathcal A^{-1}\mathcal M$ is injective on $\mathscr Z_c$ for sufficiently large $k$. Consequently, $\mathscr Z_c\cap\mathscr Z_r=\{0\}$. Hence we can get the decomposition
\[
    \mathscr Z=\mathscr Z_c\oplus\mathscr Z_r.
\]

In fact, we can show that this is the decomposition of $\mathscr Z$ with respect to the projection $P_c\mathcal A^{-1}\mathcal M$.
\begin{lemma}
\label{lem:geometric-direct-sum}
For $\mathfrak a=0,1$ and all sufficiently large $k$,
\begin{equation*}
\mathcal A^{-1}\mathcal M(\mathscr Z_{\mathrm r})=\mathscr G\cap\ker P_{\mathrm c}.
\end{equation*}
\end{lemma}

\begin{proof}
We first derive that $\mathcal A^{-1}\mathcal M(\mathscr Z_{\mathrm r})\subset\mathscr G\cap\ker P_{\mathrm c}$. It suffices to show that $P_c\mathcal A^{-1}\mathcal M(\mathscr Z_r)=0$. By the bijectivity of $\mathcal Y$, this is equivalent to showing that for every $z_r\in \mathscr Z_r$, if we expand $Qz_r$ with respect to the local kernels, all the terms corresponding to the central terms vanish. This is attained by the symmetry of the central local kernels and the geometric kernels. 
Before analysing the symmetries, we first note that by the uniqueness of the orthogonal decomposition,
\begin{equation*}
\begin{aligned}
Q(\mathcal R v)&=\mathcal R Q(v),\qquad Q(\mathcal T v)=\mathcal T Q(v),
\\
Q(\mathcal K v)&=\mathcal K Q(v),\qquad
Q(\mathcal J_\beta v)=\mathcal J_\beta Q(v),\qquad \beta=2,4,\ldots,n.
\end{aligned}
\end{equation*}
These symmetries preserve $\operatorname{span}_{\mathbb C}\{Z_\alpha, 0\le\alpha\le n\}$ and permute $\operatorname{span}_{\mathbb C}\{Z_{\alpha l}, 0\le\alpha\le n, 1\le l\le 2k\}$.

For every $\alpha\ne 2$, since $z_{n+4}$ is odd under $J_2$, $(\mathcal A^{-1}\mathcal M(z_{n+4}))_{\alpha 0}=0$. The fact that $z_{n+4}$ is invariant under $\mathcal R$ and $\mathcal RZ_2=-\cos(2\pi/k)Z_1+\sin(2\pi/k)Z_2$ give $(\mathcal A^{-1}\mathcal M(z_{n+4}))_{20}=0$. Therefore, $P_c\mathcal A^{-1}\mathcal M(z_{n+4})=0$.

For every $\alpha\ne 0$ and $i=1,2,3$, the fact that $z_i^-$ is fixed by $\mathcal K$ and $Z_\alpha$ is odd under $\mathcal K$ give $(\mathcal A^{-1}\mathcal M(z_i^-))_{\alpha 0}=0$. By $R(z_1^-\pm iz_2^-)=e^{\pm2\pi i/k}(z_1^-+iz_2^-)$ and $\mathcal RZ_0=Z_0$, $(\mathcal A^{-1}\mathcal M(z_1^-\pm iz_2^-))_{00}=0$. Since $z_3^-$ is odd under $\mathcal T$ and $Z_0$ is invariant under $\mathcal T$, $(\mathcal A^{-1}\mathcal M(z_{3}))_{00}=0$. Therefore, we have $P_c\mathcal A^{-1}\mathcal M(z_1^-\pm iz_2^-)=0$ and $P_c\mathcal A^{-1}\mathcal M(z_3^-)=0$.

For $4\le\beta\le n$, $z_{n+\beta+2}\pm iz_{2n+\beta}$ and $z_{3n+\beta-3}$ are odd under $J_\beta$, but for every $\alpha\ne\beta$, $Z_\alpha$ is invariant under $J_\beta$. Hence $(\mathcal A^{-1}\mathcal M(z_{n+\beta+2}\pm iz_{2n+\beta}))_{\alpha 0}=0$ and $(\mathcal A^{-1}\mathcal M(z_{3n+\beta-3}))_{\alpha 0}=0$. By $R(z_{n+\beta+2}\pm iz_{2n+\beta})=e^{\pm2\pi i/k}(z_{n+\beta+2}\pm iz_{2n+\beta})$ and $\mathcal RZ_\beta=Z_\beta$, $(\mathcal A^{-1}\mathcal M(z_{n+\beta+2}\pm iz_{2n+\beta}))_{\beta0}=0$. Since $z_{3n+\beta-3}$ is odd under $\mathcal T$ and $Z_\beta$ is invariant under $\mathcal T$, $(\mathcal A^{-1}\mathcal M(z_{3n+\beta-3}))_{\beta0}=0$. Therefore, $P_c\mathcal A^{-1}\mathcal M(z_{n+\beta+2}\pm iz_{2n+\beta})=0$ and $P_c\mathcal A^{-1}\mathcal M(z_{3n+\beta-3})=0$. 

Finally, since $z_{n+5}\pm iz_{2n+3}$ is invariant under $\mathcal K$, $(\mathcal A^{-1}\mathcal M(z_{n+5}\pm iz_{2n+3}))_{00}=0$. For each $4\le \beta\le n$, the fact that $z_{n+5}\pm iz_{2n+3}$ is invariant under $J_\beta$ gives $(\mathcal A^{-1}\mathcal M(z_{n+5}\pm iz_{2n+3}))_{\beta0}=0$. $\mathcal R(z_{n+5}\pm iz_{2n+3})=e^{\pm 2\pi i/k}(z_{n+5}\pm iz_{2n+3})$ gives $(\mathcal A^{-1}\mathcal M(z_{n+5}\pm iz_{2n+3}))_{30}=0$. $\mathcal T(z_{n+5}\pm iz_{2n+3})=-e^{\pm i\mathfrak a\pi/k}(z_{n+5}\pm iz_{2n+3})$ gives $(\mathcal A^{-1}\mathcal M(z_{n+5}\pm iz_{2n+3}))_{10}=0$ and $(\mathcal A^{-1}\mathcal M(z_{n+5}\pm iz_{2n+3}))_{20}=0$. Therefore, $P_c\mathcal A^{-1}\mathcal M(z_{n+5}\pm iz_{2n+3})=0$.

Thus $P_{\mathrm c}\mathcal A^{-1}\mathcal M(z_{\mathrm r})=0$ for every $z_{\mathrm r}\in\mathscr Z_{\mathrm r}$. Therefore, $\mathcal A^{-1}\mathcal M(\mathscr Z_{\mathrm r})\subset\mathscr G\cap\ker P_{\mathrm c}$. Since for sufficiently large k, $\operatorname{dim}_\mathbb C(\mathcal A^{-1}\mathcal M(\mathscr Z_{\mathrm r}))=\operatorname{dim}_\mathbb C(\mathscr G\cap\ker P_{\mathrm c})$, $\mathcal A^{-1}\mathcal M(\mathscr Z_{\mathrm r})=\mathscr G\cap\ker P_{\mathrm c}$.
\end{proof}

Now we expand each geometric kernels in $\mathscr Z_r$ with respect to $\{Y_{\alpha j}:0\le\alpha\le n,0\le j\le 2k\}$, which is a basis of $\mathscr Z_{loc}$.
\begin{lemma}
\label{lem:geometric-kernel-projections}
For $\mathfrak a=0,1$ and all sufficiently large $k$, there are nonzero real coefficients
$a_0,a,b_\beta$ and $c_\beta$, with $4\leq\beta\leq n$ for $b_\beta$ and
$\beta\in\{0,4,\ldots,n\}$ for $c_\beta$, such that the following formulas hold.
\begin{subequations}
\label{eq:double-geometric-projections}
\begin{equation}
\label{eq:double-geometric-projections-positive}
\begin{aligned}
Q(z_{n+4})&=\frac{a_0}{\sqrt{2k}}\sum_{\mathsf{j},\sigma}Y_{2,\mathsf{j},\sigma},
\\
Q(z_1^-\pm iz_2^-)&=\frac{a}{\sqrt{2k}}\sum_{\mathsf{j},\sigma}
e^{\pm i\theta_{\mathsf{j},\sigma}}Y_{0,\mathsf{j},\sigma},
\\
Q(z_{n+\beta+2}\pm iz_{2n+\beta})&=\frac{b_\beta}{\sqrt{2k}}\sum_{\mathsf{j},\sigma}
e^{\pm i\theta_{\mathsf{j},\sigma}}Y_{\beta,\mathsf{j},\sigma}.
\end{aligned}
\end{equation}
\begin{equation}
\label{eq:double-geometric-projections-negative}
\begin{aligned}
Q(z_3^-)&=\frac{c_0}{\sqrt{2k}}\sum_{\mathsf{j},\sigma}\sigma Y_{0,\mathsf{j},\sigma},
\qquad
Q(z_{3n+\beta-3})&=\frac{c_\beta}{\sqrt{2k}}\sum_{\mathsf{j},\sigma}\sigma Y_{\beta,\mathsf{j},\sigma}.
\end{aligned}
\end{equation}
\end{subequations}
There are also coefficients $g_1,g_3\in\mathbb R$ and $g_2\in i\mathbb R$, with $g_3\ne0$, such that
\begin{equation}
\label{eq:projected-coupled-rotation}
Q(z_{n+5}\pm iz_{2n+3})=\frac1{\sqrt{2k}}\sum_{\mathsf{j},\sigma}
e^{\pm i\theta_{\mathsf{j},\sigma}}
\bigl(\sigma g_1Y_{1,\mathsf{j},\sigma}
\pm\sigma g_2Y_{2,\mathsf{j},\sigma}
+g_3Y_{3,\mathsf{j},\sigma}\bigr).
\end{equation}
For the listed geometric fields $z$, the vectors $q_z:=\mathcal A^{-1}\mathcal M(z)$ form a basis of
$\mathscr G\cap\ker P_{\mathrm c}$.
\end{lemma}

\begin{proof}
In the proof of Lemma~\ref{lem:geometric-direct-sum}, we have already shown that
$Q$ commutes with $\mathcal R,\mathcal T,\mathcal K,\mathcal J_\beta$, and for every listed function, the coefficient corresponding to the central bubble vanish. For each listed function $z$ set $q_z:=\mathcal A^{-1}\mathcal M(z)$ and use pair
notation for its satellite entries. All local fields and the Gram matrix are real, so $Q$ also
commutes with complex conjugation. We have
\begin{equation*}
\begin{aligned}
Y_{\alpha,\mathsf j+1,\sigma}\circ\mathcal R&=Y_{\alpha,\mathsf j,\sigma},
\\
Y_{\alpha,\mathsf j,-}\circ\mathcal T&=(-1)^{\delta_{\alpha3}}Y_{\alpha,\mathsf j,+},
\end{aligned}
\end{equation*}
where the second index is taken modulo $k$. Thus $\mathcal Rz=z$ implies $(q_z)_{\alpha,\mathsf j+1,\sigma}=(q_z)_{\alpha,\mathsf j,\sigma}$. If $\mathcal Rz=e^{\pm2\pi i/k}z$, then $(q_z)_{\alpha,\mathsf j+1,\sigma}=e^{\pm2\pi i/k}(q_z)_{\alpha,\mathsf j,\sigma}$. 

The field $z_{n+4}=-x_2z_1+x_1z_2$ is invariant under $\mathcal R$ and odd under
$\mathcal J_2$. This implies that for every $\alpha\ne 2$, $(q_{z_{n+4}})_{\alpha,\mathsf j,\sigma}=0$ and $(q_{z_{n+4}})_{2,\mathsf j+1,\sigma}=(q_{z_{n+4}})_{2,\mathsf j,\sigma}$. $\mathcal Tz_{n+4}=z_{n+4}$ implies $(q_{z_{n+4}})_{2,\mathsf j,+}=(q_{z_{n+4}})_{2,\mathsf j,+}$, giving the first formula in
\eqref{eq:double-geometric-projections-positive}.

By \eqref{eq:geometric-Kelvin}, for each $i=1,2,3$, $z_i^-$ is odd under $\mathcal K$, so for every $\alpha\ne 0$, $(q_{z_i^-})_{\alpha,\mathsf j,\sigma}=0$.
Differentiating the rotation and exchange symmetries of $u_k$ gives
\begin{align*}
\mathcal R(z_1^-\pm iz_2^-)&=e^{\pm2\pi i/k}(z_1^-\pm iz_2^-), 
&\mathcal Rz_3^-&=z_3^-,
\\
\mathcal T(z_1^-\pm iz_2^-)&=e^{\pm i\mathfrak a\pi/k}(z_1^-\pm iz_2^-),
&\mathcal Tz_3^-&=-z_3^-.
\end{align*}
This implies $(q_{z_1^-\pm iz_2^-})_{0,\mathsf j+1,\sigma}=e^{\pm 2\pi i/k}(q_{z_1^-\pm iz_2^-})_{0,\mathsf j,\sigma}$ and $(q_{z_3^-})_{0,\mathsf j+1,\sigma}=e^{\pm 2\pi i/k}(q_{z_3^-})_{0,\mathsf j,\sigma}$. Meanwhile, we have $(q_{z_1^-\pm iz_2^-})_{0,\mathsf j,+}=(q_{z_1^-\pm iz_2^-})_{0,\mathsf j,-}$ and $(q_{z_3^-})_{0,\mathsf j,+}=-(q_{z_3^-})_{0,\mathsf j,-}$. These give the asserted formulas for $z_1^-\pm iz_2^-$ and $z_3^-$.

Moreover, $\mathcal J_2Y_{0,1,+}=Y_{0,1,+}$.
Since $\mathcal J_2(z_1^-+iz_2^-)=z_1^--iz_2^-=\overline{z_1^-+iz_2^-}$, commutation of $Q$ with
$\mathcal J_2$ and conjugation shows that $(q_{z_1^-\pm iz_2^-})_{0,1,+}=\overline{(q_{z_1^-\pm iz_2^-})_{0,1,+}}$. This implies $a\in\mathbb R$.

For $4\leq\beta\leq n$, write
\begin{equation*}
z_{n+\beta+2}\pm iz_{2n+\beta}=(x_1\pm ix_2)z_\beta-x_\beta(z_1\pm iz_2),\qquad z_{3n+\beta-3}=x_3z_\beta-x_\beta z_3.
\end{equation*}
Both are odd under $\mathcal J_\beta$, so for every $\alpha\ne\beta$, $(q_{z_{n+\beta+2}\pm iz_{2n+\beta}})_{\alpha,\mathsf j,\sigma}=(q_{z_{3n+\beta-3}})_{\alpha,\mathsf j,\sigma}=0$. 
Moreover, we have
\begin{align*}
    \mathcal R(z_{n+\beta+2}\pm iz_{2n+\beta})&=e^{\pm 2\pi i/k}(z_{n+\beta+2}\pm iz_{2n+\beta}), & \mathcal R(z_{3n+\beta-3})&=z_{3n+\beta-3},\\
    \mathcal T(z_{n+\beta+2}\pm iz_{2n+\beta})&=z_{n+\beta+2}\pm iz_{2n+\beta},& \mathcal T(z_{3n+\beta-3})=-z_{3n+\beta-3}.
\end{align*}
The same argument as above gives the asserted formula for $z_{n+\beta+2}\pm iz_{2n+\beta}$ and $z_{3n+\beta-3}$.
Moreover, we have $\mathcal J_2Y_{\beta,1,+}=Y_{\beta,1,+}$ and $J_2(z_{n+\beta+2}\pm iz_{2n+\beta})=\overline{z_{n+\beta+2}\pm iz_{2n+\beta}}$. A similar argument implies $b_\beta\in\mathbb R$.

Finally, $z_{n+5}\pm iz_{2n+3}=(x_1\pm ix_2)z_3-x_3(z_1\pm iz_2)$ is invariant under $\mathcal K$ and
$\mathcal J_\beta$ for $\beta\geq4$. Thus $(q_{z_{n+5}\pm iz_{2n+3}})_{\beta,\mathsf j,\sigma}=0$ for every $\beta=0,4,\cdots,n$. It satisfies
\begin{equation*}
\begin{aligned}
\mathcal R(z_{n+5}\pm iz_{2n+3})&=e^{\pm2\pi i/k}(z_{n+5}\pm iz_{2n+3}),
\\
\mathcal T(z_{n+5}\pm iz_{2n+3})&=-e^{\pm i\mathfrak a\pi/k}(z_{n+5}\pm iz_{2n+3}).
\end{aligned}
\end{equation*}
The same argument gives the formula \eqref{eq:projected-coupled-rotation}.
Since $\mathcal J_2$ fixes $Y_{1,1,+},Y_{3,1,+}$ and reverses $Y_{2,1,+}$, and $\mathcal J_2(z_{n+5}\pm iz_{2n+3})=\overline{z_{n+5}\pm iz_{2n+3}}$.
A similar argument as above gives
$g_1,g_3\in\mathbb R$ and $g_2\in i\mathbb R$. 
The other coefficients in the asserted formula are real because their corresponding geometric kernel fields are real.

For every listed field, Lemma~\ref{lem:finite-dimensional-reduction} gives
$z=\mathcal Y(q_z)+\Psi(q_z)$. If any of $a_0,a,b_\beta,c_\beta$ vanished, the proven
formula would give $q_z=0$ and hence $z=0$, which is a contradiction. 
The same argument shows that $(g_1,g_2,g_3)$ is a nonzero vector.

To show $g_3\ne0$, note that if we denote $X_{z_{n+5}\pm iz_{2n+3}}=(x_1\pm ix_2)\partial_{x_3}-x_3(\partial_{x_1}\pm i\partial_{x_2})$ by $X$, $z_{n+5}\pm iz_{2n+3}=Xu_k=Xu_{*,k}+X\widetilde\phi$.
By the fact that $U_{\mathsf j,\sigma}$ is radial about $\xi_{\mathsf j,\sigma}$, $XU_{\mathsf j,\sigma}=X|_{\xi_{\mathsf j,\sigma}}U_{\mathsf j,\sigma}$. Moreover, $X|_{\xi_{\mathsf j,+}}$ is the directional derivative with respect to
$e^{\pm i\theta_{\mathsf j,+}}(\rho e_{3,\mathsf j,+}\mp i\tau e_{2,\mathsf j,+})$.
Thus the $(\mathsf j,+)$ coefficients of $X u_{*,k}$ in types $1,2,3$ are
$\mu^{-1}e^{\pm i\theta_{\mathsf j,+}}(0,\pm i\tau,-\rho)$.

\eqref{eq:ring-core-background-input} and \eqref{eq:packing} bound
$\widetilde\phi$ on $B_{j,k}$ for every $j=1,2,\cdots,2k$. On $\Omega$, \eqref{eq:central-geometric-phi-quantitative}
and \eqref{eq:packing} give the same bound. Hence $\|\widetilde\phi\|_{L^\infty}\leq C$.
Since $X$ has zero divergence, integration by parts give,
for $0\leq\alpha\leq n$ and $1\leq i\leq2k$,
\begin{equation*}
\begin{aligned}
\left|\mathcal M(X\widetilde\phi)_{\alpha i}\right|
&\leq C\int_{\mathbb R^n}\left|X(U_i^{p-1}Y_{\alpha i})\right|
\leq C\mu^{\frac{n-4}{2}}.
\end{aligned}
\end{equation*}
Apply $\mathcal A^{-1}\mathcal M$ to $z_{n+5}\pm iz_{2n+3}=X u_{*,k}+X\widetilde\phi$.
Since $P_c\mathcal A^{-1}M(z_{n+5}\pm iz_{2n+3})=0$ and $P_c\mathcal A^{-1}M(X u_{*,k})=0$, the uniform $\ell^\infty$ bound
for the $\mathcal A^{-1}$ in Lemma~\ref{lem:local-Gram-matrix} gives
\begin{equation*}
\frac{\mu}{\sqrt{2k}}(g_1,\pm g_2,g_3)=(0,\pm i\tau,-\rho)+O(\mu^{\frac{n-2}{2}}).
\end{equation*}
Since $\rho\to1$, this proves $g_3\ne0$ for large $k$.

Lemma~\ref{lem:geometric-direct-sum} implies that for the listed functions $z$, the vectors $q_z$ form a basis of $\mathcal G\cap\ker P_c$.
\end{proof}

\section{Fourier decomposition of the ring interaction matrix}\label{sec:fourier}
In this section, the interaction matrices act on the ring subspace
$\ker P_{\mathrm c}\simeq\mathbb C^{(n+1)2k}$. The maps
$\mathcal Y$, $\Psi$, $\mathcal C$, and $\mathcal A$ retain their
definitions on the full coefficient space. A ring vector is inserted
into these maps by adjoining a zero central block.

Define the sesquilinear form
\begin{align*}
\mathcal B(v,w):=\int_{\mathbb R^n}L_kv\,\overline w.
\end{align*}
We encode the pairings of the corrected ring kernel functions
in a matrix acting on the ring coefficient space.

\begin{definition}
\label{def:corrected-interaction-matrix}
Let $\mathbf S:\ker P_{\mathrm c}\to\ker P_{\mathrm c}$ be the
linear operator determined by
\begin{equation*}
\langle\mathbf Sq,r\rangle
=\mathcal B\bigl(\mathcal Y(q)+\Psi(q),
                 \mathcal Y(r)+\Psi(r)\bigr)
\end{equation*}
for all $q,r\in\ker P_{\mathrm c}$, where the inner product is
linear in its first argument. Its kernel is
\begin{equation*}
\ker\mathbf S
=\bigl\{q\in\ker P_{\mathrm c}:\langle\mathbf Sq,r\rangle=0
\text{ for every }r\in\ker P_{\mathrm c}\bigr\}.
\end{equation*}
\end{definition}

For $0\leq\alpha,\beta\leq n$ and satellite indices $1\leq i,j\leq2k$, let $\mathbf e_{\alpha i}$ be the vector whose
$(\alpha,i)$ entry is 1 and other entries are zero. Define
\begin{equation}\label{def:sabij}
s_{ij}^{\alpha\beta}
:=\langle\mathbf S\mathbf e_{\beta j},\mathbf e_{\alpha i}\rangle
=\mathcal B\bigl(Y_{\beta j}+\Psi(\mathbf e_{\beta j}),Y_{\alpha i}+\Psi(\mathbf e_{\alpha i})\bigr).
\end{equation}

With this definition, we can reduce the finite dimensional problem to showing that the kernel of a finite dimensional matrix doesn't contain elements not generated by geometric kernels. And we only need to consider the ring part.
\begin{lemma}
\label{lem:pairing-nondegeneracy-equivalence}
For all sufficiently large $k$,
\begin{equation}
\label{eq:ring-kernel-obstruction}
\ker\mathbf S=\ker\mathcal C\cap\ker P_{\mathrm c}.
\end{equation}
Consequently, the solution $u_k$ is nondegenerate if and only if
\begin{equation*}
\ker\mathbf S=\mathscr G\cap\ker P_{\mathrm c}.
\end{equation*}
\end{lemma}
\begin{proof}
The projected equation and $\mathcal M(\Psi(r))=0$ give, for arbitrary
$q,r\in\mathbb C^{(n+1)(2k+1)}$,
\begin{equation}
\label{eq:corrected-pairing-full-moments}
\begin{aligned}
\mathcal B\bigl(\mathcal Y(q)+\Psi(q),\mathcal Y(r)+\Psi(r)\bigr)
&=\sum_i\sum_{\alpha=0}^n\mathcal C(q)_{\alpha i}
\int_{\mathbb R^n}U_l^{p-1}Y_{\alpha i}
\overline{\mathcal Y(r)+\Psi(r)}
\\
&=\sum_i\sum_{\alpha=0}^n\mathcal C(q)_{\alpha i}
\overline{(\mathcal A r)_{\alpha i}}
=\langle\mathcal C(q),\mathcal A r\rangle,
\end{aligned}
\end{equation}
where the inner product on the right is taken in the full coefficient space.
When $q,r\in\ker P_{\mathrm c}$, the left-hand side is
$\langle\mathbf Sq,r\rangle$.
In particular, $\ker\mathcal C\cap\ker P_{\mathrm c}\subset\ker\mathbf S$.

For the converse, fix $q\in\ker\mathbf S$ and set
$r_0=\mathcal A^{-1}\mathcal C(q)$. By Lemma~\ref{lem:central-coefficient-isomorphism}, there is a unique
$g_{\mathrm c}\in\mathscr G_{\mathrm c}$ such that
$P_{\mathrm c}g_{\mathrm c}=P_{\mathrm c}r_0$. Thus
\begin{equation*}
r:=r_0-g_{\mathrm c}\in\ker P_{\mathrm c}.
\end{equation*}
Write $g_{\mathrm c}=\mathcal A^{-1}\mathcal M(z_{\mathrm c})$ with
$z_{\mathrm c}\in\mathscr Z_{\mathrm c}$. The proof of
Lemma~\ref{lem:finite-dimensional-reduction} gives
$\mathcal Y(g_{\mathrm c})+\Psi(g_{\mathrm c})=z_{\mathrm c}$.
Since $L_kz_{\mathrm c}=0$, self-adjointness and
\eqref{eq:corrected-pairing-full-moments} imply
\begin{equation*}
\langle\mathcal C(q),\mathcal A g_{\mathrm c}\rangle=\mathcal B\bigl(\mathcal Y(q)+\Psi(q),z_{\mathrm c}\bigr)=0.
\end{equation*}
Testing against the admissible vector $r$ now yields
\begin{equation*}
0=\langle\mathbf Sq,r\rangle=\langle\mathcal C(q),\mathcal A(r_0-g_{\mathrm c})\rangle=\|\mathcal
C(q)\|_{\ell^2}^2.
\end{equation*}
Hence $\mathcal C(q)=0$, proving \eqref{eq:ring-kernel-obstruction}.

Finally, Lemma~\ref{lem:central-coefficient-isomorphism} gives the
algebraic direct sum
\begin{equation*}
\mathbb C^{(n+1)(2k+1)}=\ker P_{\mathrm c}\oplus\mathscr G_{\mathrm c}.
\end{equation*}
Since $\mathscr G_{\mathrm c}\subset\mathscr G\subset\ker\mathcal C$,
subtracting the unique vector in $\mathscr G_{\mathrm c}$ with the
same central entries shows that
\begin{equation*}
\ker\mathcal C=\mathscr G\quad\Longleftrightarrow\quad\ker\mathcal C\cap\ker P_{\mathrm c}=\mathscr G\cap\ker P_{\mathrm c}.
\end{equation*}
The asserted equivalence therefore follows from
\eqref{eq:ring-kernel-obstruction} and
Lemma~\ref{lem:finite-dimensional-reduction}.

\end{proof}

Write $q_{\alpha,\mathsf{j},\sigma}=q_{\alpha j}$ in pair notation.
For $q\in\ker P_{\mathrm c}$,
\begin{equation*}
(\mathbf Sq)_{\alpha,\mathsf{i},\sigma} := \langle \mathbf S q, \mathbf e_{\alpha i}\rangle 
=\sum_{\sigma'\in\{+,-\}}\sum_{\beta=0}^n\sum_{\mathsf{j}=1}^k
s_{(\mathsf{i},\sigma),(\mathsf{j},\sigma')}^{\alpha\beta}q_{\beta,\mathsf{j},\sigma'}.
\end{equation*}
To further analyse the matrix $\mathcal S$, we note that it's a cyclic matrix. Since $\mathcal B(\mathcal Ru,\mathcal Rv)=\mathcal B(u,v)$,
\begin{equation*}
s_{(\mathsf{i}+1,\sigma),(\mathsf{j}+1,\sigma')}^{\alpha\beta}
=s_{(\mathsf{i},\sigma),(\mathsf{j},\sigma')}^{\alpha\beta},
\end{equation*}
where the polygon indices are taken modulo $k$.

Therefore, we can use discrete Fourier transform to diagonize the block for fixed $\alpha,\sigma$. Indeed, for $\sigma\in\{-1,+1\}$, the vectors $k^{-1/2}(e^{im\theta_{\mathsf{j},\sigma}})_{\mathsf{j}=1}^k$,
$0\leq m\leq k-1$, form an orthonormal basis of $\mathbb C^k$. 
Transforming the original coordinate $\{q_{\alpha,j,\sigma}\}$ with respect to this basis gives
\begin{equation}
\label{eq:coefficient-Fourier}
\begin{aligned}
\widehat q_m^{\,\alpha,\sigma}
&=\frac{1}{\sqrt k}\sum_{\mathsf{j}=1}^k q_{\alpha,\mathsf{j},\sigma}e^{-im\theta_{\mathsf{j},\sigma}},
\qquad
q_{\alpha,\mathsf{j},\sigma}
=\frac{1}{\sqrt k}\sum_{m=0}^{k-1}\widehat q_m^{\,\alpha,\sigma}e^{im\theta_{\mathsf{j},\sigma}},
\end{aligned}
\end{equation}
where $\{\widehat q^{\alpha,\sigma}_m\}$ denotes the new coordinate. Moreover, we call $m$ the frequency.

In particular, if for any $m'\ne m$, $\widehat q_{m'}^{\alpha,\sigma}=0$, then
$q_{\alpha,\mathsf{j},\sigma}=k^{-1/2}\widehat q_m^{\,\alpha,\sigma}e^{im\theta_{\mathsf{j},\sigma}}$. In this case, we will call $q$ is supported at frequency $m$.
For a fixed $\sigma\in\{-1,+1\}$, we collect coefficients after Fourier transform at frequency $m$ in a column vector
\begin{equation*}
\widehat q_m^{\,\sigma}:=\bigl(\widehat q_m^{\,0,\sigma},\ldots,\widehat q_m^{\,n,\sigma}\bigr)^{\mathsf T}.
\end{equation*}

Moreover, if we set
\begin{equation*}
M_m^{\sigma\sigma'}=
\left(
\sum_{\mathsf{j}=1}^{k} s_{(1,\sigma),(\mathsf{j},\sigma')}^{\alpha\beta}
e^{im(\theta_{\mathsf{j},\sigma'}-\theta_{1,\sigma})}
\right)_{\alpha,\beta=0}^n,
\end{equation*}
then
\begin{equation*}
\sum_{\mathsf{j}'=1}^k s_{(\mathsf{i},\sigma),(\mathsf{j}',\sigma')}^{\alpha\beta}
e^{im\theta_{\mathsf{j}',\sigma'}}=\sum_{\mathsf{j}=1}^k s_{(\mathsf{i},\sigma),(\mathsf{i}+\mathsf{j}-1,\sigma')}^{\alpha\beta}
e^{im\theta_{\mathsf{i}+\mathsf{j}-1,\sigma'}}
=e^{im\theta_{\mathsf{i},\sigma}}(M_m^{\sigma\sigma'})_{\alpha\beta}.
\end{equation*}
Thus for any $q$ supported at frequency $m$, we can derive
\begin{equation*}
(\mathbf Sq)_{\alpha,\mathsf{i},\sigma}
=\frac{e^{im\theta_{\mathsf{i},\sigma}}}{\sqrt{k}}
\sum_{\sigma'\in\{+,-\}}\sum_{\beta=0}^n(M_m^{\sigma\sigma'})_{\alpha\beta}\widehat q_m^{\,\beta,\sigma'} .
\end{equation*}
Note that in this case $Sq$ is also supported at frequency $m$.  Write
$\widehat q_m:=(\widehat q_m^{\,+},\widehat q_m^{\,-})$.
Applying a discrete Fourier transform to the equation above yields
\begin{equation}
\label{eq:fourier-ring-action}
\widehat{(\mathbf S q)}_m=\mathcal S_m^{\mathrm r}\widehat q_m,\qquad
\mathcal S_m^{\mathrm r}=
\begin{pmatrix}
M_m^{++} & M_m^{+-}
\\
M_m^{-+} & M_m^{--}
\end{pmatrix}.
\end{equation}
Thus the discrete Fourier transformation reduces the $2(n+1)k\times2(n+1)k$ matrix $\mathbf S$ to $k$ diagonal blocks of size $2(n+1)\times2(n+1)$, one for each frequency.
Since the Fourier transform is unitary and $\mathbf S$ is Hermitian, each $\mathcal S_m^{\mathrm r}$ is Hermitian.

By $\mathcal B(\mathcal Tu,\mathcal Tv)=\mathcal B(u,v)$, we can derive a relation between the blocks of $\mathcal S^r_m$ for each frequency $m$ so that we can further reduce the blocks of size $2(n+1)\times 2(n+1)$ to blocks of size $(n+1)\times(n+1)$. Set 
\[E=\operatorname{diag}(1,1,1,-1,1,\ldots,1).\]
\begin{lemma}
\label{lem:ring-fourier-exchange}
 For either configuration and each $m=0,\ldots,k-1$,
we have
\begin{equation}\label{eq:reduced-matrix}
\mathcal S_m^{\mathrm r}=
\begin{pmatrix}
M_m^{++} & M_m^{+-}
\\
(M_m^{+-})^* & EM_m^{++}E
\end{pmatrix}.
\end{equation}
Pullback by $\mathcal T$ has eigenvalue
$\epsilon e^{im\mathfrak a\pi/k}$ on the space $\{(\widehat q_m^{\,+},\widehat q_m^{\,-}):\widehat q_m^{\,-}=\epsilon E\widehat q_m^{\,+}\}$,
for each $\epsilon\in\{1,-1\}$. 
Each of these spaces is invariant under $\mathcal S_m^{\mathrm r}$, and the induced Hermitian matrix
on $\widehat q_m^{\,+}$ is
\begin{equation*}
\mathcal S_{m,\epsilon}^{\mathrm r}:=M_m^{++}+\epsilon M_m^{+-}E
=\bigl(s^{\alpha\beta}_{m,\epsilon}\bigr)_{\alpha,\beta=0}^n .
\end{equation*}
\end{lemma}

\begin{proof}
For a satellite index $j=(\mathsf j,\sigma)$, denote
\[
    j':=\begin{cases}
        (\mathsf j,-),&\quad \sigma=+,\\
        (\mathsf j+\mathfrak a,+),&\quad \sigma=-.
    \end{cases}
\]
Then by \eqref{eq:exchange}, $\mathcal T\xi_{j}=\xi_{j'}$.
Using the definition $e_{\alpha j}$ in
Section~\ref{sec:preliminary} and $\theta_{j'}\equiv\theta_j+\mathfrak a\pi/k\pmod{2\pi}$, we get
\begin{align*}
\mathcal T e_{1j}&=\rho^{-1}(r e^{i\theta_{j'}},-\sigma\tau,0)=e_{1j'},
\\
\mathcal T e_{2j}&=(i e^{i\theta_{j'}},0,0)=e_{2j'},
\\
\mathcal T e_{3j}&=\rho^{-1}(-\sigma\tau e^{i\theta_{j'}},-r,0)=-e_{3j'}.
\end{align*}
For $4\leq\alpha\leq n$, $\mathcal T e_{\alpha j}=e_{\alpha j'}$ since $\mathcal T$ fixes the
$x'$ coordinates. Since $U_{j'}\circ\mathcal T=U_j$ and $\mathcal T$ is orthogonal, differentiation gives
$\nabla U_{j'}(\mathcal T x)=\mathcal T\nabla U_j(x)$. 
By the definition \eqref{def:Yaj}, we can derive
\begin{equation}\label{eq:transform-Y}
Y_{\alpha j'}\circ\mathcal T=E_{\alpha\alpha}Y_{\alpha j},\qquad 0\leq\alpha\leq n .
\end{equation}

Note that $L_k(v\circ\mathcal T)=(L_kv)\circ\mathcal T$ by
orthogonality of $\mathcal T$ and the invariance of $u_k$. Moreover, by \eqref{eq:transform-Y}, changing variables $y=\mathcal Tx$ gives
\begin{equation*}
\mathcal M(v\circ\mathcal T)_{\alpha j}=\int_{\mathbb R^n}U_j^{p-1}Y_{\alpha j}(v\circ\mathcal T)
=E_{\alpha\alpha}\int_{\mathbb R^n}U_{j'}^{p-1}Y_{\alpha j'}v
=E_{\alpha\alpha}\mathcal M(v)_{\alpha j'} .
\end{equation*}
Consequently, $(\mathscr Rh)\circ\mathcal T$ satisfies the projected equation with
source $h\circ\mathcal T$ and zero moments. Uniqueness in Proposition~\ref{prop:project-linear}
gives $(\mathscr Rh)\circ\mathcal T=\mathscr R(h\circ\mathcal T)$. Taking $h=-L_kY_{\alpha j'}$ and using the linearity of $\mathscr R$ yields
\begin{equation*}
\Psi(\mathbf e_{\alpha j'})\circ\mathcal T=E_{\alpha\alpha}\Psi(\mathbf e_{\alpha j}).
\end{equation*}

Thus,
\begin{align*}
s_{i'j'}^{\alpha\beta}&=\mathcal B(Y_{\beta j'}+\Psi(\mathrm e_{\beta j'}),Y_{\alpha i'}+\Psi(\mathrm e_{\alpha i'}))\\
&=\mathcal B(\mathcal T(Y_{\beta j'}+\Psi(\mathrm e_{\beta j'})),\mathcal T(Y_{\alpha i'}+\Psi(\mathrm e_{\alpha i'})))\\
&=E_{\alpha\alpha}E_{\beta\beta}\mathcal B(Y_{\beta j}+\Psi(\mathrm e_{\beta j}),Y_{\alpha i}+\Psi(\mathrm e_{\alpha i}))\\
&=E_{\alpha\alpha}E_{\beta\beta}s_{ij}^{\alpha\beta}.
\end{align*}
Therefore
\begin{equation*}
M_m^{--}=EM_m^{++}E,\qquad M_m^{-+}=EM_m^{+-}E=(M_m^{+-})^*,
\end{equation*}
where the last identity follows from Hermitian symmetry. Substituting into \eqref{eq:fourier-ring-action}
gives \eqref{eq:reduced-matrix}. 

Let $q$ be supported at frequency $m$ and let $q'=\mathcal A^{-1}\mathcal M(\mathcal Y(q)\circ\mathcal T)$. Since $Y_{\alpha j'}\circ\mathcal T=E_{\alpha\alpha}Y_{\alpha j}$,
\begin{align*}
q'_{\alpha j}
&=E_{\alpha\alpha}q_{\alpha j'}
=\frac{e^{im\theta_{j'}}}{\sqrt{k}}E_{\alpha\alpha}\widehat q_m^{\,\alpha,-\sigma}
=\frac{e^{im\theta_j}}{\sqrt{k}}e^{im\mathfrak a\pi/k}E_{\alpha\alpha}\widehat q_m^{\,\alpha,-\sigma}.
\end{align*}
The last equality uses $\theta_{j'}\equiv\theta_j+\mathfrak a\pi/k\pmod{2\pi}$. Thus $q'$ is also
supported at frequency $m$, and 
\begin{equation*}
\widehat{q'}_m=e^{im\mathfrak a\pi/k}\bigl(E\widehat q_m^{\,-},E\widehat q_m^{\,+}\bigr).
\end{equation*}
By $E^2=I$ and the above equation, we can show that the pullback by $\mathcal T$ has eigenvalue
$\epsilon e^{im\mathfrak a\pi/k}$ on the space $\{(\widehat q_m^{\,+},\widehat q_m^{\,-}):\widehat q_m^{\,-}=\epsilon E\widehat q_m^{\,+}\}$.

On this eigenspace, the upper component of $\mathcal S_m^{\mathrm r}\widehat q_m$ is
$M_m^{++}\widehat q_m^{\,+}+\epsilon M_m^{+-}E\widehat q_m^{\,+}
=\mathcal S_{m,\epsilon}^{\mathrm r}\widehat q_m^{\,+}$. The lower component is
\begin{align*}
M_m^{-+}\widehat q_m^{\,+}+\epsilon M_m^{--}E\widehat q_m^{\,+}
&=EM_m^{+-}E\widehat q_m^{\,+}+\epsilon EM_m^{++}\widehat q_m^{\,+}
=\epsilon E\mathcal S_{m,\epsilon}^{\mathrm r}\widehat q_m^{\,+}.
\end{align*}
Thus the output satisfies the same exchange relation as the input. 

In the end, we have
\[
    (\mathcal S_{m,\epsilon}^r)^*=(M_m^{++})^*+\epsilon E(M_m^{+-})^*=M_m^{++}+\epsilon E^2M_m^{+-}E=M_m^{++}+\epsilon M_m^{+-}E=\mathcal S_{m,\epsilon}^r.
\]
This proves that $\mathcal S_{m,\epsilon}^{\mathrm r}$ is Hermitian.

\end{proof}

\begin{lemma}
\label{lem:ring-fourier-kernel}
For $\mathfrak a=0,1$ and $q\in\ker P_{\mathrm c}$, $\mathbf Sq=0$ if and only if
\begin{equation}
\label{eq:ring-equation-explicit}
\mathcal S_m^{\mathrm r}\widehat q_m=0,\qquad 0\leq m\leq k-1.
\end{equation}
At each frequency $m=0,\ldots,k-1$, for any
$\widehat q_m=(\widehat q_m^{\,+},\widehat q_m^{\,-})\in\mathbb C^{2(n+1)}$,
\begin{equation}\label{eq:reduce-equation-exchange-symmetry}
\mathcal S_m^{\mathrm r}\widehat q_m=0
\quad\Longleftrightarrow\quad
\mathcal S_{m,\epsilon}^{\mathrm r}
\left(\frac{\widehat q_m^{\,+}+\epsilon E\widehat q_m^{\,-}}{2}\right)=0
\quad\text{for both }\epsilon\in\{1,-1\}.
\end{equation}
In particular, if $\widehat q_m^{\,-}=\epsilon E\widehat q_m^{\,+}$, then
$\mathcal S_m^{\mathrm r}\widehat q_m=0$ is equivalent to
$\mathcal S_{m,\epsilon}^{\mathrm r}\widehat q_m^{\,+}=0$.
The full matrix $\mathcal S_m^{\mathrm r}$ is invertible if and only if both
$\mathcal S_{m,+}^{\mathrm r}$ and $\mathcal S_{m,-}^{\mathrm r}$ are invertible.
\end{lemma}

\begin{proof}
For $q,r\in\ker P_{\mathrm c}$, orthogonality of the vectors $$k^{-1/2}(e^{im\theta_{\mathsf{j},\sigma}})_{\mathsf{j}=1}^k$$ and
\eqref{eq:coefficient-Fourier} give
\begin{align*}
\langle\mathbf Sq,r\rangle
&=\sum_{\alpha=0}^n\sum_{\mathsf{j},\sigma}
(\mathbf Sq)_{\alpha,\mathsf{j},\sigma}\overline{r_{\alpha,\mathsf{j},\sigma}}
=\sum_{m=0}^{k-1}\sum_{\alpha,\sigma}
\widehat{(\mathbf Sq)}_m^{\,\alpha,\sigma}
\overline{\widehat r_m^{\,\alpha,\sigma}}=\sum_{m=0}^{k-1}
\langle\mathcal S_m^{\mathrm r}\widehat q_m,\widehat r_m\rangle,
\end{align*}
where the last equality follows from \eqref{eq:fourier-ring-action}.
Since the Fourier transform is invertible, $\mathbf Sq=0$ is
equivalent to $\widehat{(\mathbf Sq)}_m=0$ for every $m$.
By \eqref{eq:fourier-ring-action}, we can deduce
in \eqref{eq:ring-equation-explicit}.

Since $E^2=I$, we can decompose $\widehat q_m$ as
\begin{equation*}
\begin{pmatrix}
\widehat q_m^{\,+}
\\
\widehat q_m^{\,-}
\end{pmatrix}
=\frac12
\begin{pmatrix}
\widehat q_m^{\,+}+E\widehat q_m^{\,-}
\\
E\widehat q_m^{\,+}+\widehat q_m^{\,-}
\end{pmatrix}
+\frac12
\begin{pmatrix}
\widehat q_m^{\,+}-E\widehat q_m^{\,-}
\\
-E\widehat q_m^{\,+}+\widehat q_m^{\,-}
\end{pmatrix}.
\end{equation*}
The first summand is in $\{(\widehat q_m^+,\widehat q_m^-):\widehat q_m^-=E\widehat q_m^+\}$, and the second is in $\{(\widehat q_m^+,\widehat q_m^-):\widehat q_m^-=-E\widehat q_m^+\}$. Since $\{(\widehat q_m^+,\widehat q_m^-):\widehat q_m^-=E\widehat q_m^+\}\cap\{(\widehat q_m^+,\widehat q_m^-):\widehat q_m^-=-E\widehat q_m^+\}=\{0\}$, this decomposition is unique.
By Lemma~\ref{lem:ring-fourier-exchange}, $\mathcal S_m^{\mathrm r}$ preserves both subspaces. Therefore, for $\epsilon\in\{-1,+1\}$,
\[
    \frac 12\mathcal S_m^r\begin{pmatrix}
        \widehat q_m^{\,+}+\epsilon E\widehat q_m^{\,-}\\
        \epsilon E\widehat q_m^{\,+}+\widehat q_m^{\,-}
    \end{pmatrix}=\begin{pmatrix}
        \mathcal S_{m,\epsilon}^r(\frac{\widehat q_m^{\,+}+\epsilon E\widehat q_m^{\,-}}2)\\
        \epsilon E\mathcal S_{m,\epsilon}^r(\frac{\widehat q_m^{\,+}+\epsilon E\widehat q_m^{\,-}}2)
    \end{pmatrix}
\]
The two equations above proves \eqref{eq:reduce-equation-exchange-symmetry}. The remaining assertions follows directly from this.
\end{proof}

By the Kelvin and reflection
symmetries of $\mathcal B$, we can further reduce each $\mathcal S_{m,\epsilon}^r$.
\begin{lemma}
\label{lem:ring-fourier-blocks}
For either configuration, each $m=0,\ldots,k-1$, and $\epsilon\in\{1,-1\}$, 
\begin{equation*}
\mathcal S_{m,\epsilon}^{\mathrm r}
=\bigl(s^{00}_{m,\epsilon}\bigr)
\oplus
\begin{pmatrix}
s^{11}_{m,\epsilon} & s^{12}_{m,\epsilon} & s^{13}_{m,\epsilon}\\
\overline{s^{12}_{m,\epsilon}} & s^{22}_{m,\epsilon} & s^{23}_{m,\epsilon}\\
s^{13}_{m,\epsilon} & \overline{s^{23}_{m,\epsilon}} & s^{33}_{m,\epsilon}
\end{pmatrix}
\oplus\operatorname{diag}_{4\leq\beta\leq n}\bigl(s^{\beta\beta}_{m,\epsilon}\bigr).
\end{equation*}
The diagonal entries and $s^{13}_{m,\epsilon}$ are real. The entries $s^{12}_{m,\epsilon}$ and
$s^{23}_{m,\epsilon}$ are purely imaginary. More explicitly, for each $\sigma\in\{+,-\}$,
\begin{equation}\label{eq:J2-symmetry}
(M_m^{+\sigma})_{\alpha\beta}=
\begin{cases}
\displaystyle\sum_{\mathsf{j}=1}^k s_{(1,+),(\mathsf{j},\sigma)}^{\alpha\beta}
\cos(m\theta_{\mathsf{j},\sigma}), & \alpha=\beta\ \text{or}\ (\alpha,\beta)=(1,3),\\[3pt]
\displaystyle i\sum_{\mathsf{j}=1}^k s_{(1,+),(\mathsf{j},\sigma)}^{\alpha\beta}
\sin(m\theta_{\mathsf{j},\sigma}), & (\alpha,\beta)\in\{(1,2),(2,3)\}.
\end{cases}
\end{equation}
In particular, $s_{0,\epsilon}^{12}=s_{0,\epsilon}^{23}=0$.

For all $0\leq\alpha,\beta\leq n$ and $1\leq m\leq k-1$, the entries satisfy
\begin{equation}\label{eq:frequency-entry-symmetry}
s^{\alpha\beta}_{k-m,\,(-1)^{\mathfrak a}\epsilon}=\overline{s^{\alpha\beta}_{m,\epsilon}}=(-1)^{\delta_{\alpha2}+\delta_{\beta2}}s^{\alpha\beta}_{m,\epsilon}.
\end{equation}

\end{lemma}

\begin{proof}
Recall that $s_{ij}^{\alpha\beta}=\mathcal B\bigl(Y_{\beta j}+\Psi(\mathbf e_{\beta j}),Y_{\alpha i}+\Psi(\mathbf e_{\alpha i})\bigr)$. 
The Kelvin and reflection symmetries of $u_k$ give
\begin{equation}\label{eq:paring-invariance}
\mathcal B(\mathcal K v,\mathcal K w)=\mathcal B(v,w),\qquad \mathcal B(\mathcal J_\gamma v,\mathcal J_\gamma w)=\mathcal B(v,w),\qquad \gamma\in\{2,4,\ldots,n\}.
\end{equation}

Applying these symmetries to the projected equation and its moment constraints shows that
$\Psi(\mathbf e_{\alpha j})$ has the same transformation law as $Y_{\alpha j}$,  which follows from uniqueness in Proposition~\ref{prop:project-linear}.

By \eqref{Kelvin-id}, the corrected field $Y_{\alpha i}+\Psi(\mathbf e_{\alpha i})$  is odd under $\mathcal K$ if $\alpha = 0$ and invariant under $\mathcal K$ if $\alpha = 1,\ldots,n$. For $4\leq\gamma\leq n$, the reflection $\mathcal J_\gamma$ fixes all $\xi_j$,
and the corrected field is odd under $\mathcal J_\alpha$ and invariant under $\mathcal J_\gamma$ for all $\gamma\ne\alpha$. Applying \eqref{eq:paring-invariance} gives
\begin{align*}
s_{ij}^{0\alpha}&=-s_{ij}^{0\alpha}=0,\qquad 1\leq\alpha\leq n,
\\
s_{ij}^{\gamma\alpha}&=-s_{ij}^{\gamma\alpha}=0,\qquad 4\leq\gamma\leq n,\quad \alpha\ne\gamma.
\end{align*}
By Hermitian symmetry of $\mathcal S$, the only possible non-vanishing off-diagonal entries for fixed $i,j$ are $s_{ij}^{12},s_{ij}^{23},s_{ij}^{13}$ and their transpose. 

Finally, for $j=(\mathsf j,\sigma)$, define
\[
    j^*:=\begin{cases}
        (2-\mathsf j,+),&\quad \sigma=+,\\
        (2-\mathsf j-\mathfrak a,-),&\quad \sigma=-.
    \end{cases}
\]
Then $\mathcal J_2\xi_j=\xi_{j^*}$. By \eqref{eq:double-centers}, $\theta_{\mathsf{j}^*,\sigma}\equiv-\theta_{\mathsf{j},\sigma}\pmod{2\pi}$.
The definition of $Y_{\alpha,\mathsf j,\sigma}$ gives
\begin{equation*}
\mathcal J_2Y_{\alpha,\mathsf{j},\sigma}=(-1)^{\delta_{\alpha 2}}Y_{\alpha,\mathsf{j}^*,\sigma}.
\end{equation*}
The corrections $\Psi(\mathbf e_{\alpha i})$ obey the same identity. Invariance of $\mathcal B$ therefore gives
\begin{equation*}
s_{(1,+),(\mathsf{j},\sigma)}^{\alpha\beta}=(-1)^{\delta_{\alpha 2}+\delta_{\beta 2}}s_{(1,+),(\mathsf{j}^*,\sigma)}^{\alpha\beta}.
\end{equation*}
Since $\theta_{1,+}=0$, averaging the Fourier sum with its reindexing by $\mathsf{j}^*$ gives
\begin{equation*}
(M_m^{+\sigma})_{\alpha\beta}=\frac12\sum_{\mathsf{j}=1}^k s_{(1,+),(\mathsf{j},\sigma)}^{\alpha\beta}\bigl(e^{im\theta_{\mathsf{j},\sigma}}+(-1)^{\delta_{\alpha 2}+\delta_{\beta 2}}e^{-im\theta_{\mathsf{j},\sigma}}\bigr).
\end{equation*}
This gives \eqref{eq:J2-symmetry}. $s^{13}_{m,\epsilon}\in\mathbb R$ and $s_{m,\epsilon}^{12},s_{m,\epsilon}^{23}\in i\mathbb R$ follows from \eqref{eq:J2-symmetry} and the fact that $s_{(1,+),(j,\sigma)}^{\alpha\beta}\in\mathbb R$.

For $1\leq m\leq k-1$, the angles in \eqref{eq:double-centers} satisfy
\begin{equation*}
e^{i(k-m)\theta_{\mathsf j,+}}=e^{-im\theta_{\mathsf j,+}},\qquad e^{i(k-m)\theta_{\mathsf j,-}}=(-1)^{\mathfrak a}e^{-im\theta_{\mathsf j,-}}.
\end{equation*}
Using the reality of $s_{ij}^{\alpha\beta}$ in the defining Fourier sums therefore yields the matrix identities
\begin{equation*}
M_{k-m}^{++}=\overline{M_m^{++}},\qquad M_{k-m}^{+-}=(-1)^{\mathfrak a}\overline{M_m^{+-}}.
\end{equation*}
It follows that
\begin{equation*}
\begin{aligned}
\mathcal S_{k-m,\,(-1)^{\mathfrak a}\epsilon}^{\mathrm r}
&=M_{k-m}^{++}+(-1)^{\mathfrak a}\epsilon M_{k-m}^{+-}E
\\
&=\overline{M_m^{++}}+\epsilon\overline{M_m^{+-}}E
=\overline{\mathcal S_{m,\epsilon}^{\mathrm r}}.
\end{aligned}
\end{equation*}
This proves the equality in \eqref{eq:frequency-entry-symmetry}.

\end{proof}

Now we try to derive the degeneracy of $\mathbf S$ coming from the geometric kernels. Indeed, applying Fourier transformation to each equations in Lemma~\ref{lem:geometric-kernel-projections}, we can readily derive
\begin{lemma}
\label{lem:projected-geometric-modes}
For $\mathfrak a=0,1$ and all sufficiently large $k$.
\begin{align*}
    (\widehat{q}_{z_{n+4}})_{0}^{2,\sigma}=\frac{a_0}{\sqrt{2}},\quad (\widehat{q}_{z_{3}^-})_{0}^{0,\sigma}=(-1)^\sigma \frac{c_0}{\sqrt{2}},\quad (\widehat{q}_{z_{3n+\beta-3}})_{0}^{\beta,\sigma}=\frac{c_\beta}{\sqrt{2}},\\
    (\widehat{q}_{z_1^-\pm iz_2^-})_{\pm 1}^{0,\sigma}=\frac{a}{\sqrt{2}},\quad (\widehat{q}_{z_{n+\beta+2}\pm iz_{2n+\beta}})_{\pm 1}^{\beta,\sigma}=\frac{b_\beta}{\sqrt{2}}.
\end{align*}
Moreover,
\[
    (\widehat{q}_{z_{n+5}\pm iz_{2n+3}})_{\pm 1}^{l,\sigma}=\frac{1}{\sqrt{2}}\begin{cases}
        (-1)^\sigma g_1,&\quad l=1,\\
        \pm(-1)^\sigma g_2,&\quad l=2,\\
        g_3,&\quad l=3.
    \end{cases}
\]

\end{lemma}

%
For every $z\in\mathscr Z_r$, $\mathcal S_m^r(\widehat q_z)_m=\mathbf Sq_z=0$. By \eqref{eq:reduce-equation-exchange-symmetry}, $\mathcal S_{m,\epsilon}^r\Big(\frac{(\widehat q_z)_m+\epsilon E(\widehat q_z)_m}{2}\Big)=0$. Therefore the lemma above gives
\begin{corollary}
\label{cor:geometric-symbol-zeros}
For $\mathfrak a=0,1$ and all sufficiently large $k$, the matrix $\mathcal S_{m,\epsilon}^r$ satisfies
\begin{equation}
\label{eq:double-geometric-symbol-zeros}
\begin{aligned}
s^{22}_{0,+}&=0,
\\
s^{\beta\beta}_{0,-}=s^{\beta\beta}_{1,+}=s^{\beta\beta}_{k-1,(-1)^{\mathfrak a}}&=0,
\qquad \beta\in\{0,4,\ldots,n\}.
\end{aligned}
\end{equation}
Moreover,
\begin{align*}
\bigl(s^{\alpha\beta}_{1,-}\bigr)_{\alpha,\beta=1}^3
\bigl(g_1,g_2,g_3\bigr)^{\mathsf T}&=0,
\\
\bigl(s^{\alpha\beta}_{k-1,(-1)^{\mathfrak a+1}}\bigr)_{\alpha,\beta=1}^3
\bigl(g_1,-g_2,g_3\bigr)^{\mathsf T}&=0,
\end{align*}
where $g_3\ne0$ and the coefficients are those in \eqref{eq:projected-coupled-rotation}.
\end{corollary}

\begin{theorem}\label{thm:rotation}
For either type and every $n\geq4$, if $k$ is sufficiently large, then
\begin{equation*}
\{\psi\in\mathcal D^{1,2}: L_k\psi=0,\ \mathcal R\psi=\psi,\ \mathcal J_2\psi=-\psi\}=\operatorname{span}\{\partial_\theta u_k\}.
\end{equation*}
Here $\partial_\theta=-x_2\partial_{x_1}+x_1\partial_{x_2}$.
\end{theorem}

\begin{proof}
Let $\Omega_k:=\{x:0<\arg\hat x<\pi/k\}$. We can define a bijection 
\[\begin{array}{rrcl}
    \mathcal M:&\{\psi\in\mathcal D^{1,2}: L_k\psi=0,\ \mathcal R\psi=\psi,\ \mathcal J_2\psi=-\psi\}&\to&\{\psi\in\mathcal D_0^{1,2}(\Omega_k):L_k\psi=0\}\\
    &\psi&\mapsto&\psi|_{\Omega_k},
\end{array}\]
which reduce the problem to that on $\Omega_k$.

Define
\begin{equation*}
\mathfrak q(v,w)=\int_{\Omega_k}\bigl(\nabla v\cdot\nabla w-p\gamma_n|u_k|^{p-1}vw\bigr),\qquad v,w\in\mathcal D^{1,2}_0(\Omega_k).
\end{equation*}
Exactly two points in $\xi_{j,\sigma}$ lie on the faces of $\Omega_k$. In the aligned case, both $\xi_{1,+}$ and
$\xi_{1,-}$ lie on $\theta=0$. In the staggered case, $\xi_{1,+}$ lies on $\theta=0$ and $\xi_{1,-}$ lies on
$\theta=\pi/k$.
For $v\in\mathcal D^{1,2}_0(\Omega_k)$, impose the two local moments
\begin{equation}\label{eq:local-moments}
\int_{\Omega_k} U_i^{p-1}Y_{2i}v=0,\qquad i=(1,+),(1,-).
\end{equation}
We show that $\mathfrak q$ is positive on $\{v\in\mathcal D_0^{1,2}(\Omega_k):\int_{\Omega_k} U_i^{p-1}Y_{2i}v=0,\ i=(1,+),(1,-)\}$ for all sufficiently large $k$.

Before proving this, we first establish an inequality to control the effect of the bubbles other than that near $\xi_{1,+}$ and $\xi_{1,-}$.
Indeed, combining estimates on bounded sets and at infinity, we can derive that on $\Omega_k$,
\[
    \sum_{\sigma\in\{+,-\}}\sum_{j=2}^nU_{j,\sigma}\le CU.
\]
The bubble decomposition and \eqref{eq:ring-core-correction-decay} therefore give on $\Omega_k$
\begin{equation*}
p\gamma_n|u_k(x)|^{p-1}\leq C(1+|x|)^{-4}
+C\sum_{\sigma=\pm1}\frac{\mu^2}{(\mu+|x-\xi_{1,\sigma}|)^4}.
\end{equation*}
The angular Poincar\'e inequality gives
\begin{equation*}
k^2\int_{\Omega_k}|\hat x|^{-2}v^2\leq\int_{\Omega_k}|\nabla v|^2.
\end{equation*}
Therefore, 
\begin{equation}\label{eq:tail-bound}
\begin{aligned}
\int_{\Omega_k\setminus\bigcup_{\sigma=\pm1}B(\xi_{1,\sigma},A\mu)}p\gamma_n|u_k|^{p-1}v^2
\leq&\ C\int_{\Omega_k}(1+|x|)^{-4}v^2\\&+C\sum_{\sigma=\pm 1}\int_{\Omega_k\setminus\bigcup_{\sigma=\pm1}B(\xi_{1,\sigma},A\mu)}\frac{\mu^2}{(\mu+|x-\xi_{1,\sigma}|)^4}v^2\\
\leq&\ C\int_{\Omega_k}|\hat x|^2v^2+C\sum_{\sigma=\pm 1}\int_{\Omega_k}A^{-2}|x-\xi_{1,\sigma}|^{-2}v^2\\
\leq&\ C(k^{-2}+A^{-2})\int_{\Omega_k}|\nabla v|^2.
\end{aligned}
\end{equation}

Now we prove the positivity of $\mathfrak q$ on the given function space. We prove by contradiction. Suppose positivity fails along a sequence, we denote the sequence by $\{v_k\}$ and rescale it so that $\int_{\Omega_k}|\nabla v_k|^2=1$. Then $\int_{\Omega_k}p\gamma_n|u_k|^{p-1}v^2\ge 1$.
Rescale the zero extension of $v$ about $\xi_{1,+}$ and $\xi_{1,-}$ as
\[
    \tilde v_{k,\sigma}(y):=\mu^\frac{n-2}2v(\xi_{1,\sigma}+\mu y),\qquad \sigma\in\{+,-\}.
\]
After taking a subsequence, $\tilde v_{k,\sigma}$ converge weakly
in $\mathcal D^{1,2}$ and strongly in $L^2_{\mathrm{loc}}$. We denote the limit by $\widetilde v_\sigma$.
Apparently $\tilde v_\sigma\in\mathcal D_0^{1,2}(H_\sigma)$, where $H_\sigma=\{y_2>0\}$ when $\mathfrak a=0$, and $H_\sigma=\{\sigma y_2>0\}$ when $\mathfrak a=1$. Rescaling \eqref{eq:local-moments} gives $\int_{\mathbb R^n}U^{p-1}Z_2\widetilde v_{k,\sigma}=0$. 
Since $U^{p-1}Z_2\in L^{2n/(n+2)}$, we have $\int_{\mathbb R^n}U^{p-1}Z_2 \widetilde v_\sigma=0$. 
In stereographic coordinates this is equivalent to $\int_{\mathbb S_+^n}\frac{Z_2}{U}\frac{\widetilde v_\sigma}{U}\mathrm d\mu_{g_{\mathbb S^n}}=0$. Since $Z_2/U$ spans the eigenfunction on $\mathcal D_0^{1,2}(\mathbb S_+^n)$ of $-\Delta_{\mathbb S^n}$ corresponding to its first eigenvalue $n$ and the second eigenvalue is $2(n+1)$, we have 
\[
    \int_{\mathbb S_+^n}|\nabla_{\mathbb S^n}(\widetilde v_\sigma/U)|^2\ge 2(n+1)\int_{\mathbb S^n}|\widetilde v_\sigma|^2.
\]
This is equivalent to
\[
    \int p\gamma_n U^{p-1}v_i^2\leq(1-c_n)\int|\nabla v_i|^2
\]
with $c_n=\frac{4}{n+4}>0$.

For every fixed $A$, the two balls $B(\xi_i,A\mu)$ are disjoint for large $k$.
Weak lower semicontinuity on these balls, followed by $A\to\infty$, gives
$\sum_\sigma\int|\nabla v_\sigma|^2\leq1$. On $B_A(0)$
$\mu^2 p\gamma_n|u_k(\xi_i+\mu\mathcal R_i y)|^{p-1}$ converges uniformly to $p\gamma_n U(y)^{p-1}$ by \eqref{eq:ring-core-background-input}.
Using \eqref{eq:tail-bound} and then sending $A\to\infty$ yields
\begin{equation*}
1\leq\lim_{k\to\infty}\int_{\Omega_k}p\gamma_n|u_k|^{p-1}v^2
=\sum_i\int_{\mathbb R^n}p\gamma_n U^{p-1}v_i^2
\leq(1-c_n)\sum_i\int_{\mathbb R^n}|\nabla v_i|^2
\leq1-c_n.
\end{equation*}
This is a contradiction.

Suppose $\{\psi\in\mathcal D_0^{1,2}(\Omega_k):L_k\psi=0\}$ has dimension at least two. A function $v$ such that $\mathfrak q(v,v)<0$, together with two
linearly independent functions in $\ker L_k$, would give a three-dimensional subspace on which $\mathfrak q\le 0$. This subspace contains a nonzero function $v_0$ with $\int_{\Omega_k}U_i^{p-1}Y_{2i}v=0$, a contradiction.
Thus in this case $\mathfrak q(v,v)\ge 0$ on $\mathcal D_0^{1,2}(\Omega_k)$. For a real kernel
function $v$ we have $\mathfrak q(|v|,|v|)=\mathfrak q(v,v)=0$. By nonnegativity,
testing the form on $|v|+t w$ for real $t$ shows that $|v|\in \ker L_k$.
The strong maximum principle gives $|v|>0$ in $\Omega_k$ whenever $v\ne0$. Take the two linearly independent functions $v_1,v_2$ in $\ker L_k$, then $\overline v:=v_1(x_0)v_2-v_2(x_0)v_1\in\ker L_k$ and $\overline v(x_0)=0$, where $x_0$ is any fixed point in $\Omega_k$. This is a contradiction. 
Apparently $\partial_\theta u_k\in \{\psi\in\mathcal D_0^{1,2}(\Omega_k):L_k\psi=0\}$. What's more, $\partial_\theta u_k\ne 0$ by Lemma~\ref{lem:geometric-kernel-projections}. Hence
\[
    \{\psi\in\mathcal D_0^{1,2}(\Omega_k):L_k\psi=0\}=\text{span}\{\partial_\theta u_k\}.
\]
Using $\mathcal M$, we can establish the desired conclusion.
\end{proof}

\section{Critical computations}\label{sec:transverse}

In this section, we shall compute the expansion of  $s^{\alpha \beta}_{ij}$. This leads to the expansion of $\mathcal S^{\mathrm r}_{m,\epsilon}$. Some extensive computations are deferred to the appendix.

For upper-ring indices $1\leq l\leq k$, we introduce
\begin{equation}\label{eq:double-interaction-weights}
\begin{aligned}
\sigma_l&:=1-\cos\theta_l,
\\
\kappa_l&:=\mu^{n-2}|d_{l1}|^{-n}
=(2r^2)^{-n/2}\mu^{n-2}\sigma_l^{-n/2},\qquad 2\leq l\leq k,
\\
\Lambda&:=\sum_{l=2}^k\sigma_l\kappa_l
\asymp_n\mu^{\frac{n-2}{2}}.
\end{aligned}
\end{equation}
We define
\begin{equation*}
\mathfrak c_n:=2^{\frac{n-2}{2}}\int_{\mathbb R^n}U^p,\qquad
\mathfrak b_n:=\gamma_n\mathfrak c_n(n-2),\qquad h:=2\tau.
\end{equation*}
and 
\begin{equation*}
\eta_k:=C_n
\begin{cases}
\sqrt\mu\log k,&n=4,
\\
\mu\log k,&n=5,
\\
\mu,&n\geq6,
\end{cases}
\qquad
\varepsilon_k:=\mu^{\min\{(n-3)/2,2\}}(\log k)^4.
\end{equation*}
The dimensional constant $C_n$ in $\eta_k$ is chosen sufficiently large. Obviously,
$\eta_k+\varepsilon_k\to0$ as $k \to 0$.
For the $Y$-basis, we define $\delta_1=0$ and $\delta_\alpha=1$ for $\alpha\in\{0,2,\ldots,n\}$. This notation is due to the decay rate of $Y_{\alpha i}$ for different $\alpha$.

The following lemma give the expansion of all $s^{\alpha \beta}_{ij}$, it plays central role in this section.
\begin{lemma}
\label{lem:offdiag}
For distinct satellite indices $i,j$, either choice of rings, and $2\leq\alpha,\beta\leq n$,
the corrected entries satisfy
\begin{equation}\label{eq:double-corrected-expansion}
\begin{aligned}
s_{ij}^{00}&=\mathfrak b_n\mu^n|d_{ij}|^{-n}+e_{ij}^{00}+t_{ij}^{00},
\\
s_{ij}^{11}&=\frac{\mathfrak b_n\alpha_n\rho^2}{2}\mu^{n-2}|d_{ij}|^{2-n}+e_{ij}^{11}+t_{ij}^{11},
\\
s_{ij}^{1\alpha}&=\mathfrak b_n\alpha_n\rho\mu^{n-1}(e_{\alpha j}\cdot d_{ij})|d_{ij}|^{-n}+e_{ij}^{1\alpha}+t_{ij}^{1\alpha},
\\
s_{ij}^{\alpha1}&=-\mathfrak b_n\alpha_n\rho\mu^{n-1}(e_{\alpha i}\cdot d_{ij})|d_{ij}|^{-n}+e_{ij}^{\alpha1}+t_{ij}^{\alpha1},
\\
s_{ij}^{\alpha\beta}&=\mathfrak b_n\mu^n|d_{ij}|^{-n}
\left(e_{\alpha i}\cdot e_{\beta j}
-n\frac{(e_{\alpha i}\cdot d_{ij})(e_{\beta j}\cdot d_{ij})}{|d_{ij}|^2}\right)+e_{ij}^{\alpha\beta}+t_{ij}^{\alpha\beta}.
\end{aligned}
\end{equation}
Here $e_{ij}^{\alpha\beta}$ denotes the raw remainder, and $t_{ij}^{\alpha\beta}$ is the correction
defined above. All entries and errors mixing type $0$ with another type vanish by Kelvin parity.
For all types $\alpha,\beta$ and every satellite $i$,
\begin{equation}\label{eq:pair-errors}
\sum_{\substack{1\leq j\leq2k\\j\ne i}}
|d_{ij}|^{\delta_\alpha+\delta_\beta}
\bigl(|e_{ij}^{\alpha\beta}|+|t_{ij}^{\alpha\beta}|\bigr)
\leq C_n(\eta_k+\varepsilon_k)\mu^{\delta_\alpha+\delta_\beta}\Lambda.
\end{equation}
For the opposite-ring part of a row,
\begin{equation}\label{eq:double-cross-error-row}
\sum_{\substack{j=(\mathsf j,-\sigma)\\1\leq\mathsf j\leq k}}
\Big(|e_{ij}^{00}|+|t_{ij}^{00}|
+\sum_{\alpha,\beta=2}^n
\bigl(|e_{ij}^{\alpha\beta}|+|t_{ij}^{\alpha\beta}|\bigr)\Big)
\leq C_n\mu^2\Lambda
\begin{cases}
h^2,&n\geq5,
\\
h,&n=4.
\end{cases}
\end{equation}
The mixed rows satisfy
\begin{equation}\label{eq:double-corrected-mixed-bounds}
\begin{aligned}
\sum_{j\ne i}|s_{ij}^{13}|&\leq C_n\mu\Lambda,
\qquad 
\sum_{\substack{j=(\mathsf j,\sigma)\\j\ne i}}|d_{ij}|
\bigl(|e_{ij}^{23}|+|t_{ij}^{23}|\bigr)
=o(\mu^2\Lambda).
\end{aligned}
\end{equation}
The type $1$ diagonal entry satisfies $|s_{ii}^{11}|=o(\Lambda)$.
All estimates are uniform in the output satellite $i$.
\end{lemma}

\begin{proof}
For $0\leq\alpha,\beta\leq n$ and satellite indices $1\leq i,j\leq2k$, define the raw interaction
entries and the correction entries by
\begin{align*}
n_{ij}^{\alpha\beta}&:=\mathcal B(Y_{\beta j},Y_{\alpha i}),
\qquad 
t_{ij}^{\alpha\beta}:=\mathcal B(\Psi(\mathbf e_{\beta j}),Y_{\alpha i}).
\end{align*}
The projected equation and $\mathcal M(\Psi(\mathbf e_{\alpha i}))=0$ give
$\mathcal B(Y_{\beta j}+\Psi(\mathbf e_{\beta j}),\Psi(\mathbf e_{\alpha i}))=0$. Expanding \eqref{def:sabij} yields
\begin{equation*}
s_{ij}^{\alpha\beta}=n_{ij}^{\alpha\beta}+t_{ij}^{\alpha\beta}.
\end{equation*}

The computation of $n_{ij}^{\alpha\beta}$ and $t_{ij}^{\alpha\beta}$ is quite involving. We defer it to the appendix \ref{sec:single-weight-estimates} and  Appendix~\ref{sec:matrix-estimates}. Here we just point out the origins of these estimates briefly.

Lemma~\ref{lem:double-raw-weights} in Appendix~\ref{sec:matrix-estimates} gives the principal terms
in \eqref{eq:double-corrected-expansion} and the stated bounds for the raw remainders.
The principal terms are the mixed parameter derivatives of
\begin{equation*}
\gamma_n\mathfrak c_n(\lambda_i\lambda_j)^{\frac{n-2}{2}}|\zeta_i-\zeta_j|^{2-n}
\end{equation*}
in the parameter family \eqref{eq:normalized-parameter-family}.
Proposition~\ref{prop:correction-general} in Appendix~\ref{sec:single-weight-estimates} gives
the corresponding correction bounds.
Adding the two sets of bounds and using $s_{ij}^{\alpha\beta}=n_{ij}^{\alpha\beta}+t_{ij}^{\alpha\beta}$
proves \eqref{eq:pair-errors}--\eqref{eq:double-corrected-mixed-bounds}.
The refined conclusions following \eqref{eq:double-cross-error-row} follow from
\eqref{eq:correction-cross-unweighted} and \eqref{eq:double-cross-raw-core-errors}.
For the diagonal, Lemma~\ref{lem:A11-diagonal-bound} and the correction bound give
\begin{equation*}
|s_{ii}^{11}|\leq|n_{ii}^{11}|+|t_{ii}^{11}|\leq|n_{ii}^{11}|+C_n\varepsilon_k\Lambda=o(\Lambda),
\end{equation*}
uniformly in $i$ by rotational and exchange symmetry.
The vanishing of the mixed type $0$ entries follows from the Kelvin identities used in
Lemma~\ref{lem:ring-fourier-blocks}.

\end{proof}

\subsection{Scalar Fourier symbols}\label{subsec:double-scalar}

For $\beta\in\{0,4,\ldots,n\}$, consider the diagonal entry $s^{\beta\beta}_{m,\epsilon}$ in exchange character
$\epsilon\in\{1,-1\}$. We will prove that geometric zeros in \eqref{eq:double-geometric-symbol-zeros} are the only ones.
Set
\begin{equation*}
\begin{aligned}
\Gamma_m&=\sum_{j=2}^k
s_{1j}^{\beta\beta}\bigl(1-\cos(m\theta_j)\bigr),
\quad 
\Upsilon_m=\sum_{j=k+1}^{2k}
s_{1j}^{\beta\beta}\bigl(1-\cos(m\theta_j)\bigr),
\quad 
B=\sum_{j=k+1}^{2k}s_{1j}^{\beta\beta}.
\end{aligned}
\end{equation*}
Writing out the two geometric zeros in \eqref{eq:double-geometric-symbol-zeros} gives
\begin{align*}
s^{\beta\beta}_{0,-1}
&=s_{11}^{\beta\beta}+\sum_{j=2}^ks_{1j}^{\beta\beta}
-\sum_{j=k+1}^{2k}s_{1j}^{\beta\beta}=0,
\\
s^{\beta\beta}_{1,+1}
&=s_{11}^{\beta\beta}+\sum_{j=2}^ks_{1j}^{\beta\beta}\cos\theta_j
+\sum_{j=k+1}^{2k}s_{1j}^{\beta\beta}\cos\theta_j=0.
\end{align*}
Subtracting the second identity from the first gives $0 = \Gamma_1+\Upsilon_1-2B$. Hence $2B=\Gamma_1+\Upsilon_1$.

Eliminating the diagonal with these two zeros gives the identities
\begin{align}\label{eq:scalar-plus}
s^{\beta\beta}_{m,+}
&=\sum_{j=2}^k
s_{1j}^{\beta\beta}\bigl(\cos(m\theta_j)-\cos\theta_j\bigr)+\sum_{j=k+1}^{2k}
s_{1j}^{\beta\beta}\bigl(\cos(m\theta_j)-\cos\theta_j\bigr)\notag\\
&=\Gamma_1+\Upsilon_1-\Gamma_m-\Upsilon_m.
\end{align}
\begin{equation}\label{eq:scalar-minus}
\begin{aligned}
s^{\beta\beta}_{m,-}
&=\sum_{j=2}^k
s_{1j}^{\beta\beta}\bigl(\cos(m\theta_j)-1\bigr)
-\sum_{j=k+1}^{2k}
s_{1j}^{\beta\beta}\bigl(\cos(m\theta_j)-1\bigr)\\
&=-\Gamma_m+\Upsilon_m.
\end{aligned}
\end{equation}

\begin{proposition}\label{prop:scalar-gap}
Let $n\geq4$. For either configuration and all sufficiently large $k$, every scalar coordinate
$\beta\in\{0,4,\ldots,n\}$, 
For $0\leq m\leq k-1$ and
$\epsilon\in\{+1,-1\}$,
\begin{equation*}
s^{\beta\beta}_{m,\epsilon}\ne0
\quad\text{if and only if}\quad
(m,\epsilon)\notin\bigl\{(0,-1),(1,+1),(k-1,(-1)^{\mathfrak a})\bigr\}.
\end{equation*}
\end{proposition}

\begin{proof}
Fix $\beta\in\{0,4,\ldots,n\}$. We prove their signs for $0\leq m\leq k/2$ using two estimates.

First, for the same-ring sum, using
$1-\cos(m\theta)\leq m^2(1-\cos\theta)$ and \eqref{eq:double-corrected-expansion} and \eqref{eq:pair-errors}, 
\begin{equation*}
\Gamma_m=\mathfrak b_n\mu^2\sum_{j=2}^k\kappa_j
(1-\cos(m\theta_j))
+o(\mu^2\Lambda)m^2
\end{equation*}
uniformly for $0\leq m \leq k/2$. For every fixed $m$, since $(1-\cos(m\theta))/(1-\cos\theta)\to m^2$,  we obtain
\begin{equation}\label{eq:gamma-limit}
\Gamma_m=\mathfrak b_n\mu^2\Lambda(m^2+o_m(1))
.
\end{equation}

Second, for the opposite ring, using
$1-\cos(m\theta)\leq m^2(1-\cos\theta)$ and \eqref{eq:double-corrected-expansion} and \eqref{eq:pair-errors}, 
\begin{align*}
    |\Upsilon_m| \leq C_n m^2\mu^2 \sum_{j = k+1}^{2k}|d_{1j}|^{-n}(1-\cos\theta_j)+ C_n(\eta_k+\varepsilon_k)\mu^2\Lambda = o(\mu^2 \Lambda)m^2.
\end{align*}


Fix an integer $M\geq3$, to be determined independently of $k$. For $0\leq m<M$, using \eqref{eq:scalar-plus}, \eqref{eq:gamma-limit} and the estimate for $\Upsilon_m$, we have
\begin{equation*}
\frac{s^{\beta\beta}_{m,+}}{\mathfrak b_n\mu^2\Lambda}=1-m^2+o_m(1),\qquad
\frac{s^{\beta\beta}_{m,-}}{\mathfrak b_n\mu^2\Lambda}=-m^2+o_m(1).
\end{equation*}
The errors tend to zero uniformly for $0\leq m<M$. Thus $s^{\beta\beta}_{0,+}>0$,
$s^{\beta\beta}_{m,+}<0$ for $2\leq m<M$, and $s^{\beta\beta}_{m,-}<0$ for $1\leq m<M$.
The two remaining symbols vanish by \eqref{eq:double-geometric-symbol-zeros}.

For $M\leq m\leq k/2$, 
\begin{align*}
    \Gamma_m \geq \mathfrak b_n\mu^2 \kappa_2 (1 - \cos(m \theta_2)) + o(\mu^2 \Lambda) m^2 \geq c_n  \mathfrak b_n \mu^2 \lambda m^2
\end{align*}
Since $\Gamma_1+\Upsilon_1\leq 2\mathfrak b_n\mu^2\Lambda$
for all sufficiently large $k$, both $\epsilon =\pm 1$ satisfy
\begin{equation*}
s^{\beta\beta}_{m,\epsilon}\leq \mathfrak b_n\mu^2\Lambda(2-c_nm^2),\qquad M\leq m\leq k/2.
\end{equation*}
Choose $M$ with $c_nM^2>2$. Then both $s^{\beta\beta}_{m,\pm1}$ are strictly negative throughout this range.

Finally, Lemma \ref{lem:ring-fourier-blocks} gives $s^{\beta\beta}_{k-m,\,(-1)^{\mathfrak a}\epsilon}
=s^{\beta\beta}_{m,\epsilon}$ for $1\leq m\leq k-1 $. This covers the remaining frequencies and gives exactly the three zeros in the statement.

\end{proof}

\subsection{The planar block and its determinant}\label{subsec:double-planar}

We now consider the Hermitian block on types $1$ and $2$,
\begin{equation*}
P_{m,\epsilon}:=(s^{\alpha\beta}_{m,\epsilon})_{\alpha,\beta=1,2}
=\begin{pmatrix}
s^{11}_{m,\epsilon}&s^{12}_{m,\epsilon}
\\
\overline{s^{12}_{m,\epsilon}}&s^{22}_{m,\epsilon}
\end{pmatrix}.
\end{equation*}
We estimate its entries and then prove a uniform negative bound for its determinant at every
nonzero frequency.

Write $\mathring{s}_{1j}^{\alpha\beta}$ for the principal term in
\eqref{eq:double-corrected-expansion}.

For opposite-ring sums, represent the angles in $[-\pi,\pi)$ and write
\begin{equation*}
D(\theta)^2:=h^2+4r^2\sin^2(\theta/2)\asymp(h+|\theta|)^2,
\qquad -\pi\leq\theta\leq\pi.
\end{equation*}
We first record the quadrature estimate used in this and the next subsection.

\begin{lemma}\label{lem:opposite-ring-quadrature}
Let $N\geq2$ be an integer, let $F$ be a $2\pi$ periodic function and $F\in W_{\mathrm{per}}^{N,1}(-\pi,\pi)$.
For every integer $m$ with $|m|\leq k/2$,
\begin{equation}\label{eq:angular-quadrature-error}
\begin{aligned}
&\left|\sum_{j=k+1}^{2k}F(\theta_j)
e^{im\theta_j}
-\frac{k}{2\pi}\int_{-\pi}^{\pi}F(\theta)e^{im\theta}\,d\theta\right|
\leq C_Nk^{1-N}\|D_\theta^NF\|_{L^1(-\pi,\pi)}.
\end{aligned}
\end{equation}
where $D_\theta^N F$ is the $N$-th derivative of $F$.

\end{lemma}

An easy consequence of the above lemma is  that the following is valid for $s\geq0$ and $N>s+1$:
\begin{equation}\label{eq:cross-principal-weighted-sums}
\sum_{j=k+1}^{2k}|\theta_j|^sD(\theta_j)^{-N}
\leq C_{N,s}kh^{s+1-N}.
\end{equation}

\begin{lemma}\label{lem:double-cross-tangential-sums}
Set
\begin{equation*}
C_m^{22}:=(M_m^{+-})_{22}
=\sum_{j=k+1}^{2k}s^{22}_{1j}\cos(m\theta_j).
\end{equation*}
Then $C_0^{22}=o(\mu^2\Lambda)$ and, uniformly for $0\leq m\leq k/2$,
\begin{equation*}
|C_m^{22}-C_0^{22}|=o(\mu^2\Lambda)m^2.
\end{equation*}
\end{lemma}

\begin{proof}
Consider $C_0^{22}$. Its exact principal part is $\mathring{s}_{1j}^{22}=J_h(\theta_j)$ where 
\begin{equation*}
J_h(\theta):=\cos\theta D(\theta)^{-n}
-nr^2\sin^2\theta D(\theta)^{-n-2}
=\frac{d}{d\theta}\bigl(\sin\theta D(\theta)^{-n}\bigr).
\end{equation*}
Thus $\int_{-\pi}^{\pi}J_h(\theta)\,d\theta=0$ exactly.
Since $|D_\theta^2J_h|\leq C_n(h+|\theta|)^{-n-2}$, we have
$\|D_\theta^2J_h\|_{L^1}\leq C_nh^{-n-1}$.
Lemma~\ref{lem:opposite-ring-quadrature} with $m=0$ and $N=2$ therefore gives
\begin{equation*}
\left|\mathfrak b_n\mu^n\sum_{j=k+1}^{2k}J_h(\theta_j)\right|
\leq C_n\mu^nkh^{1-n}(kh)^{-2}
\leq C_n\mu^2\Lambda(kh)^{-2}
=o(\mu^2\Lambda).
\end{equation*}
The unweighted bound \eqref{eq:double-cross-error-row} adds an error $o(\mu^2\Lambda)$.
Hence $C_0^{22}=o(\mu^2\Lambda)$.

Using $|J_h(\theta)|\leq C_nD^{-n}$ and
$1-\cos\theta\leq\theta^2/2$. Applying \eqref{eq:cross-principal-weighted-sums} with
$(s,N)=(2,n)$, we get
\begin{align*}
    \sum_{j=k+1}^{2k}(1-\cos\theta_j)|\mathring{s}_{1j}^{22}|\leq C_n\mu^nkh^{3-n}=o(\mu^2 \Lambda).
\end{align*}
Since $1-\cos\theta_j\leq C_n|d_{1j}|^2$, \eqref{eq:pair-errors} controls the remainders.
Thus
\begin{equation}\label{eq:double-cross-diagonal-weight}
\begin{aligned}
\sum_{j=k+1}^{2k}(1-\cos\theta_j)|s_{1j}^{22}|
&\leq C_n\mu^nkh^{3-n}
+C_n(\eta_k+\varepsilon_k)\mu^2\Lambda = o(\mu^2 \Lambda).
\end{aligned}
\end{equation}
Finally, \eqref{eq:double-cross-diagonal-weight} follows from $|C_m^{22}-C_0^{22}|
\leq m^2\sum_{j=k+1}^{2k}(1-\cos\theta_j)|s^{22}_{1j}|$.

\end{proof}

For $0\leq m\leq k-1$, define the same-ring Fourier sums
\begin{equation*}
\begin{aligned}
A_m&=\sum_{j=2}^k\sin\theta_j\sin(m\theta_j)\kappa_j,\qquad
B_m=\sum_{j=2}^k\sigma_j\cos(m\theta_j)\kappa_j,
\\
C_m&=\sum_{j=2}^k(n-1-\alpha_n\sigma_j)(1-\cos(m\theta_j))\kappa_j .
\end{aligned}
\end{equation*}
For $1\leq m\leq k-1$, we have
\begin{equation*}
 |A_m|\leq2m\Lambda,\qquad |B_m|\leq\Lambda,\qquad
 0<C_m\leq(n-1)m^2\Lambda.
\end{equation*}
The individual-sum estimates follow from $1-\cos(m\theta_j)\leq m^2\sigma_j$,
$|\sin(m\theta_j)|\leq m|\sin\theta_j|$, and $\sin^2\theta_j\leq2\sigma_j$. The last sum is positive
because $n-1-\alpha_n\sigma_j\geq1$ and $1-\cos(m\theta_2)>0$ for $1\leq m\leq k-1$.
\begin{lemma}\label{lem:double-planar-entries}
Uniformly for $0\leq m\leq k/2$ and $\epsilon\in\{+,-\}$,
\begin{equation}\label{eq:double-planar-entries}
\begin{aligned}
s^{11}_{m,\epsilon}&=\mathfrak b_n\alpha_n B_m+o(\Lambda),
\\
s^{12}_{m,\epsilon}&=-i\mathfrak b_n\mu\alpha_n A_m+o(\mu\Lambda)m,
\\
s^{22}_{m,\epsilon}&=\mathfrak b_n\mu^2C_m+o(\mu^2\Lambda)(1+m^2).
\end{aligned}
\end{equation}
\end{lemma}

\begin{proof}
Reflection and exchange symmetry give
\begin{equation*}
\begin{aligned}
s^{\alpha\alpha}_{m,\epsilon}
&=s^{\alpha\alpha}_{11}
+\sum_{j=2}^ks^{\alpha\alpha}_{1j}\cos(m\theta_j)
+\epsilon\sum_{j=k+1}^{2k}s^{\alpha\alpha}_{1j}
\cos(m\theta_j),\qquad \alpha=1,2,
\\
s^{12}_{m,\epsilon}
&=i\sum_{j=2}^ks^{12}_{1j}\sin(m\theta_j)
+i\epsilon\sum_{j=k+1}^{2k}s^{12}_{1j}
\sin(m\theta_j).
\end{aligned}
\end{equation*}
The same reflection identities give $s^{12}_{11}=0$.

For the $11$ entry, Lemma~\ref{lem:offdiag} gives $|s^{11}_{11}|=o(\Lambda)$.
In the same-ring sum, \eqref{eq:double-corrected-expansion} and the unweighted $11$ error bounds from  \eqref{eq:pair-errors} give
\begin{align*}
\sum_{j=2}^ks^{11}_{1j}\cos(m\theta_j) 
&=\mathfrak b_n\alpha_n r^2 B_m+O_n((\eta_k+\varepsilon_k)\Lambda).
\end{align*}
On the opposite ring, \eqref{eq:double-corrected-expansion} gives
$|\mathring{s}_{1j}^{11}|\leq C_n\mu^{n-2}D(\theta_j)^{2-n}$.
Hence \eqref{eq:cross-principal-weighted-sums} yields
\begin{equation*}
\sum_{j=k+1}^{2k}|\mathring{s}_{1j}^{11}| 
\leq C_n\mu^{n-2}kh^{3-n}\leq C_n\Lambda h^2.
\end{equation*}
The error sum is $O_n((\eta_k+\varepsilon_k)\Lambda)$ by \eqref{eq:pair-errors}.
Since $|B_m|\leq\Lambda$ and $r^2\to1$, the cosine formula at the beginning of this proof  yields
\begin{equation*}
s^{11}_{m,\epsilon}=\mathfrak b_n\alpha_n B_m+o(\Lambda),
\end{equation*}
uniformly for $0\leq m\leq k/2$ and $\epsilon\in \{+,-\}$.

Similarly, for $12$ the same-ring principal sine sum is 
\[\sum_{j = 2}^{k} \mathring{s}_{1j}^{12}\sin (m\theta_j)= -i\mathfrak b_n\mu\alpha_n r A_m.\]
The first-distance error bounds and $|\sin(m\theta)|\leq m|\sin\theta|$ bound the
same-ring error by $C_n(\eta_k+\varepsilon_k)\mu\Lambda m$.
On the opposite ring, the principal entry has magnitude at most
$C_n\mu^{n-1}|\sin\theta_j|D^{-n}$. Therefore,
\begin{equation*}
\begin{aligned}
\left|\sum_{j=k+1}^{2k}\mathring{s}_{1j}^{12}\sin(m\theta_j)\right|
&\leq C_n\mu^{n-1}m
\sum_{j=k+1}^{2k}\sin^2\theta_jD^{-n}
\\
&\leq C_n\mu^{n-1}mkh^{3-n}
\leq C_n\mu\Lambda h^2m
\end{aligned}
\end{equation*}
where we have used \eqref{eq:cross-principal-weighted-sums} with $(s,N)=(2,n)$.
The errors have the same bound as the same-ring errors, by \eqref{eq:pair-errors} and
$|\sin\theta_j|\leq C_n|d_{1j}|$.
Finally, using $|A_m|\leq2m\Lambda$, we obtain
\begin{align*}
\left|s^{12}_{m,\epsilon}+i\mathfrak b_n\mu\alpha_n A_m\right|
\leq C_n\mu\Lambda m
\left(|r-1|+h^2+\eta_k+\varepsilon_k\right)
=o(\mu\Lambda)m.
\end{align*}
This also holds at $m=0$, when both sides of the sine formula are zero.

Lemma~\ref{lem:double-cross-tangential-sums} gives
$C_0^{22}=o(\mu^2\Lambda)$ and $|C_m^{22}-C_0^{22}|=o(\mu^2\Lambda)m^2$,
uniformly in $m$.
Now subtract the exact identity $s^{22}_{0,+}=0$ from the formula at the beginning of this proof
\begin{equation*}
s^{22}_{m,\epsilon}
=\sum_{j=2}^ks^{22}_{1j}
\bigl(\cos(m\theta_j)-1\bigr)
+\epsilon(C_m^{22}-C_0^{22})+(\epsilon-1)C_0^{22}.
\end{equation*}
The principal same-ring sum is exactly $\mathfrak b_n\mu^2C_m$ by
\eqref{eq:double-corrected-expansion}. Since
$|\cos(m\theta)-1|\leq m^2(1-\cos\theta)$, its error is bounded by
$C_n(\eta_k+\varepsilon_k)\mu^2\Lambda m^2$.
Together with the two bounds for $C_m^{22}$, this proves
\begin{equation*}
s^{22}_{m,\epsilon}=\mathfrak b_n\mu^2C_m+o(\mu^2\Lambda)(1+m^2)
\end{equation*}
uniformly in $m$ and $\epsilon$, including the diagonal contribution.

\end{proof}

\begin{proposition}\label{prop:double-planar-determinant}
Uniformly for $1\leq m\leq k/2$ and $\epsilon\in\{+,-\}$,
\begin{equation*}
\det P_{m,\epsilon}\leq-c_n\mu^2\Lambda^2 m^2<0.
\end{equation*}
 In particular, $P_{m,\epsilon}$ is invertible.
\end{proposition}

\begin{proof}

We shall use the identity $1-\cos y = \frac12 y^2 R(y)^{-2}$
where  $R(y):=\frac{y}{(2\sin(y/2)}$, with $R(0)=1$. For $0\le y\le\pi$,
\begin{equation*}
R(y)=1+O(y^2),\qquad \frac{\sin y}{y}=1+O(y^2).
\end{equation*}

\noindent\emph{Expansion of $\Lambda$.}
Since $1-\cos(2\pi j/k)=\frac12(2\pi j/k)^2R(2\pi j/k)^{-2}$,
pairing the terms indexed by $j$ and $k-j$ for $1\le j<k/2$ gives
\begin{equation*}
\frac{\Lambda}{r^{-n}\mu^{n-2}(k/(2\pi))^{n-2}}=\sum_{1\le j<k/2}\frac{R(2\pi j/k)^{n-2}}{j^{n-2}}+O(k^{2-n}),
\end{equation*}
where the error term $O(k^{2-n})$ comes from $j=k/2$ when
$k$ is even. Replacing
$R(2\pi j/k)^{n-2}$ by $1$ and extending the sum to infinity
produces an additional error of size at most $C\delta_k$ where
\begin{equation*}
\delta_k:=\frac1{k^2}\sum_{1\le j\le k/2}j^{4-n}+\sum_{j>k/2}j^{2-n}=\begin{cases}
    O(k^{-1}),\quad n=4,
\\
    O(k^{-2}\log k),\quad n=5,
\\
    O(k^{-2}),\quad n\ge 6.
\end{cases}
\end{equation*}
The infinite sum is $\zeta(n-2)$ where $\zeta$ is the Riemann zeta function. Consequently,
\begin{equation*}
\Lambda=r^{-n}\mu^{n-2}\left(\frac{k}{2\pi}\right)^{n-2}\bigl(\zeta(n-2)+O(\delta_k)\bigr).
\end{equation*}

Define, for $0\le\theta\le\pi$,
\begin{equation*}
\Phi(\theta):=\sum_{j=1}^{\infty}\frac{1-\cos(j\theta)}{j^n}.
\end{equation*}
For the integer offset $j=\mathsf{l}-1$, we have $\sigma_{\mathsf{l}}\le C_n(j/k)^2$. We also have
\begin{equation*}
\Phi'(\theta)=\sum_{j=1}^{\infty}\frac{\sin(j\theta)}{j^{n-1}},\qquad \Phi''(\theta)=\sum_{j=1}^{\infty}\frac{\cos(j\theta)}{j^{n-2}}.
\end{equation*}
Both series converge uniformly for $n\ge4$.

We next expand $A_m$, $B_m$ and $C_m$.
\noindent\emph{Expansion of $A_m$.}
Pairing the terms indexed by $j$ and $k-j$ now gives
\begin{equation*}
\frac{A_m}{2r^{-n}\mu^{n-2}(k/(2\pi))^{n-1}}=\sum_{1\le j<k/2}\frac{R(2\pi j/k)^n}{j^{n-1}}\frac{\sin(2\pi j/k)}{2\pi j/k}\sin\!\left(\frac{2\pi jm}{k}\right).
\end{equation*}
We have
$R(y)^n\sin y/y=1+O(y^2)$ and $|\sin(2\pi jm/k)|\leq 2\pi jm/k$. 
Replace $R(2\pi j/k)\sin(2\pi j/k)$ by $1$ and add the omitted tail. 
\begin{align*}
    A_m &= r^{-n}\mu^{n-2}\left(\frac{k}{2\pi}\right)^{n-1} \sum_{1\leq j < k/2} \frac{1}{j^{n-1}}\sin\left(\frac{2\pi jm}{k}\right) + O\Big(\delta_k \frac{2\pi m}{k}\Big)\\
    &=2r^{-n}\mu^{n-2}\left(\frac{k}{2\pi}\right)^{n-1}\left(\Phi'\!\left(\frac{2\pi m}{k}\right)+O\!\left(\delta_k\frac{2\pi m}{k}\right)\right).
\end{align*}
where we have used the bound
\begin{equation*}
\frac{C_n}{k^2}\sum_{1\le j\le k/2}j^{3-n}\frac{2\pi jm}{k}+C_n\sum_{j>k/2}\frac{2\pi jm/k}{j^{n-1}}\le C_n\delta_k\frac{2\pi m}{k}.
\end{equation*}

\noindent\emph{Expansion of $B_m$.}
The same pairing yields
\begin{equation*}
\frac{B_m}{r^{-n}\mu^{n-2}(k/(2\pi))^{n-2}}=\sum_{1\le j<k/2}\frac{R(2\pi j/k)^{n-2}\cos(2\pi jm/k)}{j^{n-2}}+O(k^{2-n}).
\end{equation*}
The error term accounts for $j=k/2$ when $k$ is even. Similar to $A_m$, we obtain
\begin{equation*}
B_m=r^{-n}\mu^{n-2}\left(\frac{k}{2\pi}\right)^{n-2}\left(\Phi''\!\left(\frac{2\pi m}{k}\right)+O(\delta_k)\right).
\end{equation*}

\smallskip
\noindent\emph{Expansion of $C_m$.}
Using $\alpha_n=(n-2)/2$, pairing gives
\begin{equation*}
\begin{aligned}
&\frac{C_m}{2(n-1)r^{-n}\mu^{n-2}(k/(2\pi))^n}
\\
&=\sum_{1\le j<k/2}\frac{R(2\pi j/k)^n}{j^n}
\left(1-\frac{n-2}{2(n-1)}(1-\cos(2\pi j/k))\right)
\left(1-\cos\!\left(\frac{2\pi jm}{k}\right)\right)
\\
&\quad+O\!\left(k^{2-n}(m/k)^2\right).
\end{aligned}
\end{equation*}
The error term is the normalized contribution of $j=k/2$ when $k$
is even, bounded using $1-\cos(\pi m)\le 2$.
We have
\begin{equation*}
R(2\pi j/k)^n\left(1-\frac{n-2}{2(n-1)}(1-\cos(2\pi j/k))\right)=1+O((j/k)^2).
\end{equation*}
Moreover,
$1-\cos(2\pi jm/k)\le\frac12(2\pi jm/k)^2$. Hence the multiplier
error and the omitted tail are bounded by
\begin{equation*}
\frac{C_n}{k^2}\sum_{1\le j\le k/2}j^{2-n}\left(\frac{2\pi jm}{k}\right)^2+C_n\sum_{j>k/2}\frac{(2\pi jm/k)^2}{j^n}\le C_n\delta_k\left(\frac{2\pi m}{k}\right)^2.
\end{equation*}
The infinite sum is $\Phi(2\pi m/k)$. We conclude that
\begin{equation*}
C_m=2(n-1)r^{-n}\mu^{n-2}\left(\frac{k}{2\pi}\right)^n\left(\Phi\!\left(\frac{2\pi m}{k}\right)+O\!\left(\delta_k\left(\frac{2\pi m}{k}\right)^2\right)\right).
\end{equation*}
The estimates for $A_m$, $B_m$, and $C_m$ are uniform for
$1\le m\le k/2$.

Since $\alpha_n=(n-2)/2$, substitution of the expansions
of $A_m$, $B_m$, and $C_m$ gives
\begin{equation*}
\begin{aligned}
\alpha_n^2A_m^2-\alpha_n B_mC_m
&=(n-2)r^{-2n}\mu^{2(n-2)}\left(\frac{k}{2\pi}\right)^{2n-2}
\left(H\!\left(\frac{2\pi m}{k}\right)
+O\!\left(\delta_k\left(\frac{2\pi m}{k}\right)^2\right)\right),
\end{aligned}
\end{equation*}
where
\begin{equation*}
H(\theta):=(n-2)\Phi'(\theta)^2-(n-1)\Phi(\theta)\Phi''(\theta).
\end{equation*}
For $0<\theta<\pi$ the Laplace integral for $j^{-(n-3)}$ gives
\begin{equation*}
\begin{aligned}
\Phi'''(\theta)&=-\sum_{j=1}^{\infty}\frac{\sin(j\theta)}{j^{n-3}}
=-\frac{\sin\theta}{\Gamma(n-3)}
 \int_0^\infty\frac{t^{n-4}e^{-t}}{1-2e^{-t}\cos\theta+e^{-2t}}\,dt<0.
\end{aligned}
\end{equation*}

Now define
\begin{equation*}
\Psi(\theta):=\Phi'(\theta)^2-2\Phi(\theta)\Phi''(\theta).
\end{equation*}
Since $\Psi(0)=0$ and $\Phi(\theta)>0$ for $0<\theta\le\pi$, the $\Psi'(\theta)=-2\Phi(\theta)\Phi'''(\theta)>0$ on $(0,\pi)$.
Consequently,
\begin{equation*}
H(\theta) =\frac{n-1}{2}\Psi(\theta) +\frac{n-3}{2}\Phi'(\theta)^2>0, \qquad 0<\theta\le\pi.
\end{equation*}
Moreover, as $\theta\downarrow0$, we have $\Phi(\theta)\sim\frac{\zeta(n-2)}2\theta^2$,
$\Phi'(\theta)\sim\zeta(n-2)\theta$ and $\Phi''(\theta)\to\zeta(n-2)$, and hence
\begin{equation*}
\frac{H(\theta)}{\theta^2} \longrightarrow\frac{n-3}{2}\zeta(n-2)^2>0.
\end{equation*}
By continuity and compactness, there exists $a_n>0$ such that $H(\theta)\ge a_n\theta^2$ on $[0,\pi]$.

Finally, for sufficiently large $k$, this implies
\begin{equation*}
\begin{aligned}
\alpha_n^2A_m^2-\alpha_n B_mC_m
&\ge \frac{(n-2)a_n}{2}\,r^{-2n}\mu^{2(n-2)} \left(\frac{k}{2\pi}\right)^{2n-2}\left(\frac{2\pi m}{k}\right)^2
\\
&=\frac{(n-2)a_n}{2}\,r^{-2n}\mu^{2(n-2)} \left(\frac{k}{2\pi}\right)^{2n-4}m^2
\\
&\ge c_n\Lambda^{\,2}m^2.
\end{aligned}
\end{equation*}
To obtain the determinant of $P_{m,\epsilon}$, use \eqref{eq:double-planar-entries} and the
uniform bounds for $A_m,B_m,C_m$ stated above. For $1\leq m\leq k/2$,
\begin{equation*}
\begin{aligned}
\det P_{m,\epsilon}
=s^{11}_{m,\epsilon}s^{22}_{m,\epsilon}-|s^{12}_{m,\epsilon}|^2
&=\mathfrak b_n^2\mu^2
\bigl(\alpha_nB_mC_m-\alpha_n^2A_m^2\bigr)
+o(\mu^2\Lambda^2)m^2
\\
&\leq-c_n\mu^2\Lambda^2m^2<0.
\end{aligned}
\end{equation*}
Here the preceding lower bound absorbs the uniform error for sufficiently large $k$, after
decreasing $c_n$ if necessary. 

\end{proof}

\subsection{General estimates for the coupled Fourier blocks}\label{subsec:double-type3}

At every nonzero frequency, the planar invertibility established in
Subsection~\ref{subsec:double-planar} reduces the coupled block on coordinates $1,2,3$ to a
scalar Schur complement. We establish uniform bounds for the mixed entries $13$, $23$ and
the entry $33$ for all frequence $0\leq m \leq k/2$, together with improved estimates at each fixed frequency. These estimates suffice to prove Proposition~\ref{prop:double-invertibility} except the resonant case $m^2 = n - 1$. 
provide the general control. In order not to interrupt the main thread, 
the finer expansions needed at resonance are developed in Appendix~\ref{sec:double-resonant}.

\begin{lemma}
\label{lem:double-geometric-coefficients}
Divide the coefficients in \eqref{eq:projected-coupled-rotation} by their third component and
retain the notation $g_1,g_2,g_3$.
Then
\begin{equation}\label{eq:normal-geometric-size}
g_3=1,\qquad g_2=O(\tau),\qquad g_1=o(\mu).
\end{equation}
If $n\geq5$, also $g_1=o(\mu\tau)$.
\end{lemma}

\begin{proof}
The construction bounds in the proof of Lemma~\ref{lem:ring-core-background} give,
for some fixed $q\in(n/2,n)$,
\begin{equation*}
\|\widetilde\phi\|_{L^\infty}\leq C\bigl(k^{-1}+k^{1-n/q}\bigr)=o(1).
\end{equation*}
Indeed, on each core the own correction is $O(k^{-1})$ by
\eqref{eq:ring-core-improved-correction-decay}, and \eqref{eq:ring-core-correction-decay} and
\eqref{eq:packing} bound the foreign corrections and the outer correction by
$Ck^{-n/q}+Ck^{1-n/q}$. Outside the cores, \eqref{eq:packing} gives
$U+\sum_{j=1}^{2k}U_j\leq C$, so \eqref{eq:central-geometric-phi-quantitative} gives the same bound.

Apply the integration-by-parts and ring Gram inverse estimates from the proof of
Lemma~\ref{lem:geometric-kernel-projections} with this $o(1)$ bound. After divided by the
third coefficient, we get 
\begin{equation*}
g_1=o(\mu^{\frac{n-2}{2}}),\qquad g_2=-\frac{i\tau}{\rho}+o(\mu^{\frac{n-2}{2}}).
\end{equation*}
Since $\rho\to1$ and $\mu=o(\tau)$, this proves \eqref{eq:normal-geometric-size}.
For $n\geq5$, since $\mu^{(n-4)/2}=o(\tau)$, then $g_1=o(\mu\tau)$.

\end{proof}

For mixed entries, we have the following estimates.
\begin{lemma}\label{lem:double-fourier-entries}
Uniformly for $0\leq m\leq k/2$ and $\epsilon\in\{+,-\}$, the following bounds hold
\begin{equation*}
|s^{13}_{m,\epsilon}|\leq C_n\mu\Lambda,\qquad
|s^{23}_{m,\epsilon}|\leq C_n\mu^2\Lambda m.
\end{equation*}
For every fixed frequency $m$,
$s^{13}_{m,\epsilon}=o_m(\mu\Lambda)$ and $s^{23}_{m,\epsilon}=o_m(\mu^2\Lambda)$.
\end{lemma}

\begin{proof}
The reflection and exchange identities give
\begin{equation*}
\begin{aligned}
s^{13}_{m,\epsilon}
&=s^{13}_{11}
+\sum_{j=2}^ks^{13}_{1j}\cos(m\theta_j)
-\epsilon\sum_{j=k+1}^{2k}s^{13}_{1j}
\cos(m\theta_j),
\\
s^{23}_{m,\epsilon}
&=i\sum_{j=2}^ks^{23}_{1j}\sin(m\theta_j)
-i\epsilon\sum_{j=k+1}^{2k}s^{23}_{1j}
\sin(m\theta_j).
\end{aligned}
\end{equation*}

We first prove the uniform $13$ bound. By \eqref{eq:double-corrected-mixed-bounds},
\begin{equation*}
\sum_{j=2}^{2k}|s_{1j}^{13}|\leq C_n\mu\Lambda.
\end{equation*}
To control the diagonal, let $g$ be supplied by Lemma~\ref{lem:double-geometric-coefficients}.
It follows from Corollary~\ref{cor:geometric-symbol-zeros} that
\begin{equation}\label{eq:double-geometric-calibration}
s^{13}_{1,-}=-s^{11}_{1,-}g_1-s^{12}_{1,-}g_2.
\end{equation}
By \eqref{eq:double-planar-entries} and \eqref{eq:normal-geometric-size},
$s^{11}_{1,-}=O(\Lambda)$, $s^{12}_{1,-}=O(\mu\Lambda)$,
$g_1=o(\mu)$, and $g_2=O(\tau)$; hence $s^{13}_{1,-}=o(\mu\Lambda)$.
The Fourier formula at the beginning of this proof at $(m,\epsilon)=(1,-)$ now gives
$|s^{13}_{11}|\leq |s^{13}_{1,-}|+\sum_{j=2}^{2k}|s_{1j}^{13}|\leq C_n\mu\Lambda$.
Substituting this into the same formula at arbitrary $(m,\epsilon)$ proves
$|s^{13}_{m,\epsilon}|\leq C_n\mu\Lambda$ uniformly.

For the fixed-frequency, $13$ has an improvement. We estimate the difference from $s^{13}_{1,-}$.
For the same-ring sum, we have
$e_{3j}\cdot d_{1j}=(\tau r/\rho)\sigma_j$.
The principal formula in \eqref{eq:double-corrected-expansion} therefore gives
\begin{equation*}
\sum_{j=2}^k|\mathring{s}_{1j}^{13}|
\leq C_n\mu\tau\sum_{j=2}^k\sigma_j\kappa_j
=C_n\mu\tau\Lambda.
\end{equation*}
For its remainders, use
$|\cos(m\theta_j)-\cos\theta_j|\leq(1+m^2)(1-\cos\theta_j)\leq C_n m^2 |d_{1j}|$, and \eqref{eq:pair-errors}, we obtain
\begin{equation*}
\Big|\sum_{j=2}^ks^{13}_{1j}
\bigl(\cos(m\theta_j)-\cos\theta_j\bigr)\Big|
\leq C_{n,m}\mu\Lambda(\tau+\eta_k+\varepsilon_k)=o_m(\mu\Lambda).
\end{equation*}
On the opposite ring, 
we have $e_{3j}\cdot d_{1j}=(rh/\rho)\cos^2(\theta/2)$, The principal formula in \eqref{eq:double-corrected-expansion} therefore gives $\mathring{s}_{1j}^{13}
=\mathfrak b_n\alpha_nrh\mu^{n-1}\cos^2(\theta_j/2)D(\theta_j)^{-n}$.
Applying \eqref{eq:cross-principal-weighted-sums} gives
\begin{equation*}
\sum_{j=k+1}^{2k}|\mathring{s}_{1j}^{13}| \leq C_n \mu^{n - 1}h \sum_{j = k + 1}^{2k} D(\theta_j)^{-n}
\leq C_n\mu^{n-1}hkh^{1-n}\leq C_n\mu\Lambda h.
\end{equation*}
Adding the remainders from \eqref{eq:pair-errors}, using $D(\theta_j)\geq h$ for $k+1 \leq j \leq 2k$, yields
\begin{equation*}
\sum_{j=k+1}^{2k}|s^{13}_{1j}|
\leq C_n\mu\Lambda\left(h+\frac{\eta_k+\varepsilon_k}{h}\right)
=o(\mu\Lambda).
\end{equation*}
Using the formula at the beginning of this proof, the previous two estimates imply 
\begin{align*}
    |s^{13}_{m,\epsilon} - s^{13}_{1,-} |\leq  \Big|\sum_{j = 2}^k s^{13}_{1j} (\cos (m \theta_j) -\cos \theta_j)\Big| + 2\sum_{j = k + 1}^{2k} |s_{1j}^{13}| = o_m(\mu \Lambda)
\end{align*}
Together with $s^{13}_{1,-}=o(\mu\Lambda)$, this proves the fixed-frequency $13$ estimate.

We next estimate $23$. On the same ring, \eqref{eq:double-corrected-expansion} gives
\begin{equation*}
\sum_{j=2}^k|\sin\theta_j|\,|\mathring{s}_{1j}^{23}|
\leq C_n\mu^2\tau\sum_{j=2}^k\sin^2\theta_j\kappa_j
\leq C_n\mu^2\tau\Lambda.
\end{equation*}
Since $|\sin\theta_j|\leq C_n|d_{1j}|$,
\eqref{eq:double-corrected-mixed-bounds} bounds the same-ring remainders with this weight
by $o(\mu^2\Lambda)$.

On the opposite ring,
$e_{21}\cdot e_{3j}=(\tau/\rho)\sin\theta_j$ and
$e_{21}\cdot d_{1j}=-r\sin\theta_j$ give
\begin{equation*}
\mathring{s}_{1j}^{23}
=\frac{\mathfrak b_n\mu^n}{\rho}
\left(\tau\sin\theta_j D(\theta_j)^{-n}
+nr^2h\sin\theta_j\cos^2(\theta_j/2)D(\theta_j)^{-n-2}\right).
\end{equation*}
Using $|\sin\theta|\leq|\theta|$ and \eqref{eq:cross-principal-weighted-sums}
with $(s,N)=(2,n)$ and $(2,n+2)$, we obtain
\begin{equation*}
\sum_{j=k+1}^{2k}|\sin\theta_j|\,|\mathring{s}_{1j}^{23}|
\leq C_n\mu^n\bigl(\tau kh^{3-n}+hkh^{1-n}\bigr)
\leq C_n\mu^2\Lambda h.
\end{equation*}
Here $\tau=h/2$ and $\mu^nkh^{1-n}\asymp\mu^2\Lambda$.
For the opposite-ring remainders, $|\sin\theta_j|\leq C_nD(\theta_j)$ and $D(\theta_j)\geq h$ allow us to use
\eqref{eq:pair-errors}, giving a bound $C_n\mu^2\Lambda(\eta_k+\varepsilon_k)/h$.

Finally, apply the formula at the beginning of this proof and $|\sin(m\theta)|\leq m|\sin\theta|$ 
\begin{equation*}
|s^{23}_{m,\epsilon}|
\leq m\left[C_n\mu^2\Lambda
\left(\tau+h+\frac{\eta_k+\varepsilon_k}{h}\right)
+o(\mu^2\Lambda)\right]
=o(\mu^2\Lambda)m.
\end{equation*}
For $m=0$ the sine sums vanish exactly. This proves the uniform $23$ bound
and its improvement at every fixed frequency.

\end{proof}

\begin{lemma}\label{lem:double-cross-diagonal-sums}
Set
\begin{equation*}
C_m^{33}:=(M_m^{+-})_{33}
=\sum_{j=k+1}^{2k}s^{33}_{1j}\cos(m\theta_j).
\end{equation*}
Then
\begin{equation*}
C_0^{33}=-\frac{n-2}{2}\mathfrak b_n\mu^2\Lambda+o(\mu^2\Lambda),
\end{equation*}
and, uniformly for $0\leq m\leq k/2$,
\begin{equation*}
|C_m^{33}-C_0^{33}|=o(\mu^2\Lambda)m^2.
\end{equation*}
\end{lemma}

\begin{proof}
Take $k+1\leq j\leq2k$ and represent $\theta=\theta_j$ in $[-\pi,\pi)$.
Then $|d_{1j}|=D(\theta_j)$.
The exact frame formulas give
\begin{equation*}
e_{31}\cdot e_{3j}=1-\frac{h^2}{4\rho^2}(1+\cos\theta_j),\qquad
e_{31}\cdot d_{1j}=e_{3j}\cdot d_{1j}=\frac{rh}{\rho}\cos^2(\theta_j/2).
\end{equation*}
Thus the principal part of $33$ entry is $\mathring{s}^{33}_{1j} = \mathfrak b_n\mu^nK_h(\theta_j)$, where
\begin{equation}\label{eq:normal-cross}
K_h(\theta)=D(\theta)^{-n}
\left(1-\frac{h^2}{4\rho^2}(1+\cos\theta)
-\frac{nr^2h^2\cos^4(\theta/2)}{\rho^2D(\theta)^2}\right).
\end{equation}
In particular $|K_h(\theta)|\leq C_nD(\theta)^{-n}$ on the whole angular interval.
By \eqref{eq:double-cross-error-row},
\begin{equation}\label{eq:normal-cross-error-row}
\sum_{j=k+1}^{2k}
\left|s^{33}_{1j}-\mathfrak b_n\mu^nK_h(\theta_j)\right|
=o(\mu^2\Lambda).
\end{equation}
At frequency zero, we compute the principal sum directly. Since
$\|D_\theta^2K_h\|_{L^1}+\|D_\theta^2(D^{-n})\|_{L^1}\leq C_nh^{-n-1}$,
Lemma~\ref{lem:opposite-ring-quadrature} with $m=0$ and $N=2$, together with
\eqref{eq:normal-cross-error-row}, gives
\begin{equation*}
C_0^{33}=\frac{\mathfrak b_n\mu^nk}{2\pi}\int_{-\pi}^{\pi}K_h(\theta)\,d\theta+o(\mu^2\Lambda).
\end{equation*}
Indeed, the quadrature error is bounded by
$C_n\mu^nkh^{1-n}(kh)^{-2}=o(\mu^2\Lambda)$.
Under the substitution $t=r\theta/h$, the exact formula \eqref{eq:normal-cross} gives
\begin{equation*}
h^nK_h(ht/r)\longrightarrow(1+t^2)^{-n/2}-n(1+t^2)^{-(n+2)/2}.
\end{equation*}
Applying dominated convergence theorem
\begin{align*}
    \lim_{h\to 0+}\int^\pi_{- \pi} h^{n-1}K_h(\theta)d\theta &=  r\int_{\mathbb R}\left[(1+t^2)^{-n/2}-n(1+t^2)^{-(n+2)/2}\right]\,dt
\\
&=-(n-2)\sqrt\pi\frac{\Gamma((n-1)/2)}{\Gamma(n/2)}.
\end{align*}
Consequently,
\begin{equation*}
C_0^{33}=-(n-2)\frac{\mathfrak b_n\mu^nkh^{1-n}}{2\pi r}
\sqrt\pi\frac{\Gamma((n-1)/2)}{\Gamma(n/2)}+o(\mu^2\Lambda).
\end{equation*}

Next, we express $C_0^{33}$ in terms of $\Lambda$. In coordinate $4$, the two exact zeros
$s^{44}_{0,-}=s^{44}_{1,+}=0$ imply
\begin{equation*}
2\sum_{j=k+1}^{2k}s_{1j}^{44}
=\sum_{j=2}^ks_{1j}^{44}(1-\cos\theta_j)
+\sum_{j=k+1}^{2k}s_{1j}^{44}(1-\cos\theta_j).
\end{equation*}
The same-ring sum on the right is $\mathfrak b_n\mu^2\Lambda+o(\mu^2\Lambda)$ by
Lemma~\ref{lem:offdiag}. The opposite-ring sum is $o(\mu^2\Lambda)$ by the weighted estimate
in the proof of Proposition~\ref{prop:scalar-gap}. The unweighted opposite-ring remainder bound
\eqref{eq:double-cross-error-row} therefore gives
\begin{equation*}
2\mu^n\sum_{j=k+1}^{2k}D(\theta_j)^{-n}=\mu^2\Lambda+o(\mu^2\Lambda).
\end{equation*}
Applying the same quadrature estimate and the substitution $t=r\theta/h$ to $D^{-n}$ yields
\begin{equation*}
\mu^n\sum_{j=k+1}^{2k}D(\theta_j)^{-n}
=\frac{\mu^nkh^{1-n}}{2\pi r}\sqrt\pi\frac{\Gamma((n-1)/2)}{\Gamma(n/2)}
+o(\mu^2\Lambda).
\end{equation*}
Substitution into the direct formula for $C_0^{33}$ proves
\begin{equation*}
(M_0^{+-})_{33}=C_0^{33}=-\frac{n-2}{2}\mathfrak b_n\mu^2\Lambda+o(\mu^2\Lambda).
\end{equation*}

The estimate of $|C_m^{33}-C_0^{33}|$ is completely analagous to the one in Lemma \ref{lem:double-cross-tangential-sums}.

\end{proof}

For later use, the same normalization gives, for the scalar sum $B$ defined in the proof of
Proposition~\ref{prop:scalar-gap} with coordinate $4$,
\begin{equation}\label{eq:cross-zeroth}
B=\mathfrak b_n\mu^n\sum_{j=k+1}^{2k}|d_{1j}|^{-n}
+o(\mu^2\Lambda)
=\frac{\mathfrak b_n}{2}\mu^2\Lambda(1+o(1)).
\end{equation}

\begin{lemma}\label{lem:double-normal-entries}
Uniformly for $0\leq m\leq k/2$, the normal entries obey
\begin{equation}\label{eq:double-normal-entries}
\begin{aligned}
s^{33}_{m,-}
&=\mathfrak b_n\mu^2\sum_{j=2}^k\kappa_j\bigl(\cos(m\theta_j)-\cos\theta_j\bigr)+o(\mu^2 \Lambda)(1+m^2),
\\
s^{33}_{m,+}
&=s^{33}_{m,-}+(n-2)\mathfrak b_n\mu^2\Lambda+o(\mu^2 \Lambda)(1+m^2).
\end{aligned}
\end{equation}
\end{lemma}

\begin{proof}
Let $g$ be supplied by Lemma~\ref{lem:double-geometric-coefficients}.
It follows from Corollary~\ref{cor:geometric-symbol-zeros} that
\begin{equation}\label{eq:double-normal-calibration}
s^{33}_{1,-}=-\overline{s^{13}_{1,-}}g_1-\overline{s^{23}_{1,-}}g_2.
\end{equation}
Lemma~\ref{lem:double-fourier-entries} and \eqref{eq:normal-geometric-size} therefore give
$s^{33}_{1,-}=o(\mu^2\Lambda)$.
The first relation of \eqref{eq:double-normal-entries} follows from the
exact subtraction formula
\begin{equation*}
\begin{aligned}
s^{33}_{m,-}-s^{33}_{1,-}
&=\sum_{j=2}^ks^{33}_{1j}
\bigl(\cos(m\theta_j)-\cos\theta_j\bigr) +C^{33}_{m}-C^{33}_1.
\end{aligned}
\end{equation*}
By Lemma~\ref{lem:double-cross-diagonal-sums}, the last difference is
$o(\mu^2\Lambda)(1+m^2)$ uniformly in $m$.  We will estimate the sum on the right-hand side.

On the same ring, 
\[{s}^{33}_{1j} =\mathfrak b_n\mu^2(1+\alpha_n\tau^2\rho^{-2}\sigma_j)\kappa_j +e_{1j}^{33}+t_{1j}^{33}.\]
Using $|\cos(m\theta)-\cos\theta|\leq(1+m^2)(1-\cos\theta)$, the remainder is
$O_n((\eta_k+\varepsilon_k)\mu^2\Lambda)(1+m^2)$.
The additional principal term containing $\tau^2\sigma_j$ has absolute value at most
\begin{equation*}
C_n\mu^2\tau^2(1+m^2)\sum_{j=2}^k\sigma_j^2\kappa_j
\leq C_n\tau^2\mu^2\Lambda(1+m^2).
\end{equation*}
This is also $o(\mu^2\Lambda)(1+m^2)$, since $\tau\to0$.
Finally $s^{33}_{1,-}=o(\mu^2\Lambda)$ by the calibration above.
Combining these estimates proves the first relation of \eqref{eq:double-normal-entries},
including its uniform error.

For the second relation, use the exact identity
$s^{33}_{m,+}-s^{33}_{m,-}=-2C_m^{33}$ and Lemma~\ref{lem:double-cross-diagonal-sums}.

\end{proof}

\section{Proof of main theorem}\label{sec:pfmain}

\begin{proposition}\label{prop:double-invertibility}
For $n\geq4$ and all sufficiently large $k$, we have
\[\ker \mathbf S = \mathscr G\cap \ker P_{\mathrm c}.\]
\end{proposition}

\begin{proof}
 By conjugation it suffices to consider
$0\leq m\leq k/2$.

\emph{Case 1 ($m=0$).}
By Corollary~\ref{cor:geometric-symbol-zeros}, coordinate $2$ decouples
and $s^{22}_{0,+}=0$. Theorem~\ref{thm:rotation} excludes a zero in the negative exchange character.
For $\epsilon\in\{1,-1\}$, the block on coordinates $1,3$ satisfies
$s^{11}_{0,\epsilon}=(\alpha_n+o(1)) \mathfrak b_n\Lambda$ and $s^{13}_{0,\epsilon}=o(\mu \Lambda)$.
By \eqref{eq:double-normal-entries}, $s^{33}_{0,-}=(1+o(1))\mathfrak b_n\mu^2\Lambda$ and
$s^{33}_{0,+}=(n-1+o(1))\mathfrak b_n\mu^2\Lambda$. Hence
\[s^{11}_{0,\epsilon}s^{33}_{0,\epsilon}-|s^{13}_{0,\epsilon}|^2>0\]
for large $k$ and both $\epsilon\in \{+,-\}$

\emph{Case 2 ($m=1$).}
For $\epsilon\in\{+,-\}$, Proposition~\ref{prop:double-planar-determinant} gives
\begin{equation*}
\det P_{1,\epsilon}\leq-c_n\mu^2\Lambda^2<0.
\end{equation*}
The entries $s^{11}_{1,\epsilon}$, $s^{12}_{1,\epsilon}$ and $s^{22}_{1,\epsilon}$ have sizes at most
$C_n\Lambda$, $C_n\mu\Lambda$ and $C_n\mu^2\Lambda$, respectively, by \eqref{eq:double-planar-entries}.
Corollary~\ref{cor:geometric-symbol-zeros} supplies a nonzero kernel vector in the negative character.
Since $P_{1,-}$ is invertible, that kernel is one-dimensional.
For $\epsilon=+1$, \eqref{eq:double-normal-entries} gives
$s^{33}_{1,+}=(n-2+o(1))\mathfrak b_n\mu^2\Lambda$.
The bounds $s^{13}_{1,+}=o(\mu\Lambda)$ and $s^{23}_{1,+}=o(\mu^2\Lambda)$ in
Lemma~\ref{lem:double-fourier-entries}, together with the determinant estimate above, give
\begin{equation*}
\begin{pmatrix}
\overline{s^{13}_{1,+}} & \overline{s^{23}_{1,+}}
\end{pmatrix}
P_{1,+}^{-1}
\begin{pmatrix}
s^{13}_{1,+}
\\
s^{23}_{1,+}
\end{pmatrix}
=o(\mu^2\Lambda).
\end{equation*}
Thus the block on coordinates $1,2,3$ at $(m,\epsilon)=(1,+1)$ is invertible.

\emph{Case 3 ($2\leq m\leq k/2$).}
Proposition~\ref{prop:double-planar-determinant} gives, uniformly in this range and both $\epsilon\in\{+,-\}$,
\begin{equation*}
\det P_{m,\epsilon}\leq-c_n\mu^2\Lambda^2m^2<0.
\end{equation*}
Writing $v_{m,\epsilon}=(s^{13}_{m,\epsilon},s^{23}_{m,\epsilon})^{T}$, the remaining equation is scalar,
with coefficient
\begin{equation}\label{eq:double-normal-schur}
s^{33}_{m,\epsilon}-v_{m,\epsilon}^*P_{m,\epsilon}^{-1}v_{m,\epsilon}.
\end{equation}
 The bounds for $A_m,B_m,C_m$ and
\eqref{eq:double-planar-entries} give $|s^{11}_{m,\epsilon}|\leq C\Lambda$,
$|s^{12}_{m,\epsilon}|\leq C\mu\Lambda m$, and
$|s^{22}_{m,\epsilon}|\leq C\mu^2\Lambda m^2$, uniformly for $2\leq m\leq k/2$.
Since $P_{m,\epsilon}$ is Hermitian, its inverse is
\begin{equation*}
P_{m,\epsilon}^{-1}=\frac{1}{\det P_{m,\epsilon}}
\begin{pmatrix}
s^{22}_{m,\epsilon}&-s^{12}_{m,\epsilon}
\\
-\overline{s^{12}_{m,\epsilon}}&s^{11}_{m,\epsilon}
\end{pmatrix}.
\end{equation*}
Dividing the entry bounds by the lower bound for $|\det P_{m,\epsilon}|$ yields
\begin{equation*}
\bigl|(P_{m,\epsilon}^{-1})_{11}\bigr|\leq\frac{C}{\Lambda},\qquad
\bigl|(P_{m,\epsilon}^{-1})_{12}\bigr|\leq\frac{C}{\mu\Lambda m},\qquad
\bigl|(P_{m,\epsilon}^{-1})_{22}\bigr|\leq\frac{C}{\mu^2\Lambda m^2}.
\end{equation*}
It follows that
\begin{equation*}
\begin{aligned}
\bigl|v_{m,\epsilon}^*P_{m,\epsilon}^{-1}v_{m,\epsilon}\bigr|
&\leq C\left(
\frac{|s^{13}_{m,\epsilon}|^2}{\Lambda}
+\frac{|s^{13}_{m,\epsilon}|\,|s^{23}_{m,\epsilon}|}{\mu\Lambda m}
+\frac{|s^{23}_{m,\epsilon}|^2}{\mu^2\Lambda m^2}\right)\leq C\mu^2\Lambda,
\end{aligned}
\end{equation*}
where the last inequality uses $|s^{13}_{m,\epsilon}|\leq C\mu\Lambda$ and
$|s^{23}_{m,\epsilon}|\leq C\mu^2\Lambda m$ from Lemma~\ref{lem:double-fourier-entries}.
For each fixed $m$, the stronger bounds $s^{13}_{m,\epsilon}=o(\mu\Lambda)$ and
$s^{23}_{m,\epsilon}=o(\mu^2\Lambda)$ make every term on the right
$o(\mu^2\Lambda)$. Thus the correction is $O(\mu^2\Lambda)$ uniformly in $m$
and $o(\mu^2\Lambda)$ for each fixed $m$.

We next treat the frequencies above a fixed cutoff. Since $\theta_2=2\pi/k$ and $r\to1$,
we have $\kappa_2\asymp\mu^{n-2}k^n$ and
$\Lambda\asymp\mu^{n-2}k^{n-2}$. Moreover,
$1-\cos(2\pi m/k)=2\sin^2(\pi m/k)\geq8m^2/k^2$ for $1\leq m\leq k/2$.
Keeping the term $\mathsf{l}=2$ in the nonnegative sum therefore gives
\begin{equation*}
\sum_{\mathsf{l}\ne1}\kappa_{\mathsf{l}}\bigl(1-\cos(m\theta_{\mathsf{l}})\bigr)
\geq\kappa_2\bigl(1-\cos(2\pi m/k)\bigr)
\geq c\Lambda m^2.
\end{equation*}
Using $\sum_{\mathsf{l}\ne1}\kappa_{\mathsf{l}}(1-\cos\theta_{\mathsf{l}})=\Lambda$,
the first formula in \eqref{eq:double-normal-entries} can be rewritten as
\begin{equation*}
s^{33}_{m,-}=\mathfrak b_n\mu^2\left(\Lambda
-\sum_{\mathsf{l}\ne1}\kappa_{\mathsf{l}}\bigl(1-\cos(m\theta_{\mathsf{l}})\bigr)\right)
+o(\mu^2\Lambda)(1+m^2).
\end{equation*}
The positive character adds $(n-2)\mathfrak b_n\mu^2\Lambda$ and another error of the same order.
The little-$o$ estimates are uniform in $m$. Hence, after taking $k$ sufficiently large to absorb their
$m^2$ terms, there are constants $C_1,c_1>0$, independent of $k,m,\epsilon$, such that
\begin{equation*}
s^{33}_{m,\epsilon}\leq\mu^2\Lambda(C_1-c_1m^2),\qquad 2\leq m\leq k/2.
\end{equation*}
The correction estimate supplies a constant $C_2>0$ for which
\begin{equation*}
s^{33}_{m,\epsilon}-v_{m,\epsilon}^*P_{m,\epsilon}^{-1}v_{m,\epsilon}
\leq\mu^2\Lambda(C_1+C_2-c_1m^2).
\end{equation*}
Choose an integer $M\geq2$, independent of $k$, with $c_1M^2>C_1+C_2$.
Then \eqref{eq:double-normal-schur} is strictly negative whenever $M\leq m\leq k/2$.

It remains to consider the finitely many frequencies $2\leq m<M$. For each fixed $m$,
\begin{equation*}
\frac{1}{\Lambda}
\sum_{\mathsf{l}\ne1}\kappa_{\mathsf{l}}\bigl(1-\cos(m\theta_{\mathsf{l}})\bigr)
=\sum_{\mathsf{l}\ne1}\frac{\sigma_{\mathsf{l}}\kappa_{\mathsf{l}}}{\Lambda}
\frac{1-\cos(m\theta_{\mathsf{l}})}{1-\cos\theta_{\mathsf{l}}}
\longrightarrow m^2.
\end{equation*}
Combining it with \eqref{eq:double-normal-entries} and the
$o(\mu^2\Lambda)$ correction at fixed $m$ gives
\begin{equation*}
\begin{aligned}
s^{33}_{m,-}-v_{m,-}^*P_{m,-}^{-1}v_{m,-}
&=\mathfrak b_n\mu^2\Lambda\bigl(1-m^2+o(1)\bigr),
\\
s^{33}_{m,+}-v_{m,+}^*P_{m,+}^{-1}v_{m,+}
&=\mathfrak b_n\mu^2\Lambda\bigl(n-1-m^2+o(1)\bigr).
\end{aligned}
\end{equation*}
For $m\geq2$, the first leading coefficient is strictly negative. The second is nonzero unless
$m^2=n-1$, so the corresponding Schur complement is also nonzero for all sufficiently large $k$.
If $m^2=n-1$, Lemma~\ref{lem:resonant-schur} gives the finer expansion
\eqref{eq:resonant-schur-asymptotic}, whose leading coefficient is strictly negative.
Since there are only finitely many frequencies below $M$ and two characters, one sufficiently large
$k$ makes all these Schur complements nonzero. Together with the invertibility of $P_{m,\epsilon}$,
this proves invertibility of the block on coordinates $1,2,3$ throughout Case 3.

\end{proof}

\begin{proof}[Proof of Theorem~\ref{thm:double-main}]
According to Lemma \ref{lem:pairing-nondegeneracy-equivalence}, $u_k$ is nondegnerate if and only if $\ker \mathbf S = \mathscr G \cap \ker P_{\mathrm c}$. Proposition \ref{prop:double-invertibility} establish this for $n\geq 4$. This completes the proof.

\end{proof}

 \section*{Acknowledgement} 
  The research of L. Sun was partially supported by National Key R\&D Program of China No.\,2022YFA1005601, CAS Project for Young Scientists in Basic Research, Grant No.\,YSBR-031, Strategic Priority Research Program of the Chinese Academy of Sciences No.\,XDB0510201, NSFC China No.\,12471115.

\section*{AI Declaration}

The authors used OpenAI GPT-6.1 Pro to develop and refine the proofs through repeated dialogues involving proof strategies, intermediate calculations and estimates, and potential gaps in the arguments. All proofs were subsequently rewritten by the authors for clarity and readability.

The authors retain full responsibility for the mathematical correctness of all arguments and calculations, the accuracy of the references, and the final content of the manuscript.




\appendix

\section{Estimates of Green function}\label{app-1:Green}
\begin{lemma} Write $r_j (x) = |x - \xi_j|$. We have the following estimates
\begin{align}
\label{eq:contradiction-one-bubble-tails}
\mathcal N\bigl(\mathbf1_{\{r_j>R\mu\}}p\gamma_n U_j^{p-1}\bigr)
&\leq C_nR^{-2},\quad \mathcal N\bigl(\mathbf1_{\{r_j>R\mu\}}U_j^p\bigr)
\leq C_nR^{-2}U_j .
\end{align}
\begin{equation}
\label{eq:contradiction-summed-tails}
\begin{aligned}
p\gamma_n\left\|\mathcal N\Big(U^{p-1}+\sum_{j=1}^{2k}U_j^{p-1}\Big)\right\|_\infty&\leq C_n,
\\
p\gamma_n\left\|\mathcal N\Big(\sum_{j=1}^{2k}\mathbf1_{\{r_j>R\mu\}}U_j^{p-1}\Big)\right\|_{\infty}
&\leq C_nR^{-2}+o(1).
\end{aligned}
\end{equation}
\begin{equation}
\label{eq:contradiction-potential-inputs}
p\gamma_n\left\|\mathcal N\left(\left||u_k|^{p-1}-U^{p-1}-\sum_{j=1}^{2k}U_j^{p-1}\right|\right)\right\|_\infty=o(1).
\end{equation}
\end{lemma}
\begin{proof}
For a radial nonnegative function $a$, integration of
$-(r^{n-1}(\mathcal Na)'(r))'=r^{n-1}a(r)$, with decay at infinity,
gives the exact formula
\begin{equation*}
\mathcal Na(r)=\frac1{n-2}\left[
r^{2-n}\int_0^ra(t)t^{n-1}\,dt+
\int_r^\infty a(t)t\,dt\right].
\end{equation*}
Since $U^{p-1}=4(1+|y|^2)^{-2}$, we obtain
\begin{align}\label{eq:A1-unit-all}
\mathcal N (U^{p-1})\leq C_n \frac{1}{1+|x|^2}\Big[1+\log (1 + |x|)\Big]
\end{align}
The logarithm is needed only when $n=4$. In addition, since $\mathcal N a(r)\leq \mathcal N a (0)$, we obtain
\begin{align}\label{eq:A1-unit-1}
   \mathcal N\bigl(\mathbf1_{\{|x|>R\}} U^{p-1}\bigr)\leq C\int^\infty_R t^{-3}dt\leq C_n R^{-2}
\end{align}
and
\begin{align}\label{eq:A1-unit}
    \mathcal N (\mathbf1_{\{|x|>R\}} U^{p})(r)\leq \begin{cases} C_n R^{-n}&\text{if }r\leq R\\
    C_n r^{2-n}R^{-2}+C_n r^{-n}&\text{if }r>R\end{cases}\leq C_n R^{-2}U.
\end{align}
Using translation and scaling, we can obtain 
\begin{align}
\label{eq:contradiction-single-tails}
\mathcal N(p\gamma_n U_j^{p-1})(x)&\leq C_n
\displaystyle\frac{\mu^2}{(\mu+r_j)^2}
\left[1+\log\left(1+\frac{r_j}{\mu}\right)\right]
\end{align}
where $r_j=|x-\xi_j|$ and the
tail estimates in \eqref{eq:contradiction-one-bubble-tails}
\begin{align*}
\mathcal N\bigl(\mathbf1_{\{r_j>R\mu\}}p\gamma_n U_j^{p-1}\bigr)
&\leq C_nR^{-2},\qquad
\mathcal N\bigl(\mathbf1_{\{r_j>R\mu\}}U_j^p\bigr)
\leq C_nR^{-2}U_j .
\end{align*}

Let $j_*(x)$ denote a nearest ring centre among all bubbles to $x$. Since $r_j(x)\geq |d_{j,j_*(x)}|/2$,
\eqref{eq:contradiction-single-tails} and \eqref{eq:packing} yield
\begin{equation*}
\sup_{|x|\leq4}\sum_{j\ne j_*(x)}(\mathcal N(U_j^{p-1})(x)+\mu^{\frac{n-2}{2}}U_j(x))
\leq C_n
\begin{cases}
\mu k\log k,&n=3,
\\
\mu^2k^2\log(1/\mu)+\mu^{n-2}k^{n-2},&n\geq4.
\end{cases}
\end{equation*}
Outside $B(0,4)$, all the distances $r_j$ are comparable to $|x|$,
so direct comparison with the same tails gives
\begin{equation*}
\sup_{|x|>4}\sum_{j\ne j_*(x)}(\mathcal N( U_j^{p-1})(x)+\mu^{\frac{n-2}{2}}U_j(x))
\leq C_n
\begin{cases}
k\mu,&n=3,
\\
k\mu^2\log(1/\mu)+k\mu^{n-2},&n\geq4.
\end{cases}
\end{equation*}
Combining the above two estimates,
we have proved
\begin{equation}
\label{eq:contradiction-nearest-center}
\sup_x\sum_{j\ne j_*(x)}(\mathcal N(p\gamma_n U_j^{p-1})(x)+\mu^{\frac{n-2}{2}}U_j(x))=o(1).
\end{equation}
The nearest bubble has potential at most $C_n$ and satisfies
$\mu^{(n-2)/2}U_{j_*}\leq C_n$. Therefore the first inequality of \eqref{eq:contradiction-summed-tails} holds.
For the second one of \eqref{eq:contradiction-summed-tails}, the nearest bubble contributes at most
$C_nR^{-2}$ by \eqref{eq:contradiction-one-bubble-tails}. The other
truncated potentials are bounded by their full potentials $\mathcal N(p\gamma_n U_j^{p-1})$.

Set $a_k=p\gamma_n\bigl(|u_k|^{p-1}-U^{p-1}-\sum_{j=1}^{2k}U_j^{p-1}\bigr)$.
Let $\Sigma$ be the unit circle in the $x_1x_2$-plane and
$T_\delta=\{\operatorname{dist}(x,\Sigma)<\delta\}$ is the tubular neighborhood of it. It is easy to see 
\[|T_\delta\cap B(x,t)|\leq \begin{cases}C_nt^n& \text{if }t\leq \delta\\C_n \delta^{n - 1}t&\text{if }\delta<t\leq 1\\ C_n \delta^{n - 1}&\text{if }t>1\end{cases}\]
Radial integration about $x$ therefore yields
\begin{equation}
\label{eq:contradiction-tube-bound}
\begin{aligned}
\|\mathcal N(\mathbf1_{T_\delta}p\gamma_n U^{p-1})\|_\infty
\leq C_n\sup_x\mathcal N\mathbf1_{T_\delta}(x)&\leq C_n\left[\delta^2+
\delta^{n-1}\int_\delta^1t^{2-n}\,dt+\delta^{n-1}\right]
\\
& \leq C_n\delta^2(1+|\log\delta|),
\end{aligned}
\end{equation}

For fixed $R,\delta$, the cores are disjoint and lie in
$T_\delta$ if $k$ is large enough. Let $\chi_j=\mathbf1_{B(\xi_j,R\mu)}$. On $B(\xi_j,R\mu)$, the relative
core estimate gives
\begin{equation*}
|a_k|\leq p\gamma_n\Big(o_R(1)U_j^{p-1}+U^{p-1}+\sum_{\substack{1\leq\ell\leq 2k\\\ell\ne j}}U_\ell^{p-1}\Big).
\end{equation*}
Each term in the sum lies in its own tail because $\chi_\ell=0$
on this core for $\ell\ne j$. On the part of $T_\delta$ outside
the cores, all $\chi_j$ vanish, and the global bound for $p\gamma_n|u_k|^{p-1}$ gives
\begin{equation*}
|a_k|\leq C_n p\gamma_n\left(U^{p-1}+\sum_{j=1}^{2k}(1-\chi_j)U_j^{p-1}\right).
\end{equation*}
On $T_\delta^c$, all $\chi_j$ also vanish. Here $\sum_{j=1}^{2k} U_j/U=O_\delta(k\mu^{(n-2)/2})=o(1)$ by the
distance to the centers. The correction bounds in \eqref{eq:ring-core-correction-decay} then give
$u_k/U=1+o_\delta(1)$. Consequently,
\begin{equation*}
|a_k|\leq p\gamma_n\left(o_\delta(1)U^{p-1}+\sum_{j=1}^{2k}(1-\chi_j)U_j^{p-1}\right).
\end{equation*}
Combining the three bounds gives
\begin{equation*}
\begin{aligned}
|a_k|
&\leq C_n\left(o_R(1)\sum_{j=1}^{2k}\chi_j U_j^{p-1}
+\sum_{j=1}^{2k}(1-\chi_j)U_j^{p-1}\right)+C_n\bigl(\mathbf1_{T_\delta}U^{p-1}+o_\delta(1)U^{p-1}\bigr).
\end{aligned}
\end{equation*}
By positivity, the first line of \eqref{eq:contradiction-summed-tails}
controls the first and fourth terms after applying $\mathcal N$.
The second line controls the ring tails, and
\eqref{eq:contradiction-tube-bound} controls the tube term. Hence
\begin{equation*}
\|\mathcal N(|a_k|)\|_\infty
\leq o_R(1)+o_\delta(1)+C_n\delta^2(1+|\log\delta|)+C_nR^{-2}.
\end{equation*}
Taking $k\to\infty$ with $R,\delta$ fixed and then letting $R\to\infty$
and $\delta\downarrow0$ gives $\|\mathcal N(|a_k|)\|_\infty=o(1)$.

\end{proof}
We will need the three-kernel inequality in the following proofs.
The triangle inequality gives
$|x-y|^{n-2}\leq C_n(|x-z|^{n-2}+|z-y|^{n-2})$.
Dividing by $|x-y|^{n-2}|x-z|^{n-2}|z-y|^{n-2}$ yields
\begin{equation}
\label{eq:contradiction-three-kernel}
\begin{aligned}
\Gamma(x,z)\Gamma(z,y)
&\leq C_n\Gamma(x,y)(\Gamma(x,z)+ \Gamma(y,z))
\end{aligned}
\end{equation}
Setting $y=\zeta_k$ and integrating against $|a(z)|$ gives
\begin{align}
\mathcal N\bigl(|a|\Gamma(\cdot,\zeta_k)\bigr)(x) = \int_{\mathbb R^n} \Gamma(x,z)|a(z)|\Gamma(z,\zeta_k)\,dz
&\leq C_n\|\mathcal N|a|\|_{\infty}\Gamma(x,\zeta_k).
\end{align}
We have the following projected single-bubble nondegeneracy.
\begin{lemma}\label{lem:projected-single-bubble}
Suppose that $v\in D^{1,2}(\mathbb R^n)$ satisfies
\begin{equation}
\label{eq:projected-single-bubble}
\Delta v+p\gamma_n U^{p-1}v=U^{p-1}\sum_{\alpha=0}^n b_\alpha Z_\alpha,
\end{equation}
in distribution sense and 
\begin{align*}
    \int_{\mathbb R^n}U^{p-1}Z_\alpha v=0, \quad 0\leq\alpha\leq n,
\end{align*}
where $Z_\alpha$ are kernels of $L_U$. Then $v=0$ and $b_\alpha=0$ for every $\alpha$.
\end{lemma}
\begin{proof}
Since $Z_\beta\in D^{1,2}$ and $\Delta Z_\beta+p\gamma_n U^{p-1}Z_\beta=0$, testing \eqref{eq:projected-single-bubble} against
$Z_\beta$ gives
\begin{equation*}
\sum_{\alpha=0}^n b_\alpha\int_{\mathbb R^n}U^{p-1}Z_\alpha Z_\beta=0,\qquad 0\leq\beta\leq n.
\end{equation*}
These tests are justified by density in $D^{1,2}$ and Sobolev embedding.
The single-bubble Gram matrix is positive definite, so every $b_\alpha=0$.
The nondegeneracy of $U$ in $D^{1,2}$, recalled in Section~\ref{sec:preliminary}, now gives
$v\in\operatorname{span}\{Z_0,\ldots,Z_n\}$. The zero moments then imply $v=0$.

\end{proof}

A smooth solution of the equation in
\eqref{eq:projected-single-bubble} satisfying $|v|\leq CU$ belongs to $D^{1,2}$.
Indeed, testing it with  $\chi_R v$, where $\chi_R$ is a smooth cutoff function with $\chi_R (x)\equiv 1$ for $|x|\leq R$ and $\chi_R = 0$ if $|x|>2R$, we obtain
\begin{equation}
\label{eq:single-bubble-limit-energy}
\int_{B_R}|\nabla v|^2\leq C\int_{\mathbb R^n}U^{p+1}+CR^{-2}\int_{B_{2R}\setminus B_R}U^2\leq C.
\end{equation}
Here $|Z_\alpha|\leq C_nU$ controls the source, and the last annular term is $O(R^{2-n})$.
Letting $R\to\infty$ gives finite Dirichlet energy; the bound by $U$ also gives
$v\in L^{2n/(n-2)}$, as required.

\begin{lemma}\label{lem:projected-injectivity}
For all sufficiently large $k$, let $v\in\mathcal D^{1,2}$. Then
\begin{equation}\label{eq:projected-injectivity}
L_kv=\sum_{\alpha,i}b_{\alpha i}U_i^{p-1}Y_{\alpha i},
\qquad\mathcal M(v)=0
\quad\Longrightarrow\quad v=0,\quad b=0 .
\end{equation}
\end{lemma}

\begin{proof}
For fixed $k$, write $F=v/U$ in stereographic
coordinates on the sphere.
In stereographic coordinates,
$\Delta_{\mathbb S^n}F=U^{-p-1}\operatorname{div}(U^2\nabla F)$.
Together with $\Delta U=-\gamma_n U^p$, this gives
$\Delta(UF)=U^p(\Delta_{\mathbb S^n}F-\gamma_n F)$.
Dividing the homogeneous projected equation by $U^p$ yields
\begin{equation*}
\Delta_{\mathbb S^n}F-\gamma_n F
+p\gamma_n\left|\frac{u_k}{U}\right|^{p-1}F
=\sum_{j=0}^{2k}\sum_{\alpha=0}^n
b_{\alpha j}\left(\frac{U_j}{U}\right)^{p-1}\frac{Y_{\alpha j}}{U}.
\end{equation*}
For fixed $k$, the ratios in this equation are bounded.
Since a pole has zero $H^1$ capacity, the equation extends across the omitted
pole. Elliptic regularity on the sphere gives $|v|\leq C_k U$.

Argue by contradiction. 
If \eqref{eq:projected-injectivity} fails, take a sequence of nonzero pairs $(v,b)$ with $k\to\infty$.
Set $W=\sum_{i=0}^{2k}U_i$ and normalize
\begin{equation*}
\sup_{\mathbb R^n}\frac{|v|}{W}+\|b\|_{\ell^\infty}=1.
\end{equation*}
The interaction estimates \eqref{eq:bubble-interaction} and \eqref{eq:packing}, including the
central--satellite bounds in the proof of Lemma~\ref{lem:local-Gram-matrix}, give
$\sup_{0\leq i\leq 2k}\sum_{j\ne i}\int_{\mathbb R^n} U_i^p U_j=o(1)$.

\medskip

\emph{Step 1: Limits at the satellite bubbles.}
Choose any sequence of satellite indices $i$ and set \[v_i(y)=\mu^{(n-2)/2}v(\xi_i+\mu\mathcal R_i y).\]
On every fixed ball in the $y$ variables, the scaled foreign bubble sum
$\mu^{(n-2)/2}\sum_{j\ne i}U_j(\xi_i+\mu\mathcal R_i y)$ tends uniformly to zero by
\eqref{eq:packing}. The foreign projection sources in the rescaled equation also tend uniformly
to zero, since $|b_{\alpha j}|\leq1$, $|Y_{\alpha j}|\leq C_n U_j$, and
$\sum_{j\ne i} U_j^p\leq(\sum_{j\ne i} U_j)^p$. The rescaled potential converges to
$p\gamma_n U^{p-1}$ by \eqref{eq:ring-core-background-input}. After extracting a subsequence of the coefficients
$(b_{\alpha i})_{\alpha=0}^n$, elliptic estimates give a locally uniform limit $v_\infty$ with
$|v_\infty|\leq U$. Its source in the limiting equation is $U^{p-1}\sum_{\alpha=0}^n b_{\alpha,\infty} Z_\alpha$.

In the rescaled coordinates the moments against $U^{p-1}Z_\alpha$ vanish, since the change of basis
\eqref{def:Yaj} is invertible. The integral of $U^{p-1}|Z_\alpha v_i|$ over $|y|>R$ is at most
$C_n\int_{|y|>R}U^{p+1}+C_n\sum_{j\ne i}\int_{\mathbb R^n}U_i^pU_j$.
Thus 
\[\int_{\mathbb R^n}U^{p-1}Z_\alpha v_\infty=0,\quad 0\leq \alpha \leq n\]
Since $|v_\infty|\leq U$ and \eqref{eq:single-bubble-limit-energy} give
$v_\infty\in D^{1,2}$,  \eqref{eq:projected-single-bubble} gives $v_\infty=0$ and
$b_{\alpha,\infty}=0$ for every $\alpha$.
Since the indices and convergent subsequences were arbitrary, for every fixed $R$,
\begin{equation*}
\max_{1\leq i\leq 2k}\sup_{B(\xi_i,R\mu)}\frac{|v|}{U_i}
+\max_{\substack{0\leq\alpha\leq n\\1\leq i\leq 2k}}|b_{\alpha i}|\longrightarrow0.
\end{equation*}

\medskip

\emph{Step 2: Limit at the central bubble.} The equation \eqref{eq:projected-injectivity} implies the Newtonian representation.
\begin{equation*}
v=\mathcal N(p\gamma_n|u_k|^{p-1}v)-\frac1{p\gamma_n}\sum_{\alpha,i}b_{\alpha i}Y_{\alpha i},
\end{equation*}
Indeed, the difference of the two sides is harmonic and bounded, so it vanishes.

The three-kernel inequality \eqref{eq:contradiction-three-kernel} and
$W=\gamma_n\mathcal N(\sum_i U_i^p)$ give 
\[\mathcal N(aW)\leq C_n\|\mathcal Na\|_\infty W\]
for every nonnegative $a$.
By \eqref{eq:contradiction-potential-inputs} and $|v|\leq W$, replacing $p\gamma_n|u_k|^{p-1}$ by
$\sum_{i=0}^{2k} p\gamma_n U_i^{p-1}$ in the representation costs $o(1)W$.
For fixed $R$, the satellite potentials integrated over their respective balls $B(\xi_i,R\mu)$
sum to $o(1)W$ by Step 1 and $p\gamma_n\mathcal N(U_i^p)=pU_i$. The sum of the tails is at most
$(C_n R^{-2}+o(1))W$ by \eqref{eq:contradiction-summed-tails} and the bound on $\mathcal N(aW)$.
Letting $k\to\infty$ and then $R\to\infty$, and using Step 1 for the satellite multipliers, gives
\begin{equation*}
v=\mathcal N(p\gamma_n U^{p-1}v)-\frac1{p\gamma_n}\sum_{\alpha=0}^n b_{\alpha0}Z_\alpha+o(1)W
\end{equation*}
uniformly in the sense that the last term divided by $W$ tends uniformly to zero.

Off the limiting circle $\Sigma$, we have $W\to U$ locally uniformly. By the equation and
elliptic estimates we may take a locally uniform limit $v_\infty$ there, with $|v_\infty|\leq U$,
along a subsequence on which $b_{\alpha0}\to b_{\alpha0,\infty}$ for every $\alpha$.
For fixed $A>2$ and $0<t<1$, the central potential restricted to $B_A(0)\setminus T_t$ passes
to the limit by local uniform convergence. Its complement costs at most $C_n(A^{-2}+t^2)W$
by the \eqref{eq:A1-unit},
\eqref{eq:contradiction-tube-bound}, and the bound on $\mathcal N(aW)$.
Letting $A\to\infty$ and $t\downarrow0$ gives
\[v_\infty=\mathcal N(p\gamma_n U^{p-1}v_\infty)-(p\gamma_n)^{-1}\sum_{\alpha=0}^n b_{\alpha0,\infty} Z_\alpha,\quad \mathbb R^n \setminus \Sigma.\]
This identity holds almost everywhere and yields the limiting projected equation on
all of $\mathbb R^n$ in distributions. The central moments pass to the limit by dominated
convergence for the bound $U^{p+1}$ and the overlap estimate $\sum_{j\geq1}\int U^p U_j=o(1)$.
The bound $|v_\infty|\leq U$ and \eqref{eq:single-bubble-limit-energy} give
$v_\infty\in D^{1,2}$. By \eqref{eq:projected-single-bubble}, $v_\infty=0$ and every
$b_{\alpha0,\infty}=0$. Thus, for fixed $A,t$
\[\sup_{B_A(0)\setminus T_t}|v|/U+|b_{\alpha 0}|\to0.\]

\emph{Step 3: Global contradiction.} In the preceding Newtonian representation the central potential restricted to $B_A(0)\setminus T_t$ is
then $o(1)W$.
\[\mathcal N(\mathbf{1}_{B_A(0)\setminus T_t}p\gamma_n|u_k|^{p-1}v)-\frac1{p\gamma_n}\sum_{\alpha,i}b_{\alpha i}Y_{\alpha i} \mathbf{1}_{B_A(0)\setminus T_t}= o(1)W \]
The bound on $\mathcal N(aW)$, together with the tail estimate
\eqref{eq:contradiction-one-bubble-tails} outside $B_A(0)$ and the tube estimate
\eqref{eq:contradiction-tube-bound} on $T_t$, bounds the complementary contribution by
$C_n(A^{-2}+t^2)W$.
The remaining projection term is $o(1)W$. Therefore, by Step 1,
\begin{equation*}
\limsup_{k\to\infty}\left(\sup_{\mathbb R^n}\frac{|v|}{W}+\|b\|_{\ell^\infty}\right)
\leq C_n(A^{-2}+t^2).
\end{equation*}
Taking $A\to\infty$ and $t\downarrow0$ contradicts the normalization.

\end{proof}

\begin{proof}[Proof of Proposition~\ref{prop:full-Green}]
For each sufficiently large fixed $k$, Lemma~\ref{lem:projected-injectivity} gives injectivity of
the projected operator on the subspace with zero moments. The Fredholm alternative gives invertibility
on that subspace. We then apply the construction of elliptic Green functions with finitely many
moment conditions. For the underlying scalar Green-function
theory on compact manifolds with bounded potentials, see
\cite[Theorem~1]{robert2010green}; related projected and modified
constructions appear in \cite{premoselli2022towers},
\cite[Appendix~C, Proposition~C.1]{guoHuLiu2023henon}, and
\cite[Proposition~2.1]{guoHu2023higher}.
Applied after stereographic compactification to the given
operator and moment fields, this construction gives a real
symmetric kernel satisfying \eqref{eq:projected-Green-equation}
and the preliminary bounds
\begin{equation*}
|G(x,\zeta)|\leq C_{n,k}\Gamma(x,\zeta),
\qquad
|b_{\alpha j}(\zeta)|\leq C_{n,k}U_j(\zeta).
\end{equation*}
These constants may depend on $k$, but are uniform in the pole
$\zeta$ and the finitely many indices $\alpha,j$. In the following, we will prove the constant is also
independent of $k$.

We first claim that
\begin{equation}
\label{eq:contradiction-coefficient-bound}
|b_{\alpha j}(\zeta)| \leq C_n\left(\sup_{x\ne\zeta}
\frac{|G_k(x,\zeta)|}{\Gamma(x,\zeta)}+1\right)U_j(\zeta),\qquad
0\leq\alpha\leq n,\quad 0\leq j\leq 2k.
\end{equation}
Then \eqref{eq:projected-Green-coefficient-bound} will follow from \eqref{eq:projected-Green-uniform-bounds}.
To prove the claim,
multiplying \eqref{eq:projected-Green-equation} by $Y_{\alpha i}$ and integration by parts give
\begin{equation*}
\sum_{j=0}^{2k}\sum_{\beta=0}^n
\mathcal A_{\alpha i,\beta j}b_{\beta j}=\int_{\mathbb R^n}G(x,\zeta)L_kY_{\alpha i} - Y_{\alpha i}(\zeta):= s_{\alpha i}.
\end{equation*}
where $\mathcal A_{\alpha i,\beta j}:=\int U_i^{p-1}Y_{\alpha i}Y_{\beta j}$ is the local Gram matrix. Since
$\mathcal A_{\alpha i,\beta j} = \mathcal A_{\beta j,\alpha i}$, the above can be written in matrix form
$\mathcal A b = s$.

For a coefficient array $c=(c_{\alpha i})$, introduce the norm
\begin{equation*}
\|c\|_{\zeta}:=\max_{\substack{0\leq\alpha\leq n\\0\leq i\leq 2k}}
\frac{|c_{\alpha i}|}{U_i(\zeta)}.
\end{equation*}

The triangle inequality implies
$\Gamma(x,z)\Gamma(z,y)\leq C_n\Gamma(x,y)(\Gamma(x,z)+\Gamma(y,z))$.
The correction bounds in \eqref{eq:ring-core-correction-decay} and \eqref{eq:packing} give
$|u_k|^{p-1}\leq C_n(U^{p-1}+\sum_{j=1}^{2k}U_j^{p-1})$.
On a core the nearest bubble dominates the bubble sum, and on $\Omega$ that sum is bounded by $C_n U$.
Since
$U_i=\gamma_n\mathcal N(U_i^p)$, Tonelli's theorem and \eqref{eq:contradiction-summed-tails} give
$p\gamma_n\mathcal N\bigl((|u_k|^{p-1}+U_i^{p-1})U_i\bigr)\leq C_nU_i$.
Using
$L_kY_{\alpha i}=p\gamma_n\bigl(|u_k|^{p-1}-U_i^{p-1}\bigr)Y_{\alpha i}$ and
$|Y_{\alpha i}|\leq C_nU_i$, we obtain
\begin{equation*}
\begin{aligned}
|s_{\alpha i}|
&\leq C_n\sup_{x\ne\zeta}
\frac{|G_k(x,\zeta)|}{\Gamma(x,\zeta)}\mathcal N\bigl[
p\gamma_n(|u_k|^{p-1}+U_i^{p-1})U_i\bigr](\zeta)+C_nU_i(\zeta)
\\
&\leq C_n\left(\sup_{x\ne\zeta}
\frac{|G(x,\zeta)|}{\Gamma(x,\zeta)}+1\right)U_i(\zeta).
\end{aligned}
\end{equation*}
Therefore, to prove \eqref{eq:contradiction-coefficient-bound}, it suffices to establish
$\|\mathcal A^{-1}c\|_{\zeta}\leq C_n\|c\|_{\zeta}$.
Recall that $\mathcal A = C(n)(I+\mathsf E)$ which satisfies $\mathsf E[0,0]=0$ and
\begin{equation*}
\begin{aligned}
\|\mathsf E[0,j]\|_\infty+\|\mathsf E[j,0]\|_\infty
&\leq C_n\mu^{\frac{n-2}{2}},\qquad 1\leq j\leq 2k,
\\
\sup_{1\leq i\leq 2k}\sum_{j=1}^{2k}
\|\mathsf E[i,j]\|_\infty
&\leq C_n\mu^{n-2}k^{n-2}
\leq C_n\mu^{\frac{n-2}{2}}.
\end{aligned}
\end{equation*}
where
\begin{equation*}
\|\mathsf E[i,j]\|_\infty=\sup_{c\ne0}\frac{|\mathsf E[i,j]c|_\infty}{|c|_\infty}=\max_{0\leq\alpha\leq n}\sum_{\beta=0}^n|\mathsf E_{\alpha i,\beta j}|.
\end{equation*}
In particular,
\begin{equation*}
\|\mathsf E\|_\infty\leq C_nk\mu^{(n-2)/2}, \qquad \|\mathsf E^2\|_\infty\leq C_nk \mu^{n - 2}
\end{equation*}

To derive the needed estimate, fix distinct ring indices $i,j$
and put $r_\ell(x):=|x-\xi_\ell|$ for $\ell=i,j$.
Since $r_i\leq r_j+|d_{ij}|$, it follows that
\begin{equation*}
\begin{aligned}
\frac{U_j(\zeta)}{U_i(\zeta)}
&\leq C_n\left(\frac{\mu^2+r_i(\zeta)^2}{\mu^2+r_j(\zeta)^2}\right)^{\frac{n-2}{2}}
\leq C_n\left(1+\frac{|d_{ij}|^2}{\mu^2+r_j(\zeta)^2}\right)^{\frac{n-2}{2}}
\\
&\leq C_n\left[1+\frac{|d_{ij}|^{n-2}}{(\mu^2+r_j(\zeta)^2)^{(n-2)/2}}\right].
\end{aligned}
\end{equation*}
Multiplying the ratio estimate by $\mu^{n-2}|d_{ij}|^{2-n}$
therefore gives
\begin{equation*}
\mu^{n-2}|d_{ij}|^{2-n} \frac{U_j(\zeta)}{U_i(\zeta)} \leq C_n\left[ \left(\frac{\mu}{|d_{ij}|}\right)^{n-2} +\mu^{\frac{n-2}{2}}U_j(\zeta)\right].
\end{equation*}
Summing this inequality controls the ring--ring blocks, since
$\mu^{\frac{n-2}{2}}\sum_{j=1}^{2k}U_j(\zeta)\leq C_n$.
The mixed blocks are controlled by
\begin{equation*}
\mu^{\frac{n-2}{2}}\frac{U(\zeta)}{U_i(\zeta)}\leq C_n, \qquad \mu^{\frac{n-2}{2}} \frac{\sum_{j=1}^{2k}U_j(\zeta)}{U(\zeta)}\leq C_n.
\end{equation*}
It follows that
\begin{equation*}
\|\mathsf E\|_{\zeta} :=\sup_{c\ne0}\frac{\|\mathsf E c\|_{\zeta}}{\|c\|_{\zeta}} \leq C_n.
\end{equation*}

A higher power is small even in this weighted norm.
The bubble ratios above, with $|d_{ij}|\leq2$, imply $\max_{0\leq i\leq 2k}U_i(\zeta)
\leq C_n\mu^{2-n}{\min_{0\leq i\leq 2k}U_i(\zeta)}$.
Comparison of these two norms gives, for any block
matrix $\mathsf B$,
\begin{equation*}
\|\mathsf B\|_{\zeta}
\leq\frac{\max_iU_i(\zeta)}{\min_iU_i(\zeta)}
\|\mathsf B\|_\infty.
\end{equation*}
Apply this to the fourth power and use the preceding estimate
for the square:
\begin{equation*}
\begin{aligned}
\|\mathsf E^4\|_{\zeta}
&\leq C_n\mu^{2-n}\|\mathsf E^2\|_\infty^2\leq C_nk^2\mu^{n-2}\leq C_n k^{6-2n}
\longrightarrow0.
\end{aligned}
\end{equation*}
After discarding finitely many terms, this norm is at most $1/2$.
The algebraic identity $(I+\mathsf E)(I-\mathsf E+\mathsf E^2-\mathsf E^3)$
now yields the convergent inverse formula
\begin{equation*}
\begin{aligned}
(I+\mathsf E)^{-1}
&=(I-\mathsf E+\mathsf E^2-\mathsf E^3)
\sum_{q=0}^{\infty}(\mathsf E^4)^q.
\end{aligned}
\end{equation*}
Its norm is uniformly bounded, since the finite polynomial is bounded
by $\|\mathsf E\|_{\zeta}\leq C_n$, and the series has norm
at most $2$. Thus this proves $\|\mathcal A^{-1}c\|_{\zeta}\leq C_n\|c\|_{\zeta}$ and hence
\eqref{eq:contradiction-coefficient-bound}.

It suffices to prove \eqref{eq:projected-Green-uniform-bounds}. Argue by contradiction.
Suppose that \eqref{eq:projected-Green-uniform-bounds} fails.
We first reduce to poles in the closed unit ball. For $x\ne0$, set
$x^*=x/|x|^2$. Recall that $u_k$ is Kelvin invariant, and $Y_{0j}$ is Kelvin odd and $Y_{\alpha j}$ is Kelvin even for $1\leq\alpha\leq n$, including the central bubble case $j = 0$. Then
$L_k(\mathcal K v)(x)=|x|^{-n-2}(L_kv)(x^*)$.

For $\zeta\ne0$, the source transformation
$h(x)\mapsto |x|^{-n-2}h(x^*)$ sends $\delta_\zeta$ to
$|\zeta|^{2-n}\delta_{\zeta^*}$.
It follows that $|\zeta|^{n-2}\mathcal K G_k(\cdot,\zeta)$ satisfies
the projected Green equation with pole at $\zeta^*$ 
By uniqueness of fixed $k$,
\begin{equation*}
G_k(x,\zeta^*)=|\zeta|^{n-2}|x|^{2-n}G_k(x^*,\zeta),\qquad
\Gamma(x,\zeta^*)=|\zeta|^{n-2}|x|^{2-n}\Gamma(x^*,\zeta).
\end{equation*}
Thus $G_k(x,\zeta^*)/\Gamma(x,\zeta^*) = G_k(x^*,\zeta)/\Gamma (x^*,\zeta)$.
By continuity at $x=0$, the supremum of the kernel ratio is the same
at $\zeta$ and $\zeta^*$. Thus we can invert any pole outside the unit ball
and leave poles inside it unchanged.

The preliminary bound for each fixed $k$ allows us to choose an
unbounded subsequence of crown indices, still denoted by $k$,
and poles $|\zeta_k|\leq1$ such that
$M_k:=\sup_{x\ne\zeta_k}\frac{|G_k(x,\zeta_k)|}{\Gamma(x,\zeta_k)}\to\infty$.
 Set
\begin{equation*}
\psi_k(x):=\frac{G_k(x,\zeta_k)}{M_k},
\qquad \nu_k:=M_k^{-1}\longrightarrow0.
\end{equation*}
Throughout the contradiction argument, $b_{\alpha j}$ denotes the
original coefficient $b_{\alpha j}(\zeta_k)$ divided by $M_k$.
Thus $\psi_k$ satisfies
\begin{align}
\label{eq:contradiction-normalization}
\begin{split}
L_k\psi_k
&=\nu_k\delta_{\zeta_k}
+\sum_{j=0}^{2k}U_j^{p-1}\sum_{\alpha=0}^nb_{\alpha j} Y_{\alpha j},\quad \mathcal M(\psi_k)=0,
\\
|\psi_k(x)|&\leq\Gamma(x,\zeta_k),
\qquad
\sup_{x\ne\zeta_k}\frac{|\psi_k(x)|}{\Gamma(x,\zeta_k)}=1.
\end{split}
\end{align}

\medskip

\emph{Step 1: a pole in a ring core.}
After extraction, either
$\min_j|\zeta_k-\xi_j|/\mu\to\infty$, or there is an exceptional index
$e$ with $|\zeta_k-\xi_e|\leq M\mu$ for some fixed $M$. In the latter
case set $x_e(y):=\xi_e+\mu\mathcal R_e y$ and
$\widehat\zeta_k:=\mu^{-1}\mathcal R_e^{-1}(\zeta_k-\xi_e)$, so
$\widehat\zeta_k\to\widehat\zeta_\infty$ after extraction. Put
\begin{equation*}
v_k(y):=\frac{\mu^{(n-2)/2}}{U_e(\zeta_k)}\psi_k(x_e(y)).
\end{equation*}
Since $U_e(\zeta_k)=\mu^{-(n-2)/2}U(\widehat\zeta_k)$, the
bound $|\psi_k(x)|\leq\Gamma(x,\zeta_k)$ becomes
\begin{equation}\label{pt-ctrl}
|v_k(y)|\leq\frac{C_n}{U(\widehat\zeta_k)}|y-\widehat\zeta_k|^{2-n}\leq C_{n,M}|y-\widehat\zeta_k|^{2-n}.
\end{equation}
In particular, the functions $v_k$ are uniformly locally integrable,
including across the moving pole:
$\int_{B(\widehat\zeta_k,t)}|v_k|\leq C_{n,M}t^2$.

We now write the rescaled equation explicitly. Use the component formulas \eqref{def:Yaj} and set
\begin{align}
c_0=\frac{\mu b_{0e}+\rho b_{1e}}{U_e(\zeta_k)},\quad c_1=\frac{\rho b_{0e}-\mu b_{1e}}{U_e(\zeta_k)},\quad c_\alpha&=\frac{b_{\alpha e}}{U_e(\zeta_k)}\quad 2\leq\alpha\leq n.
\end{align}
The coefficient estimate gives $|c|\leq C_n$.
Rescaling \eqref{eq:contradiction-normalization} now yields
\begin{equation}
\label{eq:contradiction-pole-ring-equation}
\Delta v_k+Vv_k =\frac{\nu_k}{U(\widehat\zeta_k)}\delta_{\widehat\zeta_k} +U^{p-1}\sum_{\alpha=0}^nc_\alpha Z_\alpha+\mathcal E.
\end{equation}
where $V(y)=\mu^2p\gamma_n|u_k(x_e(y))|^{p-1}$ and $\mathcal E$ collects the foreign projection sources
\begin{equation*}
\mathcal E(y):=\frac{\mu^{\frac{n+2}{2}}}{U_e(\zeta_k)} \sum_{\substack{0\leq j\leq 2k\\j\ne e}} U_j^{p-1}(x_e(y))\sum_{\alpha=0}^nb_{\alpha j} Y_{\alpha j}(x_e(y)).
\end{equation*}
For every fixed $R$ the central source is $O_R(\mu^2)$, since $U(\zeta_k)/U_e(\zeta_k)=O_R(\mu^{(n-2)/2})$.
On $B_R$, we have $U_j(x_e(y))^p\leq C_R\mu^{(n+2)/2}|d_{ej}|^{-n-2}$ and
$U_j(\zeta_k)/U_e(\zeta_k)\leq C_R(\mu/|d_{ej}|)^{n-2}$ for $j\ne0,e$. Using \eqref{eq:packing}, we obtain
\begin{equation*}
\|\mathcal E\|_{L^\infty(B_R)}\leq C_R\mu^2+
C_R\sum_{\substack{1\leq j\leq2k\\j\ne e}}(\mu/|d_{ej}|)^{2n}
=o(1).
\end{equation*}

Going to a  subsequence if necessary,  we assume $c\to c_\infty$. The pointwise
bound \eqref{pt-ctrl} and local elliptic estimates imply $v_k$ converges to a function $v_\infty$ locally
uniformly away from $\widehat\zeta_\infty$. Moreover, \eqref{pt-ctrl} also gives $v_k\to v_\infty$ in $L^1_{\mathrm{loc}}$.
Consequently, \eqref{eq:contradiction-pole-ring-equation} passes
to the distributional equation on the whole space
\begin{equation}
\label{eq:contradiction-pole-ring-limit}
\Delta v_\infty+p\gamma_n U^{p-1}v_\infty=U^{p-1}\sum_{\alpha=0}^n(c_\infty)_\alpha Z_\alpha.
\end{equation}
Standard elliptic regularity makes $v_\infty$
smooth across $\widehat\zeta_\infty$. The same pointwise bound gives
$v_\infty(y)=O(|y|^{2-n})$ at infinity.
Thus $|v_\infty|\leq CU$ globally, and \eqref{eq:single-bubble-limit-energy} gives
$v_\infty\in D^{1,2}$.

We also retain every local moment. The exact moments \eqref{eq:contradiction-normalization} read
\begin{equation*}
\int_{\mathbb R^n}U^{p-1}Z_\alpha v_k=0,\qquad 0\leq\alpha\leq n.
\end{equation*}
Use $|Z_\alpha|\leq C_n U$ and $|v_k|\leq C_{n,M}|y-\widehat\zeta_k|^{2-n}$, we obtain
\begin{align*}
\int_{|y|>R} U^{p - 1}|Z_\alpha v_k|\,dy \leq C_{n,M}\int_{|y|>R}|y- \widehat \zeta_k|^{2 - n}U^p(y)dy \leq C_{n,M} R^{-n}.
\end{align*}
Combining them with local $L^1$ convergence yields $\int_{\mathbb R^n}U^{p-1}Z_\alpha v_\infty=0$ for
$0\leq \alpha \leq n$.
With the equation \eqref{eq:contradiction-pole-ring-limit} and these moments,
Lemma~\ref{lem:projected-single-bubble} gives $v_\infty=0$ and $c_\infty=0$. By compactness this yields
$|c|\to0$ and $v_k\to0$ locally uniformly away from $\widehat\zeta_\infty$.

 Next, we claim that
\begin{equation*}
\sup_{y\in B_R(0)\setminus\{\widehat\zeta_k\}} |y-\widehat\zeta_k|^{n-2}|v_k(y)|\longrightarrow0 \qquad\text{for every fixed }R.
\end{equation*}

Suppose not, then there exists some $R$, a constant $\eta>0$,
and points $y_k\in B_R(0)\setminus\{\widehat\zeta_k\}$ such that
$r_k^{n-2}|v_k(y_k)|\geq\eta$ for $r_k:=|y_k-\widehat\zeta_k|$.
Local uniform convergence away from $\widehat\zeta_\infty$ implies
$r_k\to0$. Now we rescale $v_k$ to 
\begin{equation*}
w_k(z):=r_k^{n-2}v_k(\widehat\zeta_k+r_kz),\qquad z_k:=\frac{y_k-\widehat\zeta_k}{r_k}\in\mathbb S^{n-1}.
\end{equation*}
By \eqref{pt-ctrl}, $|w_k(z)|\leq C_{n,M}|z|^{2-n}$. By
\eqref{eq:contradiction-pole-ring-equation}, $w_k$ satisfies
\begin{equation*}
\Delta w_k+r_k^2V(\widehat\zeta_k+r_kz)w_k=\frac{\nu_k}{U(\widehat\zeta_k)}\delta_0+r_k^n F_k(\widehat\zeta_k+r_kz),
\end{equation*}
where $F_k=U^{p-1}\sum_{\alpha=0}^nc_\alpha Z_\alpha+\mathcal E$.
Both $V$ and $F_k$ are uniformly bounded on fixed balls. Using $r_k \to 0$ and pointwise bound of $w_k$, going to a subsequence if necessary, $w_k$ converges to some
$w$ with $\Delta w = 0$ locally uniformly off $0$. The bound
$\int_{B(0,t)}|w_k|\,dz\leq C_{n,M}t^2$ also gives convergence in
$L^1_{\mathrm{loc}}$.
Thus $w$ harmonic in distribution sense on all of $\mathbb R^n$. Using Weyl's lemma, $w$ is harmonic in classical
sense. It inherits
the decay bound $C_{n,M}|z|^{2-n}$ and hence vanishes by Liouville's
theorem. Uniform convergence on $\mathbb S^{n-1}$ then contradicts
$|w_k(z_k)|\geq\eta$.

Recall the normalization
$\frac{|\psi_k(x_e(y))|}{\Gamma(x_e(y),\zeta_k)} =\frac{U(\widehat\zeta_k)|v_k(y)|}{\Gamma(y,\widehat\zeta_k)}$.
Hence, in the original coordinates,
\begin{equation*}
\delta(R):= \sup_{\substack{x\in B(\xi_e,R\mu)\\x\ne\zeta_k}} \frac{|\psi_k(x)|}{\Gamma(x,\zeta_k)} \longrightarrow0 \qquad\text{for every fixed }R.
\end{equation*}

\emph{Step 2: The central limit.}
Since $|\zeta_k|\leq1$, pass to a subsequence with
$\zeta_k\to\zeta_\infty$.
On compact subsets of $\mathbb R^n\setminus(\Sigma\cup\{\zeta_\infty\})$,
the pointwise bound on $\psi_k$ and the bound on $p\gamma_n|u_k|^{p-1}$ are uniform.
The ring projection sources in the equation for $\psi_k$ satisfies 
\begin{align*}
    \Big|\sum_{j=1}^{2k}U_j^{p-1}\sum_{\alpha=0}^nb_{\alpha j} Y_{\alpha j}\Big|(x)\leq C_n \sum_{j = 1}^{2k} U_j(\zeta_k)U_j^p(x)\leq C_n \mu^{\frac{n + 2}{2}}\sum_{j = 1}^{2k}U_j(\zeta_k)\leq C\mu^2
\end{align*}
Local elliptic estimates in \eqref{eq:contradiction-normalization}
therefore give, after taking a subsequence, $\psi_k\to\psi_\infty$
locally uniformly on $\mathbb R^n\setminus(\Sigma\cup\{\zeta_\infty\})$
and $b_{\alpha0}\to b_{\alpha0,\infty}$.
The bound $|\psi_k|\leq\Gamma(\cdot,\zeta_k)$ gives
$\int_{B(\zeta_k,t)}|\psi_k|\leq C_nt^2$ and uniform bounds away
from the moving pole on bounded sets. Thus the convergence also holds
in $L^1_{\mathrm{loc}}(\mathbb R^n)$.

We pass to the limit in \eqref{eq:contradiction-normalization} on
all of $\mathbb R^n$. The Dirac coefficient $\nu_k$ tends
to zero. Set $a_k=p\gamma_n\bigl(|u_k|^{p-1}-U^{p-1}-\sum_{j=1}^{2k}U_j^{p-1}\bigr)$.
The pointwise bound on $\psi_k$ and \eqref{eq:contradiction-potential-inputs}
give
\begin{equation*}
\int |a_k\psi_k|\leq\mathcal N(|a_k|)(\zeta_k)=o(1).
\end{equation*}
The ring potentials with $j\ne e$ satisfy
\begin{equation*}
\sum_{\substack{1\leq j\leq 2k\\j\ne e}}\int p\gamma_n U_j^{p-1}|\psi_k|
\leq \sum_{\substack{1\leq j\leq 2k\\j\ne e}}
\mathcal N(p\gamma_n U_j^{p-1})(\zeta_k)\longrightarrow0
\end{equation*}
by \eqref{eq:contradiction-nearest-center}, where the omitted index is absent when there is no exceptional
core. If the exceptional index
$e$ exists, the bound $\delta(R)$ from Step 1 on $B(\xi_e,R\mu)$
and the potential tail in \eqref{eq:contradiction-single-tails} give
\begin{equation*}
\int p\gamma_n U_e^{p-1}|\psi_k|\leq \delta(R)\mathcal N(p\gamma_n U_e^{p-1})(\zeta_k)+C_nR^{-2}.
\end{equation*}
Since $\mathcal N(p\gamma_n U_e^{p-1})(\zeta_k)$ is uniformly bounded, taking $k\to\infty$
and then $R\to\infty$ gives $\int p\gamma_n U_e^{p-1}|\psi_k|\to0$ as well.
For the ring projection sources, use $\int U_j^p\leq C_n\mu^{(n-2)/2}$:
\begin{equation*}
\int U_j^{p-1}\left|\sum_{\alpha=0}^n b_{\alpha j}Y_{\alpha j}\right|
\leq C_n\mu^{\frac{n-2}{2}}\max_{0\leq\alpha\leq n}|b_{\alpha j}|.
\end{equation*}
The coefficient bound and \eqref{eq:contradiction-nearest-center}
make the sum over $j\ne e$ tend to zero. For the exceptional term,
Step 1 gives $\max_\alpha|b_{\alpha e}|=o(U_e(\zeta_k))$.
Since $\mu^{(n-2)/2}U_e(\zeta_k)\leq C_n$, this term also tends to zero.

These $L^1$ estimates allow testing across both $\Sigma$ and the
limiting pole. Passing to the limit gives, in distributions on
$\mathbb R^n$,
\begin{equation*}
(\Delta+p\gamma_n U^{p-1})\psi_\infty=U^{p-1}\sum_{\alpha=0}^n b_{\alpha0,\infty}Z_\alpha.
\end{equation*}
Also, $|U^{p-1}Z_\alpha|\leq C_nU^p$. Since $|\zeta_k|\leq1$,
$U^p(x)|\psi_k(x)|\leq C_n|x|^{-2n}$ for $|x|\geq2$.
This controls the tails, so the central moments pass to the limit:
$\int U^{p-1}Z_\alpha\psi_\infty=0$ for every $\alpha$.

Elliptic regularity makes $\psi_\infty$ smooth, and the limiting bound
$|\psi_\infty(x)|\leq\Gamma(x,\zeta_\infty)$ gives
$\psi_\infty(x)=O(|x|^{2-n})$ at infinity. Thus $|\psi_\infty|\leq CU$, and
\eqref{eq:single-bubble-limit-energy} gives $\psi_\infty\in D^{1,2}$.
Lemma~\ref{lem:projected-single-bubble}
gives $\psi_\infty=0$ and $b_{\alpha0,\infty}=0$ for every $\alpha$.
Thus
\begin{equation*}
\psi_k\longrightarrow0\quad
\text{locally uniformly on }\mathbb R^n\setminus(\Sigma\cup\{\zeta_\infty\}),\qquad
\max_{0\leq\alpha\leq n}|b_{\alpha0}|\longrightarrow0.
\end{equation*}

\emph{Step 3: The remaining ring cores.}
We will need a product bound. Multiplying the bubble formulas
by $|x-\zeta_k|^{n-2}$ and using
$|x-\zeta_k|\leq r_j(x)+r_j(\zeta_k)$ gives
\[U_j(x)U_j(\zeta_k)\leq C_n\Gamma(x,\zeta_k)\mu^{\frac{n-2}{2}}\big(U_j(x)+U_j(\zeta_k)\big)\]
for
$j \geq 1$. The same triangle inequality holds for the central term. Applying
\eqref{eq:contradiction-nearest-center} and $\mu^{\frac{n-2}{2}}U_{j_*}\leq C_n$, we obtain 
\begin{equation}
\label{eq:contradiction-bubble-products}
\begin{aligned}
\sum_{j=0}^{2k}U_j(x)U_j(\zeta_k)&\leq C_n\Gamma(x,\zeta_k).
\end{aligned}
\end{equation}

The normalized equation gives the exact Newtonian representation
\begin{align}
\begin{split}\label{eq:contradiction-Newtonian-representation}
\psi_k&=-\nu_k\Gamma(\cdot,\zeta_k)
+\mathcal N\bigl(p\gamma_n|u_k|^{p-1}\psi_k\bigr)
-\frac1{p\gamma_n}\sum_{j=0}^{2k}\sum_{\alpha=0}^nb_{\alpha j} Y_{\alpha j}.\\
&= \mathcal N\bigl(p\gamma_nU^{p-1}\psi_k\bigr)+\sum_{j = 1}^{2k}\mathcal N\bigl(p\gamma_nU_j^{p-1}\psi_k\bigr)-\frac1{p\gamma_n}\sum_{j=0}^{2k}\sum_{\alpha=0}^nb_{\alpha j} Y_{\alpha j}+o(1)\Gamma (\cdot, \zeta_k)
\end{split}
\end{align}
where in the last step, we used \eqref{eq:contradiction-potential-inputs} and the three-kernel
inequality \eqref{eq:contradiction-three-kernel}.

When an exceptional bubble exists, the local estimate from Step 1
controls its contribution to the representation.
Split $p\gamma_n U_e^{p-1}\psi_k$ into $B(\xi_e,R\mu)$ and its complement.
The three-kernel inequality and the potential tail estimate give
\begin{equation*}
\sup_{x\ne\zeta_k} \frac{\mathcal N(p\gamma_n U_e^{p-1}|\psi_k|)(x)}{\Gamma(x,\zeta_k)} \leq C_n\delta(R)+C_nR^{-2}.
\end{equation*}
Taking $\limsup_{k\to\infty}$ and then $R\to\infty$ makes the
right side zero. The projection term obeys
\begin{equation*}
\begin{aligned}
\left|\sum_{\alpha=0}^nb_{\alpha e}Y_{\alpha e}(x)\right|
&\leq C_n\max_{0\leq\alpha\leq n}
\frac{|b_{\alpha e}|}{U_e(\zeta_k)}U_e(x)U_e(\zeta_k)=o(1)\Gamma(x,\zeta_k),
\end{aligned}
\end{equation*}
by \eqref{eq:contradiction-bubble-products}.
Thus, uniformly for all original-coordinate points $x\ne\zeta_k$,
\begin{equation}
\label{eq:contradiction-exceptional-core}
\mathcal N(p\gamma_n U_e^{p-1}|\psi_k|)(x) +\left|\sum_{\alpha=0}^nb_{\alpha e} Y_{\alpha e}(x)\right| =o(1)\Gamma(x,\zeta_k).
\end{equation}

For the central potential term, the three-kernel inequality
\eqref{eq:contradiction-three-kernel} gives, for $x\ne\zeta_k$,
\begin{equation*}
\frac{|\mathcal N(p\gamma_n U^{p-1}\psi_k)(x)|}{\Gamma(x,\zeta_k)}
\leq C_n\int_{\mathbb R^n}\bigl(\Gamma(x,z)+\Gamma(\zeta_k,z)\bigr)
\frac{ U(z)^{p-1}|\psi_k(z)|}{\Gamma(z,\zeta_k)}\,dz.
\end{equation*}
We estimate the integral with kernel $\Gamma(y,z)$ uniformly in
the evaluation point $y\in\mathbb R^n$. On $B_A(0)\cap B(y,t)$,
the source factor is bounded and the kernel integrates to at most
$C_nt^2$. On $B_A(0)\setminus B(y,t)$, the kernel is bounded by
$C_nt^{2-n}$. The contribution from outside $B_A(0)$ is at most
$C_nA^{-2}$ by
\eqref{eq:A1-unit-1}. Thus, for $A\geq2$ and
$0<t<1$,
\begin{equation*}
\int_{\mathbb R^n}\Gamma(y,z)
\frac{ U(z)^{p-1}|\psi_k(z)|}{\Gamma(z,\zeta_k)}\,dz
\leq C_nt^2
+C_nt^{2-n}\int_{B_A(0)}
\frac{ U(z)^{p-1}|\psi_k(z)|}{\Gamma(z,\zeta_k)}\,dz
+C_nA^{-2}.
\end{equation*}
In the first kernel term the small ball is $B(x,t)$; in the second
it is $B(\zeta_k,t)$. In each case it is centered at the singularity
of that kernel in the variable $z$.

Since $ U(z)^{p-1}|\psi_k(z)|/\Gamma(z,\zeta_k)$ is bounded by
$U(z)^{p-1}$. It tends to zero for $z\notin\Sigma\cup\{\zeta_\infty\}$:
Step 2 gives $\psi_k(z)\to0$ there, and $\Gamma(z,\zeta_k)$ tends to
the positive value $\Gamma(z,\zeta_\infty)$. By dominated convergence,
\[\int_{B_A(0)}
\frac{ U(z)^{p-1}|\psi_k(z)|}{\Gamma(z,\zeta_k)}\,dz \to 0\]
Taking $k\to\infty$ for fixed
$A,t$, then $t\downarrow0$ and $A\to\infty$, makes both integrals
tend to zero uniformly in $x$.

For the projection term, $|\zeta_k|\leq1$ gives
$|x-\zeta_k|\leq1+|x|$. Hence
$|Z_\alpha(x)|\leq C_n(1+|x|)^{2-n}\leq C_n\Gamma(x,\zeta_k)$.
Since $b_{\alpha0}\to0$ by Step 2, the projection term is also
$o(1)\Gamma(x,\zeta_k)$. We obtain, uniformly for $x\ne\zeta_k$,
\begin{equation}
\label{eq:contradiction-central-potential-smallness}
\left|\mathcal N(p\gamma_n U^{p-1}\psi_k)(x)\right|
+|\sum_{\alpha=0}^nb_{\alpha0} Z_\alpha(x)|
=o(1)\Gamma(x,\zeta_k).
\end{equation}

For the ring potentials the three-kernel inequality gives
\begin{equation}
\label{eq:contradiction-cross-potentials}
\mathcal N(p\gamma_n U_j^{p-1}|\psi_k|)(x)
\leq C_n\Gamma(x,\zeta_k)
\bigl(\mathcal N(p\gamma_n U_j^{p-1})(x)+\mathcal N(p\gamma_n U_j^{p-1})(\zeta_k)\bigr),
\end{equation}

Choose any remaining ring index $i$, possibly depending on $k$, and rescale
\begin{equation*}
v_k(y):=\frac{\mu^{\frac{n-2}{2}}}{U_i(\zeta_k)}
\psi_k(\xi_i+\mu\mathcal R_i y).
\end{equation*}
The rescaled pole goes to infinity, so $v_k$ is uniformly bounded
on each fixed ball. We shall take the limit for the Newtonian representation
\eqref{eq:contradiction-Newtonian-representation}. The projection coefficients are bounded by
\eqref{eq:contradiction-coefficient-bound}. On these balls the
incoming central terms vanish by
\eqref{eq:contradiction-central-potential-smallness}, and the
incoming foreign ring terms vanish by
\eqref{eq:contradiction-cross-potentials} and
\eqref{eq:contradiction-nearest-center}; the exceptional core is
already covered by \eqref{eq:contradiction-exceptional-core}.
 The own-potential tail outside a ball of radius $R$
in the rescaled variables contributes at most $C_nR^{-2}$ on
fixed balls, by \eqref{eq:contradiction-three-kernel} and
\eqref{eq:contradiction-single-tails}. Therefore every limiting profile
satisfies
\begin{equation}
\label{eq:contradiction-ring-integral-limit}
v_\infty=p\gamma_n\mathcal N(U^{p-1}v_\infty)
-\frac1{p\gamma_n}\sum_{\alpha=0}^nb_{\alpha,\infty} Z_\alpha.
\end{equation}
The local convergence and 
a consequence of \eqref{eq:contradiction-single-tails}
\begin{equation*}
\int_{|y|>R}U^p|v_k|
\leq \frac{\mathcal N(\mathbf1_{\{|x-\xi_i|>R\mu\}}U_i^p)(\zeta_k)}
{U_i(\zeta_k)}\leq C_nR^{-2}.
\end{equation*}
give that 
\begin{align*}
\int U^{p-1}Z_\alpha v_\infty=0,\quad 0\leq\alpha\leq n. 
\end{align*}

The pointwise bound for $v_k$ gives a bounded limit. The integral
identity \eqref{eq:contradiction-ring-integral-limit} then yields
\begin{equation*}
|v_\infty(y)|
\leq \|v_\infty\|_{L^\infty}\mathcal N(p\gamma_n U^{p-1})(y)
+\frac{1}{p\gamma_n}\sum_{\alpha=0}^n
|b_{\alpha,\infty}|\,|Z_\alpha(y)|.
\end{equation*}
The equation \eqref{eq:A1-unit-all} gives
$\mathcal N(p\gamma_n U^{p-1})(y)\to0$ as $|y|\to\infty$, and the Jacobi fields
decay as well. Thus $v_\infty(y)\to0$ at infinity.
We also need finite Dirichlet energy before applying Lemma~\ref{lem:projected-single-bubble}. Using the Newton formula at the beginning of Lemma \ref{app-1:Green}
\begin{equation*}
\mathcal N\bigl((1+|\cdot|)^{-a-4}\bigr)(y)\leq C_{n,a}\begin{cases}
(1+|y|)^{-a-2},&a<n-4,
\\
(1+|y|)^{2-n}\log(2+|y|),&a=n-4,
\\
(1+|y|)^{2-n},&a>n-4.
\end{cases}
\end{equation*}
Starting with boundedness, iterate this estimate in \eqref{eq:contradiction-ring-integral-limit},
using $U^{p-1}\leq C_n(1+|y|)^{-4}$ and $|Z_\alpha|\leq C_nU$.
Each iteration improves the decay by two powers until the integrable case is reached; at the
logarithmic endpoint, first bound the logarithm by an arbitrarily small positive power.
After finitely many iterations, $|v_\infty|\leq CU$.

Applying $-\Delta$ to \eqref{eq:contradiction-ring-integral-limit}
in distributions and using $-\Delta Z_\alpha=p\gamma_n U^{p-1}Z_\alpha$ gives
\begin{equation*}
(\Delta+p\gamma_n U^{p-1})v_\infty
=U^{p-1}\sum_{\alpha=0}^n b_{\alpha,\infty}Z_\alpha.
\end{equation*}
The equation and \eqref{eq:single-bubble-limit-energy} now give $v_\infty\in D^{1,2}$.
Together with the zero moments in \eqref{eq:contradiction-ring-integral-limit}, Lemma~\ref{lem:projected-single-bubble}
gives $v_\infty=0$ and $b_{\alpha,\infty}=0$ for every $\alpha$.
Since the sequence of indices was arbitrary, we have proved
\begin{equation}
\label{eq:contradiction-all-core-smallness}
\begin{aligned}
\max_{\substack{0\leq\alpha\leq n\\1\leq j\leq 2k}}
\frac{|b_{\alpha j}|}{U_j(\zeta_k)}&\longrightarrow0,\qquad
\sup_{1\leq j\leq 2k}\ \sup_{x\in B(\xi_j,R\mu)\setminus\{\zeta_k\}}
\frac{|\psi_k(x)|}{\Gamma(x,\zeta_k)}\longrightarrow0
\qquad\text{for every fixed }R.
\end{aligned}
\end{equation}

Finally return to
\eqref{eq:contradiction-Newtonian-representation}. The central
terms are $o(1)\Gamma(x,\zeta_k)$ by
\eqref{eq:contradiction-central-potential-smallness}. All
projection terms have the same bound by
\eqref{eq:contradiction-all-core-smallness} and
\eqref{eq:contradiction-bubble-products}.
For the ring potentials, use the second line of
\eqref{eq:contradiction-all-core-smallness} on the $R\mu$ balls
and the second line of \eqref{eq:contradiction-summed-tails}
on their complement. The three-kernel estimate gives
\begin{equation*}
\limsup_{k\to\infty}\sup_{x\ne\zeta_k}
\frac{|\psi_k(x)|}{\Gamma(x,\zeta_k)}\leq C_nR^{-2}.
\end{equation*}
Letting $R\to\infty$ contradicts
\eqref{eq:contradiction-normalization}.
This contradiction proves \eqref{eq:projected-Green-uniform-bounds}.

\end{proof}

\section{Residual and correction estimates}
\label{sec:single-weight-estimates}
For this appendix and Appendix~\ref{sec:matrix-estimates}, set
\begin{equation*}
f(t):=\gamma_n|t|^{p-1}t,\qquad f'(t):=p\gamma_n|t|^{p-1}.
\end{equation*}

For the integral and correction estimates below, $n\geq4$ and
$\mu\asymp k^{-2}$. Write $r_j(x):=|x-\xi_j|$. Choose $\eta>0$ sufficiently small that
$4\eta\sqrt\mu\leq\min_{i\ne j}|d_{ij}|$.
For $\delta\in\{0,1\}$, define the positive weight
\begin{equation}
\label{eq:localized-residual-weight}
\mathcal W_{j,\delta}(x):=\left(\frac{\mu}{\mu+r_j(x)^2}\right)^{\frac{n-2}{2}}\left(\frac{\mu}{\mu+r_j(x)}\right)^\delta\left(U(x)^{p-1}+\sum_{i=1}^{2k}U_i(x)^{p-1}\right).
\end{equation}
The first factor localizes the potential sum from
$|u_k|^{p - 1}$ at the separation scale $\sqrt\mu$:
it is comparable to $1$ for $r_j\leq\sqrt\mu$ and to
$\mu^{\frac{n-2}{2}}r_j^{2-n}$ for $r_j\geq\sqrt\mu$.
For $\delta=1$, the second factor is $\mu/(\mu+r_j)$,
giving the additional decay of the translation fields at the bubble scale $\mu$.
In particular,
\begin{equation*}
\mathcal W_{j,1}=\frac{\mu}{\mu+r_j}\mathcal W_{j,0}\leq\mathcal W_{j,0}.
\end{equation*}
For the $Y$ basis, set $\delta_1=0$ and $\delta_\alpha=1$ for $\alpha\in\{0,2,\ldots,n\}$.
The estimates below are obtained from the explicit $Y$ fields.
\begin{lemma}
\label{lem:residual-profiles-general}
Uniformly for every satellite index $j$,
\begin{equation}
\label{eq:residual-general}
|L_kY_{\alpha j}|
\leq C_n\bigl(\mathcal W_{j,\delta_\alpha}
+\mathbf1_{\{\alpha=0\}}\mu\mathcal W_{j,0}\bigr).
\end{equation}
For $r_j(x)\leq4$,
\begin{equation}
\label{eq:Y-field-local-bound}
|Y_{\alpha j}(x)|
\leq\frac{C_n\mu^{\frac{n-2}{2}+\delta_\alpha}}
{(\mu+r_j(x))^{n-2+\delta_\alpha}},
\qquad
|L_kY_{\alpha j}(x)|\leq C_n\mathcal W_{j,\delta_\alpha}(x).
\end{equation}
For $|x|\geq4$, the field satisfies
$|Y_{\alpha j}(x)|\leq C_n\mu^{(n-2)/2+\delta_\alpha}(1+|x|)^{2-n}$.
\end{lemma}

\begin{proof}
In $x=\xi_j+\mu\mathcal R_j y$, direct differentiation of the bubble formula gives
\begin{equation*}
\begin{aligned}
\mu^{\frac{n-2}{2}}Y_{0j}(x)
&=\mu\bigl(\alpha_nU(y)+y\cdot\nabla U(y)\bigr)+\rho\partial_{y_1}U(y),
\\
\mu^{\frac{n-2}{2}}Y_{1j}(x)
&=\rho\bigl(\alpha_nU(y)+y\cdot\nabla U(y)\bigr)-\mu\partial_{y_1}U(y),
\\
\mu^{\frac{n-2}{2}}Y_{\alpha j}(x)
&=\partial_{y_\alpha}U(y),\qquad 2\leq\alpha\leq n.
\end{aligned}
\end{equation*}
Consequently, for all $x$,
\begin{equation*}
|Y_{\alpha j}(x)|
\leq C_n\left(\frac{\mu}{\mu^2+r_j^2}\right)^{\frac{n-2}{2}}
\left[\left(\frac{\mu}{\mu+r_j}\right)^{\delta_\alpha}
+\mathbf1_{\{\alpha=0\}}\mu\right].
\end{equation*}
For $\alpha=0$, the ratio of the second term in brackets to the first is $\mu+r_j$.
It is bounded when $r_j\leq4$, proving the field bound in \eqref{eq:Y-field-local-bound}.
The same explicit formulas give the stated estimate at infinity.

Every $Y_{\alpha j}$ solves the single-bubble Jacobi equation, so
\begin{equation*}
L_kY_{\alpha j}=\bigl(f'(u_k)-f'(U_j)\bigr)Y_{\alpha j}.
\end{equation*}
On $B_{j,k}$, the background estimate and the mean-value theorem give
\begin{equation*}
\bigl|f'(u_k)-f'(U_j)\bigr|(x)
\leq C_n\mu^{\frac{n-6}{2}}U(y)^{p-2}.
\end{equation*}
The explicit rescaled fields therefore yield
\begin{equation*}
|L_kY_{\alpha j}(x)|
\leq C_n\mu^{-2}(1+|y|)^{-4-\delta_\alpha}
\leq\frac{C_n\mu^{2+\delta_\alpha}}{(\mu+r_j)^{4+\delta_\alpha}}
\leq C_n\mathcal W_{j,\delta_\alpha}(x).
\end{equation*}
Here the extra term for $\alpha=0$ is absorbed because
$\mu(1+|y|)\leq C_n$ throughout the rescaled core.
On $B_{j,k}^c$, use
\begin{equation*}
\frac{\mu+r_j^2}{\mu^2+r_j^2}\leq1+\eta^{-2},
\qquad
|f'(u_k)-f'(U_j)|
\leq C_n\left(U^{p-1}+\sum_iU_i^{p-1}\right).
\end{equation*}
Multiplication by the direct field bound proves \eqref{eq:residual-general}.
Finally, $\mu\mathcal W_{j,0}=(\mu+r_j)\mathcal W_{j,1}$ gives the local residual bound
in \eqref{eq:Y-field-local-bound}.

\end{proof}

Write
\begin{equation*}
\begin{aligned}
P_n(x,y)&:=\frac{|x-y|^{2-n}}{(n-2)|\mathbb S^{n-1}|},
\\
\mathcal P_ng(x)&:=\int_{\mathbb R^n}P_n(x,y)g(y)\,dy,\qquad \mathcal E_n(f,g):=\int_{\mathbb R^n}f\mathcal P_ng.
\end{aligned}
\end{equation*}
For $0<t\leq10$, retain the elementary function
\begin{equation*}
\Phi_b(t):=\begin{cases}
1+t^{-b},&b>0,
\\
1+|\log t|,&b=0,
\\
1,&b<0,
\end{cases}
\qquad \varepsilon_k:=\mu^{\min\{(n-3)/2,2\}}(\log k)^4\longrightarrow0.
\end{equation*}

\begin{lemma}
\label{lem:scalar-profile-pairings}
For $\delta,\delta'\in\{0,1\}$,
\begin{equation}
\label{eq:single-weight-pairings}
\sum_{j=1}^{2k}|d_{1j}|^{\delta+\delta'}\mathcal E_n(\mathcal W_{1,\delta},\mathcal W_{j,\delta'})\leq C_n\mu^{\frac{n-2}{2}+\delta+\delta'}\varepsilon_k.
\end{equation}
\end{lemma}
\begin{proof}
Let $\Omega:=\mathbb R^n\setminus\bigcup_{i=1}^{2k}B_{i,k}$.
The weight has the following direct bounds:
\begin{equation}
\label{eq:single-weight-core-comparison}
\mathcal W_{j,\delta}(x)\leq C_n\begin{cases}
\displaystyle\frac{\mu^{2+\delta}}{(\mu+r_j)^{4+\delta}},&x\in B_{j,k},
\\
\displaystyle\frac{\mu^{\frac{n+2}{2}+\delta}|d_{ij}|^{2-n-\delta}}{(\mu+r_i)^4},&x\in B_{i,k},\ i\ne j,
\end{cases}
\end{equation}
and
\begin{equation}
\label{eq:single-weight-exterior-comparison}
\mathcal W_{j,\delta}\mathbf1_\Omega\leq C_n\mu^{\frac{n-2}{2}+\delta}\left[(\mu+r_j)^{2-n-\delta}\mathbf1_{\{\eta\sqrt\mu\leq r_j\leq 2\}}+(1+|x|)^{-n-2}\right].
\end{equation}
Indeed, on $B_{i,k}$ the sum $U(x)^{p-1}+\sum_{i=1}^{2k}U_i(x)^{p-1}$ in
\eqref{eq:localized-residual-weight} is bounded by $C_nU_i^{p-1}$;
on $\Omega$ it is bounded by $C_n(1+|x|)^{-4}$.

\emph{The core integrals.}
For the calculations in the cores, set
\begin{equation*}
\begin{aligned}
M_\delta&:=\int_{B_{i,k}}\frac{\mu^{2+\delta}}{(\mu+r_i(x))^{4+\delta}}\,dx,
\\
Q^{\delta\delta'}_{ij}&:=\int_{B_{i,k}}\int_{B_{j,k}}P_n(x,y)\frac{\mu^{2+\delta}}{(\mu+r_i(x))^{4+\delta}}\frac{\mu^{2+\delta'}}{(\mu+r_j(y))^{4+\delta'}}\,dy\,dx.
\end{aligned}
\end{equation*}
Radial integration gives
\begin{equation}
\label{eq:profile-masses-general}
M_\delta=C_n\mu^{n-2}\int_0^{R_k}\frac{t^{n-1}}{(1+t)^{4+\delta}}\,dt\leq C_n\mu^{\min\{n-2,(n+\delta)/2\}}\log k.
\end{equation}
For a radial source $g$ with the sufficient decay,
integration of $-(r^{n-1}(\mathcal P_ng)')'=r^{n-1}g$ gives
\begin{equation}
\label{eq:radial-profile-potential}
(\mathcal P_ng)(r)=\frac1{n-2}\left(r^{2-n}\int_0^r t^{n-1}g(t)\,dt+\int_r^\infty tg(t)\,dt\right).
\end{equation}
Applying \eqref{eq:radial-profile-potential} and integrating the first
profile radially gives, in the original coordinates,
\begin{equation*}
\begin{aligned}
Q_{ii}^{\delta\delta'}&=\frac{|\mathbb S^{n-1}|}{n-2}\int_0^{\eta\sqrt\mu}\frac{\mu^{2+\delta}r}{(\mu+r)^{4+\delta}}\left(\int_0^r\frac{\mu^{2+\delta'}t^{n-1}}{(\mu+t)^{4+\delta'}}\,dt\right)\,dr
\\
&\quad+\frac{|\mathbb S^{n-1}|}{n-2}\int_0^{\eta\sqrt\mu}\frac{\mu^{2+\delta}r^{n-1}}{(\mu+r)^{4+\delta}}\left(\int_r^{\eta\sqrt\mu}\frac{\mu^{2+\delta'}t}{(\mu+t)^{4+\delta'}}\,dt\right)\,dr.
\end{aligned}
\end{equation*}
The factor $\mu^{n-2}$ appears after the substitutions $r=\mu s$
and $t=\mu u$; interchanging the order in the second term then gives
\begin{equation*}
\begin{aligned}
Q_{ii}^{\delta \delta'}
=&\ \frac{|\mathbb S^{n-1}|}{n-2}\mu^{n-2}
\int_0^{R_k}\frac{r}{(1+r)^{4+\delta}}
\left(\int_0^r\frac{t^{n-1}}{(1+t)^{4+\delta'}}\,dt\right)\,dr
\\
&+\frac{|\mathbb S^{n-1}|}{n-2}\mu^{n-2}
\int_0^{R_k}\frac{r}{(1+r)^{4+\delta'}}
\left(\int_0^r\frac{t^{n-1}}{(1+t)^{4+\delta}}\,dt\right)\,dr.
\end{aligned}
\end{equation*}
The radial integrals over $0\leq r\leq1$ are uniformly bounded.
For $r\geq1$, the inner integral has the elementary bound
\begin{equation*}
\int_0^r\frac{t^{n-1}}{(1+t)^{4+\delta'}}\,dt
\leq C_n\begin{cases}
r^{n-4-\delta'},&n>4+\delta',
\\
\log(2+r),&n=4+\delta',
\\
1,&n<4+\delta'.
\end{cases}
\end{equation*}
Since $r/(1+r)^{4+\delta}\leq r^{-3-\delta}$ for $r\geq1$,
the corresponding outer integrands are bounded by
\begin{equation*}
C_n\begin{cases}
r^{n-7-\delta-\delta'},&n>4+\delta',
\\
r^{-3-\delta}\log(2+r),&n=4+\delta',
\\
r^{-3-\delta},&n<4+\delta'.
\end{cases}
\end{equation*}
The last two bounds are integrable on $[1,\infty)$ because
$\delta\geq0$. The first integrates to the power integral below.
The second radial term has the same estimate after interchanging
$\delta$ and $\delta'$.
Thus the contributions from $0\leq r\leq1$ and the two integrable
cases are absorbed by the constant $1$, giving
\begin{equation}
\label{eq:profile-coincident-integrals}
Q^{\delta\delta'}_{ii}\leq C_n\mu^{n-2}\left(1+\int_1^{R_k}r^{n-7-\delta-\delta'}\,dr\right)\leq C_n\mu^{\min\{n-2,(n+2+\delta+\delta')/2\}}\log k.
\end{equation}
For $i\ne j$, the choice of $\eta$ ensures
$4\eta\sqrt\mu\leq|d_{ij}|$. Thus, for $x\in B_{i,k}$ and
$y\in B_{j,k}$,
\begin{equation*}
\begin{aligned}
|x-y|&\geq|d_{ij}|-|x-\xi_i|-|y-\xi_j| \geq|d_{ij}|-2\eta\sqrt\mu\geq\tfrac12|d_{ij}|,
\end{aligned}
\end{equation*}
Then
\begin{equation}
\label{eq:spg-ij}
\begin{aligned}
Q^{\delta\delta'}_{ij}&\leq C_n|d_{ij}|^{2-n}\left(\int_{B_{i,k}}\frac{\mu^{2+\delta}}{(\mu+r_i(x))^{4+\delta}}\,dx\right)\left(\int_{B_{j,k}}\frac{\mu^{2+\delta'}}{(\mu+r_j(y))^{4+\delta'}}\,dy\right)
\\
&=C_n|d_{ij}|^{2-n}M_\delta M_{\delta'}.
\end{aligned}
\end{equation}

For a matrix $c$ indexed by the $2k$ satellite centers, use
\begin{equation*}
\|c\|_0:=\sup_i\sum_j|c_{ij}|,\qquad
\|c\|_m:=\sup_i\sum_{j\ne i}|d_{ij}|^m|c_{ij}|\quad(m=1,2).
\end{equation*}
The required power sums are \eqref{eq:packing}. To sum the second line of
\eqref{eq:single-weight-core-comparison}, put
\begin{equation*}
\mathfrak c^\delta_{ij}:=\begin{cases}
\mu^{\frac{n+2}{2}+\delta}|d_{ij}|^{2-n-\delta},&i\ne j,
\\
0,&i=j.
\end{cases}
\end{equation*}
For ordinary matrix multiplication, the triangle inequality yields
\begin{equation*}
\|ce\|_0\leq\|c\|_0\|e\|_0,\qquad
\|ce\|_m\leq 2^{m-1}\bigl(\|c\|_m\|e\|_0+\|c\|_0\|e\|_m\bigr)\quad(m=1,2).
\end{equation*}
Indeed, estimate each row of $(ce)_{ij}=\sum_\ell c_{i\ell}e_{\ell j}$ using
$|d_{ij}|^m\leq2^{m-1}(|d_{i\ell}|^m+|d_{\ell j}|^m)$ and take the supremum. Rotation and exchange make the
row estimates for the profile matrices independent of the chosen initial center.
By \eqref{eq:single-weight-core-comparison}, for every $i,j$,
\begin{equation*}
\begin{aligned}
&\mathcal E_n(\mathcal W_{i,\delta}\mathbf1_{\Omega^c},\mathcal W_{j,\delta'}\mathbf1_{\Omega^c})
\leq C_n\Bigl[Q^{\delta\delta'}+\mu^{-2}Q^{\delta0}\mathfrak c^{\delta'}+\mu^{-2}\mathfrak c^\delta Q^{0\delta'}+\mu^{-4}\mathfrak c^\delta Q^{00}\mathfrak c^{\delta'}\Bigr]_{ij}.
\end{aligned}
\end{equation*}
To bound the right-hand side, we use the following row estimates.
Since $Q^{\delta\delta'}_{ij}\geq0$, the diagonal term occurs only
when $m=0$; for $m=1,2$ its distance factor vanishes.
The bounds \eqref{eq:profile-masses-general},
\eqref{eq:profile-coincident-integrals}, and
\eqref{eq:packing} give, for $m\in\{0,1,2\}$
except $(\delta,\delta',m)=(1,1,0)$,
\begin{equation}
\label{eq:profile-matrix-moments}
\begin{aligned}
\|Q^{\delta\delta'}\|_m&\leq\mathbf1_{\{m=0\}}Q^{\delta\delta'}_{11}+C_nM_\delta M_{\delta'}\sum_{j\ne1}|d_{1j}|^{m+2-n}
\\
&\leq C_n\mu^{\frac{n-2+m+\delta+\delta'}{2}}\frac{\varepsilon_k}{\log k}.
\end{aligned}
\end{equation}
To prove the last inequality, we first notify that, for the off-diagonal sum, \eqref{eq:packing} and
$\mu\asymp k^{-2}$ give
\begin{equation*}
\sum_{j\ne1}|d_{1j}|^{m+2-n}
\leq C_n\mu^{-\frac12\max\{1,n-2-m\}}\log k.
\end{equation*}
Recall that $\varepsilon_k/\log k
=\mu^{\min\{(n-3)/2,2\}}(\log k)^3$.
\emph{Case $n\geq5$.}
Equation \eqref{eq:profile-masses-general} gives
$M_\delta\leq C_n\mu^{(n+\delta)/2}\log k$, while
$\max\{1,n-2-m\}=n-2-m$. Hence the off-diagonal part is at most
$C_n\mu^{(n+2+m+\delta+\delta')/2}(\log k)^3$, which satisfies
the second line of \eqref{eq:profile-matrix-moments} because
$\min\{(n-3)/2,2\}\leq2$.
For the diagonal part, only $m=0$ matters. When
$\delta+\delta'\leq1$, the two exponents in
\eqref{eq:profile-coincident-integrals} satisfy
\begin{equation*}
n-2\geq\frac{n-2+\delta+\delta'}{2}+\frac{n-3}{2},\qquad
\frac{n+2+\delta+\delta'}{2}
=\frac{n-2+\delta+\delta'}{2}+2.
\end{equation*}
Thus $Q^{\delta\delta'}_{11}$ also satisfies the second line of
\eqref{eq:profile-matrix-moments}.

\emph{Case $n=4$.}
Both masses $M_\delta$ and $M_{\delta'}$ are at most $C_n\mu^2\log k$.
The off-diagonal part is then at most
$C_n\mu^3(\log k)^3$ for $m=0$ and
$C_n\mu^{7/2}(\log k)^3$ for $m=1,2$; these also satisfy the
stated bound since its required exponent is at most
$(5+m)/2$ for every $\delta,\delta'\in\{0,1\}$.
For $m=0$ and $\delta+\delta'\leq1$,
\eqref{eq:profile-coincident-integrals} gives
$Q^{\delta\delta'}_{11}\leq C_n\mu^2\log k$. This satisfies the
stated bound because $(3+\delta+\delta')/2\leq2$.
Thus the only excluded case is $(\delta,\delta',m)=(1,1,0)$.

The polygon estimate \eqref{eq:packing} also gives
\begin{equation*}
\|\mu^{-2}\mathfrak c^\delta\|_0\leq C_n\mu^{\delta/2},\qquad
\|\mu^{-2}\mathfrak c^\delta\|_m\leq C_n\mu^{(\delta+m)/2}\log k\quad(1\leq m\leq1+\delta).
\end{equation*}
Applying these estimates and the row-product inequality yields
\begin{equation*}
\begin{aligned}
\|\mu^{-2}Q^{\delta0}\mathfrak c^{\delta'}\|_{\delta+\delta'}&\leq C_n\bigl(\|Q^{\delta0}\|_{\delta+\delta'}\|\mu^{-2}\mathfrak c^{\delta'}\|_0+\|Q^{\delta0}\|_0\|\mu^{-2}\mathfrak c^{\delta'}\|_{\delta+\delta'}\bigr)
\\
&\leq C_n\mu^{\frac{n-2}{2}+\delta+\delta'}\varepsilon_k,
\\
\|\mu^{-4}\mathfrak c^\delta Q^{00}\mathfrak c^{\delta'}\|_{\delta+\delta'}&\leq C_n\mu^{-4}\Bigl(\|\mathfrak c^\delta\|_{\delta+\delta'}\|Q^{00}\|_0\|\mathfrak c^{\delta'}\|_0+\|\mathfrak c^\delta\|_0\|Q^{00}\|_{\delta+\delta'}\|\mathfrak c^{\delta'}\|_0
\\
&\hspace{28mm}+\|\mathfrak c^\delta\|_0\|Q^{00}\|_0\|\mathfrak c^{\delta'}\|_{\delta+\delta'}\Bigr)
\\
&\leq C_n\mu^{\frac{n-2}{2}+\delta+\delta'}\varepsilon_k.
\end{aligned}
\end{equation*}
The remaining product has the same bound with $\delta$ and $\delta'$
interchanged. Here the row weight is $m=\delta+\delta'$. In particular,
when $\delta=\delta'=1$, we use $\|Q^{11}\|_2$, whose diagonal term
vanishes because $|d_{11}|^2=0$. The product bounds use only zero-moment
norms of $Q^{\delta0}$, $Q^{0\delta'}$, and $Q^{00}$, so they do not require
the excluded estimate for $\|Q^{11}\|_0$. Hence
\begin{equation*}
\sum_j|d_{1j}|^{\delta+\delta'}\mathcal E_n(\mathcal W_{1,\delta}\mathbf1_{\Omega^c},\mathcal W_{j,\delta'}\mathbf1_{\Omega^c})\leq C_n\mu^{\frac{n-2}{2}+\delta+\delta'}\varepsilon_k.
\end{equation*}

\emph{The exterior integrals.}
From \eqref{eq:single-weight-exterior-comparison} and
\eqref{eq:radial-profile-potential}, for $r_j\leq4$,
\begin{equation}
\label{eq:background-profile-potentials}
\begin{aligned}
\mathcal P_n(\mathcal W_{j,\delta'}\mathbf1_\Omega)&\leq C_n\mu^{\frac{n-2}{2}+\delta'}\left(1+\int_{\eta\sqrt\mu}^2\frac{t^{1-\delta'}}{\max\{r_j,t\}^{n-2}}\,dt\right)
\\
&\leq C_n\mu^{\frac{n-2}{2}+\delta'}\left(1+\int_0^2\frac{t^{1-\delta'}}{(\eta\sqrt\mu+r_j+t)^{n-2}}\,dt\right).
\\
&\leq C_n\mu^{\frac{n-2}{2}+\delta'}\Phi_{n-4+\delta'}(\sqrt\mu+r_j).
\end{aligned}
\end{equation}
where the second step follows from $\max\{r_j,t\}\geq\tfrac13(\eta\sqrt\mu+r_j+t)$ for
$t\geq\eta\sqrt\mu$.
In the last step, we substitute $t=(\eta\sqrt\mu+r_j)u$.

For $m\in\{0,1,2\}$ with $m\leq1+\delta'$, radial integration and \eqref{eq:packing} give
\begin{equation*}
\begin{aligned}
&\sum_j|d_{1j}|^m\int_{B_{1,k}}\frac{\mu^{2+\delta}}{(\mu+r_1)^{4+\delta}}\mathcal P_n(\mathcal W_{j,\delta'}\mathbf1_\Omega)\,dx
\\
&\quad\leq C_n\mu^{\frac{n-2}{2}+\delta'}M_\delta\left[\mathbf1_{\{m=0\}}\Phi_{n-4+\delta'}(\sqrt\mu)+\sum_{j\ne1}|d_{1j}|^m\Phi_{n-4+\delta'}(\sqrt\mu+|d_{1j}|)\right]
\\
&\quad\leq C_n\mu^{\frac{n-2}{2}+\delta'+\min\{n-2,(n+\delta)/2\}-\frac12\max\{n-4+\delta'-m,1\}}(\log k)^2
\\
&\quad\leq C_n\mu^{\frac{n-2+m+\delta+\delta'}{2}}\frac{\varepsilon_k}{\log k}.
\end{aligned}
\end{equation*}
Expanding the core factor by \eqref{eq:single-weight-core-comparison}
and using the same row-product estimate give
\begin{equation*}
\begin{aligned}
&\sum_j|d_{1j}|^{\delta+\delta'}\mathcal E_n(\mathcal W_{1,\delta}\mathbf1_{\Omega^c},\mathcal W_{j,\delta'}\mathbf1_\Omega)
\\
&\quad\leq\frac{C_n\varepsilon_k}{\log k}\left[\mu^{\frac{n-2}{2}+\delta+\delta'}+\|\mu^{-2}\mathfrak c^\delta\|_{\delta+\delta'}\mu^{\frac{n-2+\delta'}{2}}+\|\mu^{-2}\mathfrak c^\delta\|_0\mu^{\frac{n-2+\delta}{2}+\delta'}\right]
\\
&\quad\leq C_n\mu^{\frac{n-2}{2}+\delta+\delta'}\varepsilon_k.
\end{aligned}
\end{equation*}
Symmetry gives the reversed core--exterior pairing.

For the exterior--exterior pairing, the ball-mass estimate
\begin{equation*}
\int_{\{r_j\leq t\}}(\sqrt\mu+r_i)^{2-n-\delta}\mathbf1_{\{r_i\leq2\}}\,dx\leq\frac{C_nt^n}{(\sqrt\mu+|d_{ij}|+t)^{n-2+\delta}}
\end{equation*}
follows by separating $|d_{ij}|\geq2t$ and $|d_{ij}|<2t$.
In the second case, use $B(\xi_j,t)\subset B(\xi_i,3t)$ and
integrate radially. On $\{r_i\leq2\}$, we have
$r_j\leq r_i+|d_{ij}|\leq4$.
The definition of $\Phi$ also gives, on $r_j\leq4$,
\begin{equation*}
\Phi_{n-4+\delta'}(\sqrt\mu+r_j)\leq C_n\left(1+\int_{\eta\sqrt\mu}^2t^{3-n-\delta'}\mathbf1_{\{r_j\leq t\}}\,dt\right).
\end{equation*}
Thus Tonelli's theorem yields
\begin{equation}
\label{eq:background-exterior-integrals}
\begin{aligned}
\mathcal E_n(\mathcal W_{i,\delta}\mathbf1_\Omega,\mathcal W_{j,\delta'}\mathbf1_\Omega)
&\leq C_n\mu^{n-2+\delta+\delta'}\left[1+\int_0^2\frac{t^{3-\delta'}}{(\sqrt\mu+|d_{ij}|+t)^{n-2+\delta}}\,dt\right]
\\
&\leq C_n\mu^{n-2+\delta+\delta'}\Phi_{n-6+\delta+\delta'}(\sqrt\mu+|d_{ij}|).
\end{aligned}
\end{equation}
The terms containing $(1+|x|)^{-n-2}$ are bounded by the constant
term in the brackets. For the last inequality, we use, $0<s\leq 3$,
\begin{equation*}
\begin{aligned}
\int_0^2\frac{t^{3-\delta'}}{(s+t)^{n-2+\delta}}\,dt&=s^{6-n-\delta-\delta'}\int_0^{2/s}\frac{u^{3-\delta'}}{(1+u)^{n-2+\delta}}\,du
\leq C_n\Phi_{n-6+\delta+\delta'}(s).
\end{aligned}
\end{equation*}
Equation~\eqref{eq:packing} now gives
\begin{equation*}
\begin{aligned}
\sum_j|d_{1j}|^{\delta+\delta'}\mathcal E_n(\mathcal W_{1,\delta}\mathbf1_\Omega,\mathcal W_{j,\delta'}\mathbf1_\Omega)&\leq C_n\mu^{n-2+\delta+\delta'-\frac12\max\{n-6,1\}}\log k
\\
&\leq C_n\mu^{\frac{n-2}{2}+\delta+\delta'}\varepsilon_k,
\end{aligned}
\end{equation*}
where $n-2-\tfrac12\max\{n-6,1\}=\tfrac{n-2}{2}+\min\{(n-3)/2,2\}$.

Adding the core--core, core--exterior, and exterior--exterior
contributions proves \eqref{eq:single-weight-pairings}.

\end{proof}

Recall that $t_{ij}^{\alpha\beta}=\mathcal B(\Psi(\mathbf e_{\beta j}),Y_{\alpha i})$.
For arbitrary ring vectors $q,r$, let $\langle\mathbf Tq,r\rangle:=\mathcal B(\Psi(q),\mathcal Y(r))$. The
identity
$\mathcal M(\Psi(r))=0$ in the projected equation gives
$\langle\mathbf Sq,r\rangle=\mathcal B(\mathcal Y(q),\mathcal Y(r))+\langle\mathbf Tq,r\rangle$.
For $q,r\in\ker P_{\mathrm c}$, the definition of $\mathbf T$,
$\Psi(q)=\mathscr R(-L_k\mathcal Y(q))$,
\eqref{eq:original-domination}, and self-adjointness give
\begin{equation}
\label{eq:correction-Riesz-general}
\begin{aligned}
|\langle\mathbf Tq,r\rangle|
&=\bigl|\mathcal B(\mathscr R(-L_k\mathcal Y(q)),\mathcal Y(r))\bigr|=\left|\int_{\mathbb R^n}\mathscr R(-L_k\mathcal Y(q))\,\overline{L_k\mathcal Y(r)}\right|
\\
&\leq C_n\mathcal E_n(|L_k\mathcal Y(q)|,|L_k\mathcal Y(r)|).
\end{aligned}
\end{equation}

\begin{proposition}
\label{prop:correction-general}
With the rates defined in Section~\ref{sec:transverse}, the following estimates hold.
For all $0\leq\alpha,\beta\leq n$ and every satellite $i$,
\begin{equation}
\label{eq:correction-weighted-general}
\sum_{\substack{1\leq j\leq2k\\j\ne i}}
|d_{ij}|^{\delta_\alpha+\delta_\beta}|t_{ij}^{\alpha\beta}|
\leq C_n\varepsilon_k\mu^{\delta_\alpha+\delta_\beta}\Lambda.
\end{equation}
The diagonal correction also satisfies $|t_{ii}^{11}|\leq C_n\varepsilon_k\Lambda$.

For every satellite $i=(\mathsf i,\sigma)$, the opposite-ring correction row also satisfies
\begin{equation}\label{eq:correction-cross-unweighted}
\sum_{\substack{j=(\mathsf j,-\sigma)\\1\leq\mathsf j\leq k}}
\left(|t_{ij}^{00}|+\sum_{\alpha,\beta=2}^n|t_{ij}^{\alpha\beta}|\right)
\leq C_n\mu^2\Lambda
\begin{cases}
(\sqrt\mu\,h+h^4)(\log k)^3,&n\geq5,
\\
h,&n=4,
\end{cases}
\end{equation}
uniformly in $i$. For $n\geq5$, this bound is $o(h^2\mu^2\Lambda)$.
The mixed correction rows also satisfy
\begin{equation}\label{eq:correction-mixed-bounds}
\begin{aligned}
\sum_{j=1}^{2k}|t_{ij}^{13}|&\leq C_n\mu\Lambda,
\\
\sum_{\substack{j=(\mathsf j,\sigma)\\j\ne i}}|d_{ij}|\,|t_{ij}^{23}|
&=o(\mu^2\Lambda),\qquad i=(\mathsf i,\sigma).
\end{aligned}
\end{equation}
\end{proposition}

\begin{proof}
Taking $q=\mathbf e_{\alpha1}$ and $r=\mathbf e_{\beta j}$ in
\eqref{eq:correction-Riesz-general} gives
\begin{equation*}
|t_{1j}^{\alpha\beta}|\leq C_n\mathcal E_n(|L_kY_{\alpha1}|,|L_kY_{\beta j}|).
\end{equation*}
The direct $Y$-basis residual estimate \eqref{eq:residual-general} gives
\begin{equation*}
\begin{aligned}
|L_kY_{1j}|&\leq C_n\mathcal W_{j,0},
\\
|L_kY_{\alpha j}|&\leq C_n(\mathcal W_{j,1}+\mu\mathcal W_{j,0}),
\qquad \alpha\in\{0,2,\ldots,n\}.
\end{aligned}
\end{equation*}
We apply these residual bounds to the three types of entries.

\medskip
\noindent
\emph{Case 1: both indices equal $1$.}
Positivity of the Newtonian kernel and
\eqref{eq:single-weight-pairings} with $\delta=\delta'=0$ give
\begin{equation*}
\sum_{j=1}^{2k}|t_{1j}^{11}|\leq C_n\sum_{j=1}^{2k}\mathcal E_n(\mathcal W_{1,0},\mathcal W_{j,0})\leq C_n\mu^{\frac{n-2}{2}}\varepsilon_k.
\end{equation*}

\medskip
\noindent
\emph{Case 2: one index is $1$ and the other belongs to $\{0,2,\ldots,n\}$.}
The same positivity gives
\begin{equation*}
\begin{aligned}
|t_{1j}^{1\alpha}|+|t_{1j}^{\alpha1}|
&\leq C_n\bigl[\mathcal E_n(\mathcal W_{1,0},\mathcal W_{j,1})
+\mathcal E_n(\mathcal W_{1,1},\mathcal W_{j,0})
+\mu\mathcal E_n(\mathcal W_{1,0},\mathcal W_{j,0})\bigr].
\end{aligned}
\end{equation*}
Multiply by $|d_{1j}|$ and sum over $j\geq2$.
For the first two terms, use \eqref{eq:single-weight-pairings}
with $(\delta,\delta')=(0,1),(1,0)$.
For the last term, use $|d_{1j}|\leq2\rho\leq2$ and the same
estimate with $\delta=\delta'=0$. This yields
\begin{equation*}
\sum_{j=2}^{2k}|d_{1j}|\bigl(|t_{1j}^{1\alpha}|+|t_{1j}^{\alpha1}|\bigr)\leq C_n\bigl(\mu^{\frac n2}+\mu\mu^{\frac{n-2}{2}}\bigr)\varepsilon_k\leq C_n\mu^{\frac n2}\varepsilon_k.
\end{equation*}

\medskip
\noindent
\emph{Case 3: both indices belong to $\{0,2,\ldots,n\}$.}
Expanding the two residual bounds gives
\begin{equation*}
\begin{aligned}
|t_{1j}^{\alpha\beta}|
&\leq C_n\bigl[\mathcal E_n(\mathcal W_{1,1},\mathcal W_{j,1})
+\mu\mathcal E_n(\mathcal W_{1,0},\mathcal W_{j,1})
+\mu\mathcal E_n(\mathcal W_{1,1},\mathcal W_{j,0})
+\mu^2\mathcal E_n(\mathcal W_{1,0},\mathcal W_{j,0})\bigr].
\end{aligned}
\end{equation*}
Multiply by $|d_{1j}|^2$ and sum over $j\geq2$.
For the first term, apply \eqref{eq:single-weight-pairings}
with $\delta=\delta'=1$.
For the mixed terms, use $|d_{1j}|^2\leq2|d_{1j}|$ and
$(\delta,\delta')=(0,1),(1,0)$.
For the last term, use $|d_{1j}|^2\leq4$ and
$\delta=\delta'=0$. Hence
\begin{equation*}
\begin{aligned}
\sum_{j=2}^{2k}|d_{1j}|^2|t_{1j}^{\alpha\beta}|
&\leq C_n\bigl(\mu^{\frac{n+2}{2}}+\mu\mu^{\frac n2}
+\mu^2\mu^{\frac{n-2}{2}}\bigr)\varepsilon_k\leq C_n\mu^{\frac{n+2}{2}}\varepsilon_k.
\end{aligned}
\end{equation*}
Since $\Lambda\asymp_n\mu^{(n-2)/2}$, these three cases give
\eqref{eq:correction-weighted-general} at $i=1$ and the stated diagonal bound.
Rotational and exchange symmetry give the estimates uniformly for every satellite $i$.

\medskip
\noindent
\emph{Unweighted cross-ring estimate.}
Fix an output site $i=(\mathsf i,\sigma)$ and sum over the opposite ring.
By rotational and exchange symmetry all bounds below are uniform in $i$.
Apply \eqref{eq:correction-Riesz-general} to the two localized residual weights. The separated
core--core
term with both sources in their own cores is bounded by $C M_1^2 k h^{3-n}$. Here and in the following
estimates the factor $\mu\mathcal W_{i,0}$ in the Kelvin-odd field is absorbed by $\mathcal W_{i,1}$ on
$|x-\xi_i|\leq 4$, with the same exterior bound at infinity. For the foreign-core pieces, put
$D_{ij}=|\xi_i-\xi_j|$ and let $F_{ij}=\mu^{(n-2)/2+1}D_{ij}^{1-n}$ for $i\ne j$, with zero diagonal. The
foreign part of $\mathcal W_{i,1}$ in core $j$ is bounded by $C F_{ij}$ times the own-core weight of type
$0$ at $j$. The same-ring row sum of $F$ is $O(\mu^{1/2})$. Its opposite-ring row sum is
$O(\mu^{n/2} k h^{2-n})$. These opposite-ring row sums follow from
\eqref{eq:cross-principal-weighted-sums} with $q=0$.
In every core--core product the path from $i$ to the opposite ring contains a
cross-ring factor. The core-pair matrices $Q^{\delta\delta'}$ for core types $\delta,\delta'\in\{0,1\}$ have
opposite-ring row
bound $C M_\delta M_{\delta'} k h^{3-n}$. Their unrestricted row bound is at most
\begin{equation*}
C\left(\mu^{\min\{n-2,(n+2+\delta+\delta')/2\}}\log k+M_\delta M_{\delta'} k^{n-2}\right).
\end{equation*}
Normalize the row bounds by $\mu^nkh^{1-n}\asymp\mu^2\Lambda$.
For $n\geq5$, \eqref{eq:profile-masses-general} gives
$M_0\leq C_n\mu^{n/2}\log k$ and $M_1\leq C_n\mu^{(n+1)/2}\log k$.
The unrestricted bounds above imply
\begin{equation*}
\|Q^{01}\|_0\leq C_n\mu^{(n+1)/2}(\log k)^2,\qquad
\|Q^{00}\|_0\leq C_n\mu^{n/2}(\log k)^2.
\end{equation*}
Applying the row-product inequality to $Q^{11}$, $FQ^{01}$, $Q^{10}F$, and $FQ^{00}F$
therefore bounds the normalized core--core contribution by
\begin{equation*}
C_n(\mu h^2+\sqrt\mu\,h)(\log k)^2.
\end{equation*}

For $n=4$, direct integration in \eqref{eq:profile-masses-general} gives
$M_0\leq C\mu^2\log k$ and $M_1\leq C\mu^2$.
The integrals in \eqref{eq:profile-coincident-integrals} converge for the types $00$ and $01$.
Together with \eqref{eq:spg-ij}, this yields
\begin{equation*}
\|Q^{00}\|_0+\|Q^{01}\|_0\leq C\mu^2.
\end{equation*}
In particular, a crossing factor $F$ followed by $Q^{01}$ contributes at most
$C\mu^2kh^{-2}\mu^2$, whose normalized size is $O(h)$.
The same row-product bounds give the total normalized core--core estimate
\begin{equation*}
C\bigl(h+h^2(\log k)^2+\sqrt\mu\,h\bigr)\leq Ch.
\end{equation*}

For a core of type $\delta$ paired with the type $1$ exterior weight, its opposite-ring row is bounded by
$C\mu^{n/2} M_\delta k(1+h^{4-n})(1+|\log h|)^2$, by radial integration of the exterior weight and the
opposite-ring counting bound. Its unrestricted row is bounded by
$C\mu^{n/2} M_\delta k^{\max\{1,n-3\}}\log^2 k$. The foreign-core factor $F$ satisfies the same bounds as
above, with an opposite-ring factor required in each product. For two exterior weights the convolution
bound \eqref{eq:background-exterior-integrals} gives
$C\mu^n k(1+h^{5-n})(1+|\log h|)^2$.
For $n\geq5$, the normalized core--exterior and exterior--exterior contributions are bounded,
respectively, by
\begin{equation*}
C_n(\sqrt\mu\,h^3+\mu^{3/2}h)(\log k)^3,\qquad
C_n(h^{n-1}+h^4)(1+|\log h|)^2.
\end{equation*}
Combining these with the core--core bound gives
$C_n(\sqrt\mu\,h+h^4)(\log k)^3$.
Since $\sqrt\mu/h\asymp k^{-2/(n-1)}$ and $h\to0$, this is $o(h^2)$.
For $n=4$, the normalized exterior contributions are bounded by
\begin{equation*}
C(h^3+\mu^{3/2}h)(\log k)^3+Ch^3(1+h)(1+|\log h|)^2=o(h).
\end{equation*}
The core--core bound therefore gives $O(h)$ in dimension four.
There are finitely many pairs of field types, so summing their bounds proves
\eqref{eq:correction-cross-unweighted} uniformly in $i$.

\medskip
\noindent
\emph{Mixed rows.}
We prove \eqref{eq:correction-mixed-bounds}, again taking the output site to be $(1,+)$.
For the correction, use the core--core pair matrices $Q^{\delta\delta'}$ of
Appendix~\ref{sec:single-weight-estimates}. With one distance weight, the disjoint own-core contribution
is bounded by $CM_1^2\sum_{\mathsf{l}\ne1}|d|^{3-n}$. A foreign factor $F=\mu^{-2}\mathfrak c^1$ has row bounds
$\|F\|_0=O(\sqrt\mu)$ and $\|F\|_1=O(\mu)$. In the latter estimate the distance sum is
$\sum_{j\ne i}|d_{ij}|^{2-n}=O(k^{n-2})$ for $n\geq4$. Using the row-product inequality in
Appendix~\ref{sec:single-weight-estimates}, the terms with one and two foreign factors are bounded by
\begin{equation*}
C\bigl(\sqrt\mu\|Q^{01}\|_1+\mu\|Q^{01}\|_0\bigr),
\qquad
C\bigl(\mu\|Q^{00}\|_1+\mu^{3/2}\|Q^{00}\|_0\bigr),
\end{equation*}
respectively. The coincident and disjoint bounds \eqref{eq:profile-coincident-integrals} and
\eqref{eq:spg-ij} give $O(\mu^{(n+3)/2}(\log k)^3)$ for the core--core terms when $n\geq5$.
In dimension four the same bounds give $O(\mu^{7/2}(\log k)^3)$ except for the contribution with one
foreign factor and a coincident integral of types $0,1$. For that term use
\eqref{eq:four-core-normalization} before estimating the coincident integral. The
source with weight $\delta=1$ in its own core is $L_kY_{\alpha i}$, $\alpha=2$ or $3$. By
\eqref{eq:four-core-normalization}, its rescaled absolute value multiplied by $\mu^2$ tends to zero on
fixed balls. It is bounded on the whole rescaled core by $C(1+|y|)^{-5}$ by the proof of
\eqref{eq:residual-general}. The profile with weight $\delta=0$ in that coincident integral is bounded after rescaling
by $C(1+|y|)^{-4}$. Their Newtonian pairing at unit scale is finite, as seen from
\eqref{eq:radial-profile-potential}. Dominated convergence improves this term from $O(\mu^2)$ to
$o(\mu^2)$. Multiplying by the first weighted row bound $O(\mu)$
of the foreign factor gives $o(\mu^3)=o(\mu^2 \Lambda)$. Every other contribution is already $o(\mu^2 \Lambda)$ with
one distance weight in dimension four.

For the core--exterior terms, put $t=\sqrt\mu+|d_{ij}|$. The potential of the type $\delta'$ exterior weight
on core $i$ is bounded by
$C\mu^{(n-2)/2+\delta'}\Phi_{n-4+\delta'}(t)$, where $\Phi_b(t)=1+t^{-b}$ for $b>0$, $1+|\log t|$ for $b=0$,
and $1$ for $b<0$. Multiplication by $M_\delta$ bounds the own-core pairing. The foreign-core part is
estimated by multiplying these bounds by the matrix of foreign factors, assigning the distance weight to each
factor in turn. The whole exterior pairing is bounded by
$C\mu^{n-2+\delta+\delta'}\Phi_{n-6+\delta+\delta'}(t)$. These radial bounds follow by splitting the
Newtonian integrals at distance $t$ from the relevant center, as in
Appendix~\ref{sec:single-weight-estimates}. For the $23$ row let $G^a$ denote the matrix of the bounds for
an own core of type $a$ paired with the exterior of type $1$. In the norm with weight $q=0,1$ we have
\begin{equation*}
\|G^a\|_q\leq C\mu^{n/2}M_a k^{\max\{1,n-3-q\}}(\log k)^2.
\end{equation*}
This follows from \eqref{eq:packing} with the coincident contribution absorbed in the same bound for $q=0$.
The total core--exterior bound with weight one is at most
$C(\|G^1\|_1+\sqrt\mu\|G^0\|_1+\mu\|G^0\|_0)$, and the exterior--exterior contribution is bounded by
$C\mu^n k^{\max\{1,n-5\}}(\log k)^2$. These terms are $O(\mu^{(n+3)/2}(\log k)^3)$ also when $n=4$.
For the correction without distance weights, use $Q^{01}$ and the products with $Q^{00}$,
$Q^{11}$ and the foreign rows. The dominant coincident bound for types $0,1$ is
$O(\mu^{\min\{n-2,(n+3)/2\}}\log k)$ with no logarithm at $n=4$. It is $O(\mu \Lambda)$. The mixed and exterior
pairings are bounded by the same radial estimates with weight zero. These give $o(\mu\Lambda)$ for the exterior
contributions in row $13$. Combining the estimates with one distance weight in row $23$
and no distance weight in row $13$ proves \eqref{eq:correction-mixed-bounds}.
Rotational and exchange symmetry give uniformity in the output site.

\end{proof}

\section{Raw interaction expansions and estimates}\label{sec:matrix-estimates}
We use the convention for $f$ and $f'$ introduced in Appendix~\ref{sec:single-weight-estimates}.
We estimate the raw entries
$n_{ij}^{\alpha\beta}=\mathcal B(Y_{\beta j},Y_{\alpha i})$ directly.
Throughout this appendix, $\delta_1=0$ and $\delta_\alpha=1$ for $\alpha\in\{0,2,\ldots,n\}$,
as in Appendix~\ref{sec:single-weight-estimates}.

For $j\in\{1,l\}$ for the chosen pair of satellite indices $1,l$ (with $1$ denoting the initial center of the
row), let $\mathbf q_j=(q_{0j},\ldots,q_{nj})$ and define
\begin{equation}
\label{eq:normalized-parameter-family}
\begin{aligned}
\lambda_j&:=\mu e^{\mu q_{0j}+\rho q_{1j}},
\\
\zeta_j&:=\xi_j+\mu\left[(\rho q_{0j}-\mu q_{1j})e_{1j}+\sum_{\alpha=2}^nq_{\alpha j}e_{\alpha j}\right],
\\
\mathcal U_j(\mathbf q_j)(x)&:=\left(\frac{2\lambda_j}{\lambda_j^2+|x-\zeta_j|^2}\right)^{\frac{n-2}{2}}.
\end{aligned}
\end{equation}
The geometric parameters $\rho,\xi_j$ are fixed in this family. Thus
\begin{equation*}
-\left.\partial_{q_{\alpha j}}\mathcal U_j\right|_{\mathbf q_j=0}=Y_{\alpha j},\qquad 0\leq\alpha\leq n.
\end{equation*}
Differentiating the pair interaction gives
\begin{equation}
\label{eq:normalized-exact-Hessian-identity}
\left.\partial_{q_{\alpha1}}\partial_{q_{\beta l}}\left(\gamma_n\int_{\mathbb R^n}\mathcal U_1\mathcal U_l^p\right)\right|_{\mathbf q_1=\mathbf q_l=0}=\int_{\mathbb R^n}f'(U_l)Y_{\alpha1}Y_{\beta l}.
\end{equation}
\begin{lemma}\label{lem:C2expansion}
The interaction has the $C^2$-expansion
\begin{align*}
 \int_{\mathbb R^n}
 \mathcal U_1(\mathbf q_1)\mathcal U_l(\mathbf q_l)^p
 &=
 \mathfrak c_n
 \bigl(
   \lambda_1(\mathbf q_1)\lambda_l(\mathbf q_l)
 \bigr)^{\frac{n-2}{2}}
 \left|
   \zeta_1(\mathbf q_1)-\zeta_l(\mathbf q_l)
 \right|^{2-n}
 +
 \mathscr E_{1l}(\mathbf q_1,\mathbf q_l),
\end{align*}
where $\mathfrak c_n:=2^{\frac{n-2}{2}}\int_{\mathbb R^n}U^p$ and
\begin{equation}
\label{eq:normalized-C2-pair-remainder}
 \left|
 \left.
 \partial_{q_{\alpha1}}
 \partial_{q_{\beta l}}
 \mathscr E_{1l}
 \right|_{\mathbf q_1=\mathbf q_l=0}
 \right|
 \leq
 C\mu^{n+\delta_\alpha+\delta_\beta}
 |d_l|^{-n-\delta_\alpha-\delta_\beta}.
\end{equation}
\end{lemma}

\begin{proof}
We suppress the parameter arguments in $\lambda_j$ and $\zeta_j$ and
set
\begin{equation*}
 D:=\frac{|\zeta_1-\zeta_l|^2+\lambda_1^2+\lambda_l^2}{2\lambda_1\lambda_l}.
\end{equation*}
In a fixed
small parameter neighborhood, $\lambda_1\asymp\lambda_l\asymp\mu$,
$|\zeta_1-\zeta_l|\asymp|d_l|$, and
$D\asymp|d_l|^2/\mu^2$.  Since $\mu/|d_l|=o(1)$ uniformly in $l$,
we may assume $D\geq2$.
The substitution $x=\zeta_l+\lambda_l y$, followed by stereographic
projection and a rotation of $\mathbb S^n$, gives the exact identity
\begin{equation}\label{eq:C2-hypergeometric-interaction}
 \int_{\mathbb R^n}\mathcal U_1\mathcal U_l^p\,dx=F_n(D):=\int_{\mathbb S^n}\bigl(D+\sqrt{D^2-1}\,\omega_{n+1}\bigr)^{-\frac{n-2}{2}}\,dS(\omega).
\end{equation}
We derive \eqref{eq:C2-hypergeometric-interaction} explicitly. Denote $z:=\zeta_l-\zeta_1$ and
$x=\zeta_l+\lambda_l y$. Then
\begin{align*}
\int_{\mathbb R^n}\mathcal U_1\mathcal U_l^p\,dx
&=\int_{\mathbb R^n}
\left(\frac{\mathcal U_1}{\mathcal U_l}\right)
\mathcal U_l^{p+1}\,dx
=\int_{\mathbb R^n}
\left(
\frac{\lambda_1^2+|z+\lambda_l y|^2}
{\lambda_1\lambda_l(1+|y|^2)}
\right)^{-\frac{n-2}{2}}U(y)^{p+1}\,dy.
\end{align*}

Use the following explicit stereographic coordinates
\begin{equation*}
\omega'=\frac{2y}{1+|y|^2}\in\mathbb R^n,\qquad
\omega_{n+1}=\frac{1-|y|^2}{1+|y|^2},\qquad
\omega=(\omega',\omega_{n+1})\in\mathbb S^n.
\end{equation*}
Moreover,
\begin{equation*}
dS(\omega)
=U(y)^{p+1}\,dy,\quad \frac1{1+|y|^2}=\frac{1+\omega_{n+1}}2,\qquad
\frac{|y|^2}{1+|y|^2}=\frac{1-\omega_{n+1}}2.
\end{equation*}
Expanding the square in the denominator therefore gives
\begin{align*}
\frac{\lambda_1^2+|z+\lambda_l y|^2}
{\lambda_1\lambda_l(1+|y|^2)}
&=\frac{(\lambda_1^2+|z|^2)(1+\omega_{n+1})
+\lambda_l^2(1-\omega_{n+1})}{2\lambda_1\lambda_l}
+\frac{z}{\lambda_1}\cdot\omega'
\\
&=D+v\cdot\omega,
\end{align*}
where
\begin{equation*}
v:=\left(\frac{z}{\lambda_1},
\frac{\lambda_1^2+|z|^2-\lambda_l^2}
{2\lambda_1\lambda_l}\right)\in\mathbb R^{n+1}.
\end{equation*}
In particular, the coefficient length is determined exactly:
\begin{align*}
D^2-|v|^2
&=\frac{(\lambda_1^2+|z|^2+\lambda_l^2)^2
-(\lambda_1^2+|z|^2-\lambda_l^2)^2
-4\lambda_l^2|z|^2}{4\lambda_1^2\lambda_l^2}
\\
&=\frac{4\lambda_l^2(\lambda_1^2+|z|^2)
-4\lambda_l^2|z|^2}{4\lambda_1^2\lambda_l^2}=1.
\end{align*}
Thus $|v|=\sqrt{D^2-1}$ and
\begin{equation*}
\int_{\mathbb R^n}\mathcal U_1\mathcal U_l^p\,dx
=\int_{\mathbb S^n}(D+v\cdot\omega)^{-\frac{n-2}{2}}\,dS(\omega).
\end{equation*}
Here $D>1$ for the separated bubbles under consideration. Choose
a rotation $\mathbb S^n$,  we can get \eqref{eq:C2-hypergeometric-interaction}.

Define $\varepsilon(D):=1-\sqrt{1-D^{-2}}$.  For $D\geq2$, we have
\begin{equation*}
 \varepsilon(D)\asymp D^{-2},\qquad |\varepsilon'(D)|\leq CD^{-3},\qquad |\varepsilon''(D)|\leq CD^{-4}.
\end{equation*}
Integrating over spherical slices and setting $u=1+\omega_{n+1}$
reduces the interaction to
\begin{equation}
\label{eq:C2-spherical-slice-representation}
 F_n(D)=D^{-\frac{n-2}{2}}\Phi_n(\varepsilon(D)),
\end{equation}
where
\begin{equation*}
 \Phi_n(\varepsilon):=|\mathbb S^{n-1}|\int_0^2\frac{[u(2-u)]^{\frac{n-2}{2}}}{[u+\varepsilon(1-u)]^{\frac{n-2}{2}}}\,du.
\end{equation*}
At $\varepsilon=0$, the singular factors cancel, and direct integration
gives
\begin{equation*}
 \Phi_n(0)=|\mathbb S^{n-1}|\int_0^2(2-u)^{\frac{n-2}{2}}\,du=2^{-\frac{n-2}{2}}\mathfrak c_n.
\end{equation*}
For the last equality, use
$\int_{\mathbb R^n}U^p=2^{\frac{n+2}{2}}|\mathbb S^{n-1}|/n$.

We now estimate the error caused by $\varepsilon>0$.  For
$0<\varepsilon\leq1/2$ and $0\leq u\leq2$, the denominator
$u+\varepsilon(1-u)$ is comparable to $u+\varepsilon$.
Differentiating under the integral sign therefore yields
\begin{align*}
 |\Phi_n'(\varepsilon)|
 &\leq C\int_0^2\frac{u^{\frac{n-2}{2}}}{(u+\varepsilon)^{\frac n2}}\,du
 \leq C(1+|\log\varepsilon|),
\\
 |\Phi_n''(\varepsilon)|
 &\leq C\int_0^2\frac{u^{\frac{n-2}{2}}}{(u+\varepsilon)^{\frac{n+2}{2}}}\,du
 \leq C\varepsilon^{-1}.
\end{align*}
Both estimates follow by splitting the integral at $u=\varepsilon$.
Dominated convergence gives continuity at $\varepsilon=0$;
integrating the first derivative estimate then gives
\begin{equation*}
 |\Phi_n(\varepsilon)-\Phi_n(0)|\leq C\varepsilon(1+|\log\varepsilon|).
\end{equation*}
Applying the ordinary product and chain rules to
\eqref{eq:C2-spherical-slice-representation}, we conclude that
\begin{align}
\label{eq:C2-spherical-scalar-remainder}
 \left|\frac{d^m}{dD^m}\left[F_n(D)-\mathfrak c_n(2D)^{-\frac{n-2}{2}}\right]\right|
 &\leq CD^{-\frac{n+2}{2}-m}(1+\log D)\leq CD^{-\frac n2-m}
\end{align}
for $D\geq2$ and $m = 0,1,2$.

We differentiate in the $Y$-basis parameters of \eqref{eq:normalized-parameter-family}.
At $\mathbf q_j=0$, their directions are
\begin{equation*}
\begin{aligned}
\partial_{q_{0j}}&=\mu^2\partial_{\lambda_j}+\mu\rho e_{1j}\cdot\nabla_{\zeta_j},
\\
\partial_{q_{1j}}&=\rho\mu\partial_{\lambda_j}-\mu^2 e_{1j}\cdot\nabla_{\zeta_j},
\\
\partial_{q_{\alpha j}}&=\mu e_{\alpha j}\cdot\nabla_{\zeta_j},\qquad 2\leq\alpha\leq n.
\end{aligned}
\end{equation*}
In a fixed parameter neighborhood, the coefficients of $\partial_{\lambda_j}$ in the first two
directions are $\mu\lambda_j$ and $\rho\lambda_j$, respectively.
The type $1$ direction costs a bounded factor.
Each other direction costs at most $C_n\mu/|d_l|$, since $|d_l|\leq2$.
Direct differentiation of $D$ therefore gives
\begin{align*}
 |\partial_{q_{\alpha 1}}D|+|\partial_{q_{\alpha l}}D|
 &\leq CD\left(\frac{\mu}{|d_l|}\right)^{\delta_\alpha},\qquad
 |\partial_{q_{\alpha1}}\partial_{q_{\beta l}}D|
 \leq CD\left(\frac{\mu}{|d_l|}\right)^{\delta_\alpha+\delta_\beta}.
\end{align*}
Using \eqref{eq:C2-spherical-scalar-remainder}, the chain rule gives
\begin{align*}
 &\left|\partial_{q_{\alpha1}}\partial_{q_{\beta l}}\left[F_n(D)-\mathfrak c_n(2D)^{-\frac{n-2}{2}}\right]\right|
\\
 &\qquad\leq C\left(D^{-\frac n2-2}D^2+D^{-\frac n2-1}D\right)\left(\frac{\mu}{|d_l|}\right)^{\delta_\alpha+\delta_\beta}
\leq C\mu^n|d_l|^{-n}\left(\frac{\mu}{|d_l|}\right)^{\delta_\alpha+\delta_\beta}.
\end{align*}

Finally, the leading term in the lemma differs from the scalar
leading term by the elementary identity
\begin{align*}
 &\mathfrak c_n(2D)^{-\frac{n-2}{2}}-\mathfrak c_n(\lambda_1\lambda_l)^{\frac{n-2}{2}}|\zeta_1-\zeta_l|^{2-n}
\\
 &\quad=-\frac{n-2}{2}\mathfrak c_n(\lambda_1\lambda_l)^{\frac{n-2}{2}}(\lambda_1^2+\lambda_l^2)\int_0^1\bigl[|\zeta_1-\zeta_l|^2+t(\lambda_1^2+\lambda_l^2)\bigr]^{-\frac n2}\,dt.
\end{align*}
The prefactor has size $\mu^n$ and the integral has size
$|d_l|^{-n}$.  A type $1$ derivative preserves these estimates.
Each type $0$ or type $2,\ldots,n$ derivative contributes at most
$C_n\mu/|d_l|$, by the parameter directions above.
The mixed parameter
derivative of this difference is therefore bounded by
$C\mu^n|d_l|^{-n}(\mu/|d_l|)^{\delta_\alpha+\delta_\beta}$ as well.
Adding the two bounds and setting $\mathbf q_1=\mathbf q_l=0$ yields
\begin{equation*}
 \left|\left.\partial_{q_{\alpha1}}\partial_{q_{\beta l}}\mathscr E_{1l}\right|_{\mathbf q_1=\mathbf q_l=0}\right|\leq C\mu^{n+\delta_\alpha+\delta_\beta}|d_l|^{-n-\delta_\alpha-\delta_\beta},
\end{equation*}
which proves \eqref{eq:normalized-C2-pair-remainder}.  Smoothness of
the spherical integral for $D>1$ also gives the asserted $C^2$
regularity.

\end{proof}

For a fixed initial satellite center, denote it by $1$ and write $d_l=d_{l1}$. For distinct centers the
Jacobi equation gives
\begin{equation}
\label{eq:normalized-pair-plus-potential}
\begin{aligned}
\mathcal B(Y_{\alpha1},Y_{\beta l})
&=\int_{\mathbb R^n}f'(U_l)Y_{\alpha1}Y_{\beta l}+\mathcal E_{1l}^{\alpha\beta},
\\
\mathcal E_{1l}^{\alpha\beta}
&:=\int_{\mathbb R^n}\bigl(f'(u_k)-f'(U_1)-f'(U_l)\bigr)Y_{\alpha1}Y_{\beta l}.
\end{aligned}
\end{equation}
\begin{lemma}
\label{lem:normalized-off-diagonal-matched-localization}
For $n\geq4$ and $0\leq\alpha,\beta\leq n$,
\begin{equation}
\label{eq:parity-refined-row-summed-potential-error}
\sum_{l=2}^{2k}|d_l|^{\delta_\alpha+\delta_\beta}|\mathcal E_{1l}^{\alpha \beta}|\leq C_n\eta_k\mu^{\frac{n-2}{2}+\delta_\alpha+\delta_\beta}.
\end{equation}
\end{lemma}
\begin{proof}
We use the direct residual and field bounds of Lemma~\ref{lem:residual-profiles-general}.
On bounded regions the fields satisfy
\begin{equation*}
|Y_{\alpha j}(x)|\leq\frac{C_n\mu^{\frac{n-2}{2}+\delta_\alpha}}{(\mu+r_j(x))^{n-2+\delta_\alpha}},
\qquad r_j(x)\leq4.
\end{equation*}

Step 1: On the two cores $B_{1,k}$ and $B_{l,k}$, apply
\eqref{eq:Y-field-local-bound} to the field centered in that core. By symmetry, we just show the bound in $B_{1,k}$.
Retaining the dimension dependence in \eqref{eq:profile-masses-general} gives
\begin{equation*}
\begin{aligned}
M_0&\leq C_n
\begin{cases}
\mu^2\log k,&n=4,
\\
\mu^{n/2},&n\geq5,
\end{cases}
&
M_1&\leq C_n
\begin{cases}
\mu^2,&n=4,
\\
\mu^3\log k,&n=5,
\\
\mu^{(n+1)/2},&n\geq6.
\end{cases}
\end{aligned}
\end{equation*}
The bounds \eqref{eq:single-weight-core-comparison} and
\eqref{eq:profile-masses-general} give
\begin{equation*}
\begin{aligned}
\sum_{l=2}^{2k}|d_l|^{\delta_\alpha+\delta_\beta}\int_{B_{1,k}}\mathcal W_{1,\delta_\alpha}|Y_{\beta l}|
&\leq C_n\mu^{\frac{n-2}{2}+\delta_\beta}M_{\delta_\alpha}\sum_{l=2}^{2k}|d_l|^{2-n+\delta_\alpha}
\\
&\leq C_n\eta_k\mu^{\frac{n-2}{2}+\delta_\alpha+\delta_\beta}.
\end{aligned}
\end{equation*}
For the last line, \eqref{eq:packing} bounds the distance sum by
$C_nk^{n-2-\delta_\alpha}$, except when $n=4$ and $\delta_\alpha=1$, where it is bounded by
$Ck\log k$. The logarithm in dimension five comes from $M_1$.

The additional potential in each core is also smaller than the stated
bound. Indeed, $f'(U_l)\leq C_n\mu^2|d_l|^{-4}$ on $B_{1,k}$ and
$\int_{B_{1,k}}|Y_{\alpha1}|\leq C_n\mu^{(n+\delta_\alpha)/2}$, so
\begin{align*}
\int_{B_{1,k}}f'(U_l)|Y_{\alpha1}Y_{\beta l}|\leq C_n\mu^{n+1+\delta_\alpha/2+\delta_\beta}|d_l|^{-n-2-\delta_\beta}.
\end{align*}
Then
\begin{equation*}
\begin{aligned}
\sum_{l=2}^{2k}|d_l|^{\delta_\alpha+\delta_\beta}\int_{B_{1,k}}f'(U_l)|Y_{\alpha1}Y_{\beta l}|\leq C_n\mu^{\frac n2+\delta_\alpha+\delta_\beta}.
\end{aligned}
\end{equation*}

Step 2: For $j\notin\{1,l\}$, the potential sum and the foreign-field bounds give
\begin{equation*}
\int_{B_{j,k}}\bigl|f'(u_k)-f'(U_1)-f'(U_l)\bigr||Y_{\alpha1}Y_{\beta l}|\leq C_n\mu^{n-2+\delta_\alpha+\delta_\beta}M_0|d_j|^{2-n-\delta_\alpha}|d_{lj}|^{2-n-\delta_\beta}.
\end{equation*}
Equivalently, this follows from the foreign-core bound for
$\mathcal W_{1,\delta_\alpha}$ in
\eqref{eq:single-weight-core-comparison}.
The triangle inequality $|d_l|\leq |d_j|+|d_{lj}|$ and \eqref{eq:packing} yield
\begin{equation*}
\begin{aligned}
&\sum_{l=2}^{2k}|d_l|^{\delta_\alpha+\delta_\beta}\sum_{j\notin\{1,l\}}|d_j|^{2-n-\delta_\alpha}|d_{lj}|^{2-n-\delta_\beta}
\\
&\quad\leq C_n\left(\sum_{j=2}^{2k}|d_j|^{2-n+\delta_\beta}\sum_{l=2}^{2k}|d_l|^{2-n-\delta_\beta}+\sum_{j=2}^{2k}|d_j|^{2-n-\delta_\alpha}\sum_{l=2}^{2k}|d_l|^{2-n+\delta_\alpha}\right)
\\
&\quad\leq C_n
\begin{cases}
k^4\log k,&n=4,
\\
k^{2n-4},&n\geq5.
\end{cases}
\end{aligned}
\end{equation*}
Using the bounds for $M_0$ above and $\mu\asymp k^{-2}$, the total contribution of these cores is at most
\begin{equation*}
C_n\mu^{n/2+\delta_\alpha+\delta_\beta}
\begin{cases}
(\log k)^2,&n=4,
\\
1,&n\geq5.
\end{cases}
\end{equation*}
This is bounded by $C_n\eta_k\mu^{(n-2)/2+\delta_\alpha+\delta_\beta}$;
in dimension four use $\sqrt\mu\log k=o(1)$.

Step 3: On $\Omega$, the exterior bound
\eqref{eq:single-weight-exterior-comparison} gives
\begin{equation}
\label{eq:normalized-weighted-convolution}
\int_\Omega\bigl|f'(u_k)-f'(U_1)-f'(U_l)\bigr||Y_{\alpha1}Y_{\beta l}|\leq C_n\mu^{n-2+\delta_\alpha+\delta_\beta}\left(1+\int_{|d_l|}^2t^{3-n-\delta_\alpha-\delta_\beta}\,dt\right).
\end{equation}
To verify this, use the far-field bound for $Y_{\beta l}$ and split
the resulting convolution into the balls of radius $|d_l|/2$ about
$\xi_1,\xi_l$ and their complement. The first ball contributes at most
$C_n|d_l|^{2-n-\delta_\beta}\int_0^{|d_l|}t^{1-\delta_\alpha}\,dt
=C_n|d_l|^{4-n-\delta_\alpha-\delta_\beta}$; the other ball is analogous.
On the complement, the radial integral is the one in
\eqref{eq:normalized-weighted-convolution}, and $|x|\geq4$ contributes a constant.
Indeed, the direct $Y$-field estimate at infinity and
$|f'(u_k)-f'(U_1)-f'(U_l)|\leq C_n(1+|x|)^{-4}$ bound that integrand by
$C_n\mu^{n-2+\delta_\alpha+\delta_\beta}(1+|x|)^{-2n}$.
This is integrable and includes the slower type $0$ tail. Consequently,
\begin{equation*}
\begin{aligned}
&\sum_{l=2}^{2k}|d_l|^{\delta_\alpha+\delta_\beta}\left(1+\int_{|d_l|}^2t^{3-n-\delta_\alpha-\delta_\beta}\,dt\right)
\leq C_n\begin{cases}
k,&n=4,
\\
k\log k,&n=5,
\\
k^{n-4},&n\geq6.
\end{cases}
\end{aligned}
\end{equation*}
For the logarithmic endpoint $n=4$, $\delta_\alpha=\delta_\beta=0$,
use $\sum_{j=1}^{\lfloor k/2\rfloor}\log(k/j)\leq Ck$.
After multiplication by $\mu^{n-2+\delta_\alpha+\delta_\beta}$, these three bounds are, respectively,
$C_n\mu^{(n-2)/2+\delta_\alpha+\delta_\beta}$ times $\sqrt\mu$, $\mu\log k$, and $\mu$.
They are bounded by $C_n\eta_k\mu^{(n-2)/2+\delta_\alpha+\delta_\beta}$.
Adding the core and exterior bounds proves
\eqref{eq:parity-refined-row-summed-potential-error}.

\end{proof}

\begin{lemma}
\label{lem:double-raw-weights}
For distinct satellite indices $i,j$, either choice of rings, and $2\leq\alpha,\beta\leq n$,
the raw entries satisfy
\begin{equation}\label{eq:double-raw-expansion}
\begin{aligned}
n_{ij}^{00}&=\mathfrak b_n\mu^n|d_{ij}|^{-n}+e_{ij}^{00},
\\
n_{ij}^{11}&=\frac{\mathfrak b_n\alpha_n\rho^2}{2}\mu^{n-2}|d_{ij}|^{2-n}+e_{ij}^{11},
\\
n_{ij}^{1\alpha}&=\mathfrak b_n\alpha_n\rho\mu^{n-1}(e_{\alpha j}\cdot d_{ij})|d_{ij}|^{-n}+e_{ij}^{1\alpha},
\\
n_{ij}^{\alpha1}&=-\mathfrak b_n\alpha_n\rho\mu^{n-1}(e_{\alpha i}\cdot d_{ij})|d_{ij}|^{-n}+e_{ij}^{\alpha1},
\\
n_{ij}^{\alpha\beta}&=\mathfrak b_n\mu^n|d_{ij}|^{-n}
\left(e_{\alpha i}\cdot e_{\beta j}
-n\frac{(e_{\alpha i}\cdot d_{ij})(e_{\beta j}\cdot d_{ij})}{|d_{ij}|^2}\right)+e_{ij}^{\alpha\beta}.
\end{aligned}
\end{equation}
The entries mixing type $0$ with any other type vanish by Kelvin parity, and we set
$e_{ij}^{0\alpha}=e_{ij}^{\alpha0}=0$ for $1\leq\alpha\leq n$.
With the weights and rates defined in Section~\ref{sec:transverse}, the errors satisfy,
for all types $\alpha,\beta$ and every satellite $i$,
\begin{equation}\label{eq:double-raw-weighted}
\sum_{\substack{1\leq j\leq2k\\j\ne i}}
|d_{ij}|^{\delta_\alpha+\delta_\beta}|e_{ij}^{\alpha\beta}|
\leq\eta_k\mu^{\delta_\alpha+\delta_\beta}\Lambda.
\end{equation}
For the opposite-ring part of a row, separation also gives
\begin{equation}\label{eq:double-cross-raw-unweighted}
\sum_{\substack{j=(\mathsf j,-\sigma)\\1\leq\mathsf j\leq k}}
\left(|e_{ij}^{00}|+\sum_{\alpha,\beta=2}^n|e_{ij}^{\alpha\beta}|\right)
\leq C_n\mu^2\Lambda
\begin{cases}
h^2,&n\geq5,
\\
h,&n=4,
\end{cases}
\qquad i=(\mathsf i,\sigma).
\end{equation}
The mixed rows additionally satisfy, uniformly in $i=(\mathsf i,\sigma)$,
\begin{equation}\label{eq:double-raw-mixed-bounds}
\begin{aligned}
\sum_{j\ne i}|n_{ij}^{13}|&\leq C_n\mu\Lambda,
\qquad 
\sum_{\substack{j=(\mathsf j,\sigma)\\j\ne i}}|d_{ij}|\,|e_{ij}^{23}|
=o(\mu^2\Lambda).
\end{aligned}
\end{equation}
\end{lemma}

\begin{proof}
Use the mixed parameter derivative identity \eqref{eq:normalized-exact-Hessian-identity} and
the $C^2$ expansion of Lemma~\ref{lem:C2expansion}.
Differentiating its principal two-bubble interaction in the local frames gives the following entries.
Two scale derivatives give $\mathfrak b_n\alpha_n\mu^{n-2}|d_{ij}|^{2-n}/2$.
The scale component $\rho Z_{0i}$ of $Y_{1i}$ gives the factor $\rho^2$ in $n_{ij}^{11}$,
and a scale derivative paired with a translation gives the two mixed formulas in
\eqref{eq:double-raw-expansion}. Two translation derivatives give its last formula.
The additional term $-\mu Z_{1i}$ in $Y_{1i}$ is included in the remainders.
For type $0$, use the parameter direction $(\mu^2,\mu\xi_i)$ in $(\lambda_i,\zeta_i)$
and the exact two-bubble identity of Lemma~\ref{lem:C2expansion}.
To see this explicitly, write the invariant in that identity as
\begin{equation*}
D=a_i a_j-b_i\cdot b_j,\qquad
a_i=\frac{1+\lambda_i^2+|\zeta_i|^2}{2\lambda_i},\qquad
b_i=\left(\frac{\zeta_i}{\lambda_i},\frac{1-\lambda_i^2-|\zeta_i|^2}{2\lambda_i}\right).
\end{equation*}
In the type $0$ parameter direction, the derivative of $a_i$ is zero and the derivative of
$b_i$ has only its last component, equal to $-1$. At the fixed parameters the last component
of $b_i$ is zero because $\mu^2+|\xi_i|^2=1$. Thus both first derivatives of $D$ vanish,
and its mixed derivative is $-1$. The $C^2$ expansion in Lemma~\ref{lem:C2expansion} gives
$\mathfrak b_n\mu^n|d_{ij}|^{-n}$, with additional error
$O_n(\mu^{n+2}|d_{ij}|^{-n-2})$, for either choice of rings.
Kelvin parity gives the stated vanishing of the mixed type $0$ entries.

For the error estimate, the decomposition \eqref{eq:normalized-pair-plus-potential}
separates the two-bubble pairing from the additional potential term.
The two-bubble remainder is bounded by \eqref{eq:normalized-C2-pair-remainder} in
Lemma~\ref{lem:C2expansion}. By \eqref{eq:packing}, its weighted row sum is at most
$C_n\mu^{n+\delta_\alpha+\delta_\beta}\sum_{j\ne i}|d_{ij}|^{-n}\leq C_n\mu^{n/2+\delta_\alpha+\delta_\beta}$.
The additional $-\mu Z_{1i}$ pieces of the type $1$ fields contribute at most
$C_n\mu^{3/2+\delta_\alpha+\delta_\beta}\Lambda$, by differentiation of the principal
interaction and \eqref{eq:packing}, and are smaller.
Lemma~\ref{lem:normalized-off-diagonal-matched-localization} bounds the additional potential term by
\eqref{eq:parity-refined-row-summed-potential-error}. Together these estimates bound each row of errors with distance weight
$|d_{ij}|^{\delta_\alpha+\delta_\beta}$ by
\begin{equation*}
C_n\mu^{\frac{n-2}{2}+\delta_\alpha+\delta_\beta}
\begin{cases}
\sqrt\mu\log k,&n=4,
\\
\mu\log k,&n=5,
\\
\mu,&n\geq6.
\end{cases}
\end{equation*}
The type $0$ two-bubble error
$O_n(\mu^{n+2}|d_{ij}|^{-n-2})$ is absorbed in this estimate by \eqref{eq:packing}.
The direct local and exterior bounds for $Y_{0i}$ in Lemma~\ref{lem:residual-profiles-general}
give the same weighted estimate for its additional far-field term.
Together with $\Lambda\asymp_n\mu^{(n-2)/2}$ and a sufficiently large dimensional constant in
$\eta_k$, this proves
\eqref{eq:double-raw-weighted} for the sum over both rings.

To obtain \eqref{eq:double-cross-raw-unweighted}, retain the separation $|d_{ij}|\geq h$
in the localized raw estimates. The matching-core residual, opposite potential, third-core,
exterior, and whole-space two-bubble errors are bounded, respectively, by
\begin{equation*}
\begin{gathered}
C_n\mu^{n/2}M_1kh^{2-n},\qquad
C_n\mu^{n+5/2}kh^{-n-2},\qquad
C_n\mu^nM_0k^nh^{2-n},
\\
C_n\mu^nk(1+h^{3-n}),\qquad C_n\mu^{n+2}kh^{-n-1}.
\end{gathered}
\end{equation*}
These follow from Lemma~\ref{lem:normalized-off-diagonal-matched-localization},
Lemma~\ref{lem:C2expansion}, and \eqref{eq:cross-principal-weighted-sums} with $q=0$.
Use $\mu^nkh^{1-n}\asymp\mu^2\Lambda$ to compare these contributions.
For $n\geq5$, \eqref{eq:profile-masses-general} gives
$M_0\leq C_n\mu^{n/2}\log k$ and $M_1\leq C_n\mu^{(n+1)/2}\log k$.
The two matching cores, the third cores, and the two-bubble remainder therefore have total row bound
\begin{equation}\label{eq:double-cross-raw-core-errors}
C_n\mu^2\Lambda\left(\sqrt\mu\,h\log k+\mu^{5/2}h^{-3}+(\mu/h)^2\right)
=o(h^2\mu^2\Lambda),\qquad n\geq5.
\end{equation}
Indeed, $\sqrt\mu/h\asymp k^{-2/(n-1)}$, so each term in parentheses is $o(h^2)$.
The exterior row is bounded by
\begin{equation*}
C_n\mu^nk(1+h^{3-n})\leq C_n\mu^2\Lambda(h^{n-1}+h^2)
\leq C_nh^2\mu^2\Lambda.
\end{equation*}
For $n=4$, the radial integrals give $M_0\leq C\mu^2\log k$ and $M_1\leq C\mu^2$.
The sum of all five row bounds is then at most
\begin{equation*}
C\mu^2\Lambda\left(h+\sqrt\mu\,h\log k+\mu^{5/2}h^{-3}+h^2+(\mu/h)^2\right)
\leq Ch\mu^2\Lambda,
\end{equation*}
using $h\asymp k^{-1/3}$ and $\mu\asymp k^{-2}$.
For type $0$, use the direct field and residual bounds of Lemma~\ref{lem:residual-profiles-general},
with \eqref{eq:Y-field-local-bound} on bounded regions and the stated decay at infinity.
They give the same core and exterior estimates.
This proves \eqref{eq:double-cross-raw-unweighted}.

It remains to prove \eqref{eq:double-raw-mixed-bounds}.
By rotational and exchange symmetry, take $i=(1,+)$.
For the same-ring $23$ error row, write $|d|=|d_{l1}|$ for $2\leq l\leq k$. The matching-core bound with one distance factor is
\begin{equation*}
 C\mu^{n/2}M_1\sum_{l=2}^k|d_{l1}|^{2-n}.
\end{equation*}
This is $o(\mu^2 \Lambda)$ for $n\geq5$. In dimension four, the bound \eqref{eq:four-core-normalization}
gives an $o(\mu^2)$ bound for the $L^1$ mass of the own-core translation residual, replacing
$M_1=O(\mu^2)$ in this estimate. Indeed, at scale $\mu$, the absolute residual multiplied by $\mu^2$
tends to zero on fixed balls and is bounded by $C(1+|y|)^{-5}$ on the whole core. Dominated convergence
applies in dimension four. Thus the matching-core term is $o(\mu^2 \Lambda)$ for every $n\geq4$.

For the opposite potential on the matching cores the row with one distance weight is bounded by
$C\mu^{n+5/2}\sum|d|^{-n-2}=O(\mu^{(n+3)/2})$. For third cores the distance factor is allocated by the
triangle inequality. The bound is $C\mu^n M_0 k^{2n-3}$, of size $O(\mu^{(n+3)/2}\log k)$. The exterior
row is bounded by $C\mu^n\sum_{l=2}^k(1+|d|^{3-n})=O(\mu^{(n+3)/2}\log k)$. The whole-space pair
error is bounded by $C\mu^{n+2}\sum_{l=2}^k|d|^{-n-1}=O(\mu^{(n+3)/2})$.

For $13$, the residual of type $0$ on its own core is paired with a foreign normal field. On the same ring
its value at the core center is bounded by $C\mu^{n/2}\tau |d|^{2-n}$. The Taylor difference is bounded by
$C\mu^{n/2+1}|y||d|^{-n}$. Integrating the type $0$ residual against $|y|$ costs at most
$C\mu^{n-2}R_k^{n-3}$, so this part is $O(\mu \Lambda)$. The type $1$ own-core term uses
$M_1\mu^{(n-2)/2}\sum|d|^{2-n}=O(\mu \Lambda)$. The third-core contribution is bounded by
$C\mu^{n-1}M_0 k^{2n-3}=o(\mu \Lambda)$, and the additional potential and exterior terms are smaller by the same
distance sums. The principal $13$ row has sum $O(\mu\tau\Lambda)$ on the same ring and
$O(\mu h\Lambda)$ on the opposite ring, by \eqref{eq:double-raw-expansion}
and \eqref{eq:packing}. The cross-ring error is bounded by
$C_n\eta_k\mu\Lambda/h=o(\mu\Lambda)$.
For the exterior contributions, the radial potential bounds in
Appendix~\ref{sec:single-weight-estimates} give
$O(\mu^{(n+3)/2}(\log k)^3)=o(\mu^2\Lambda)$ with one distance weight in
row $23$, and $o(\mu\Lambda)$ without a distance weight in row $13$.
These estimates prove \eqref{eq:double-raw-mixed-bounds}.

\end{proof}

\begin{lemma}
\label{lem:A11-diagonal-bound}
The type $1$ diagonal entry satisfies
\begin{equation}
\label{eq:diagonal-weight-bound}
|n^{11}_{11}|\leq C_n\begin{cases}
\mu^2\log k,&n=4,
\\
\mu^{n/2},&n\geq5.
\end{cases}
\end{equation}
In particular, $|n^{11}_{11}|=o(\Lambda)$.
\end{lemma}

\begin{proof}
The single-bubble Jacobi equation for $Y_{11}$ gives
\begin{equation*}
n_{11}^{11}=\int_{\mathbb R^n}\bigl(f'(u_k)-f'(U_1)\bigr)Y_{11}^2.
\end{equation*}
We estimate this integral directly.
Outside $B(\xi_1,\eta\sqrt\mu/2)$, use the type $1$ residual bound
$|L_kY_{11}|\leq C_n\mathcal W_{1,0}$ and the direct field bound of
Lemma~\ref{lem:residual-profiles-general}.
On a foreign core,
$|Y_{11}|\leq C_n\mu^{(n-2)/2}|d_j|^{2-n}$, so
\begin{equation*}
\sum_{j=2}^{2k}\int_{B_{j,k}}\mathcal W_{1,0}|Y_{11}|
\leq C_n\mu^{n-2}M_0\sum_{j=2}^{2k}|d_j|^{4-2n}
\leq C_nM_0.
\end{equation*}
The last inequality follows from \eqref{eq:packing}.
On the exterior, \eqref{eq:single-weight-exterior-comparison} gives
\begin{equation*}
\int_\Omega\mathcal W_{1,0}|Y_{11}|
\leq C_n\mu^{n-2}\left(1+\int_{\eta\sqrt\mu}^2t^{3-n}\,dt\right).
\end{equation*}
The portion of $B_{1,k}$ with $r_1\geq\eta\sqrt\mu/2$ is bounded by $C_n\mu^{n/2}$.
Together with the bound for $M_0$ in \eqref{eq:profile-masses-general}, these estimates give
\begin{equation*}
\int_{\{r_1\geq\eta\sqrt\mu/2\}}\mathcal W_{1,0}|Y_{11}|
\leq C_n\begin{cases}
\mu^2\log k,&n=4,
\\
\mu^{n/2},&n\geq5.
\end{cases}
\end{equation*}

On the remaining core put $x=\xi_1+\mu\mathcal R_1y$.
The background is $-U+\Theta_1$, and the rescaled field is
$\rho(\alpha_nU+y\cdot\nabla U)-\mu\partial_{y_1}U$.
Taylor expansion of $f'$ therefore gives the core integral as
\begin{equation*}
\begin{aligned}
&\int_{B_{R_k/2}}f''(-U)\Theta_1
 \bigl[\rho(\alpha_nU+y\cdot\nabla U)-\mu\partial_{y_1}U\bigr]^2
\\
&\qquad
+O_n\left(\int_{B_{R_k/2}}U^{p-3}\Theta_1^2
 \bigl[\rho(\alpha_nU+y\cdot\nabla U)-\mu\partial_{y_1}U\bigr]^2\right).
\end{aligned}
\end{equation*}
The quadratic remainder is bounded by
$C_n\mu^{n-2}\int_{B_{R_k/2}}(1+|y|)^{-4}\,dy$.
In the linear term, all contributions containing $\mu\partial_{y_1}U$ have size at most
$C_n\mu^{n/2}$, since $|\Theta_1|\leq C_n\mu^{(n-2)/2}$ and
\begin{equation*}
\int_{\mathbb R^n}U^{p-2}
\left(\bigl|\alpha_nU+y\cdot\nabla U\bigr|\,|\nabla U|+|\nabla U|^2\right)<\infty.
\end{equation*}
It remains to bound
$\rho^2\int_{B_{R_k/2}}f''(-U)\Theta_1(\alpha_nU+y\cdot\nabla U)^2$.

Use the explicit radial function
\begin{equation*}
Q_0(y):=
\frac{(n-2)2^{\frac{n-2}{2}}\bigl((n-2)-(n+2)|y|^2\bigr)}
{2(1+|y|^2)^{\frac{n+2}{2}}}.
\end{equation*}
Direct differentiation gives
\begin{equation*}
(\Delta+f'(U))Q_0=f''(-U)(\alpha_nU+y\cdot\nabla U)^2,
\qquad
|Q_0|+(1+|y|)|\nabla Q_0|\leq C_n(1+|y|)^{-n}.
\end{equation*}
Green's identity yields
\begin{equation*}
\begin{aligned}
\int_{B_{R_k/2}}\Theta_1f''(-U)(\alpha_nU+y\cdot\nabla U)^2
&=\int_{B_{R_k/2}}Q_0(\Delta+f'(U))\Theta_1
\\
&\quad+\int_{\partial B_{R_k/2}}
(\Theta_1\partial_\nu Q_0-Q_0\partial_\nu\Theta_1).
\end{aligned}
\end{equation*}
To estimate the boundary term, we first derive the gradient bound for $\Theta_1$.
The equations for $u_k$ and $U$ give
\begin{equation*}
\Delta\Theta_1+a(y)\Theta_1=0,\qquad a(y):=\int_0^1f'\bigl(-U(y)+t\Theta_1(y)\bigr)\,dt.
\end{equation*}
By \eqref{eq:ring-core-background-input}, $|a(y)|\leq C_nU(y)^{p-1}$ and
$\|\Theta_1\|_{L^\infty(B_{R_k})}\leq C_n\mu^{(n-2)/2}$. Interior estimates on balls of fixed radius
give $|\nabla\Theta_1(y)|\leq C_n\mu^{(n-2)/2}$ for $|y|\leq1$.
For $1\leq|y|\leq R_k/2$, apply the interior gradient estimate on
$B(y,|y|/4)\subset B_{R_k}$. Since $|a|\leq C_n|y|^{-4}$ on this ball,
\begin{equation*}
|\nabla\Theta_1(y)|\leq C_n\mu^{\frac{n-2}{2}}\bigl(|y|^{-1}+|y|^{-3}\bigr)\leq C_n\mu^{\frac{n-2}{2}}|y|^{-1}.
\end{equation*}
Combining these two estimates yields
\begin{equation*}
|\nabla\Theta_1(y)|\leq C_n\mu^{\frac{n-2}{2}}(1+|y|)^{-1},\qquad |y|\leq R_k/2.
\end{equation*}
Together with the background bound and the estimates for $Q_0$, this gives
\begin{equation*}
\left|\int_{\partial B_{R_k/2}}\bigl(\Theta_1\partial_\nu Q_0-Q_0\partial_\nu\Theta_1\bigr)\right|\leq C_n\mu^{\frac{n-2}{2}}R_k^{-2}\leq C_n\mu^{n/2}.
\end{equation*}
The background equation gives
$|(\Delta+f'(U))\Theta_1|\leq C_nU^{p-2}\Theta_1^2$.
Hence the volume term and the Taylor remainder are bounded by
\begin{equation*}
C_n\mu^{n-2}\int_{B_{R_k/2}}(1+|y|)^{-4}\,dy
\leq C_n\mu^{n/2}\bigl(1+\mathbf1_{\{n=4\}}\log k\bigr).
\end{equation*}
Combining the core and exterior bounds proves \eqref{eq:diagonal-weight-bound}.
Since $\Lambda\asymp\mu^{(n-2)/2}$, it also gives
$|n_{11}^{11}|=o(\Lambda)$.

\end{proof}

\section{Resonant case}\label{sec:double-resonant}

Recall that in Proposition \ref{prop:double-invertibility}, for a fixed frequency $m\geq2$, 
\[s^{33}_{m,+}-v_{m,+}^*P_{m,+}^{-1}v_{m,+} =\mathfrak b_n\mu^2\Lambda\bigl(n-1-m^2+o(1)\bigr).\]
This term vanishes when $m^2=n-1$, so the general $o(\mu^2\Lambda)$ error does not determine
invertibility. We therefore need to refine the estimates in Subsection \ref{subsec:double-type3} and  compute the next nonzero term, of order $\tau^2\mu^2\Lambda$.

Lemma~\ref{lem:resonant-normal-refinements} first refines the same-ring and opposite-ring
$33$ interactions at this scale. In the proof of Lemma~\ref{lem:resonant-schur}, we then derive
the sharper mixed-entry expansions and combine them with these refined coefficients to
evaluate the Schur complement. Its leading coefficient is strictly negative, which resolves
the resonant positive-character block.

For the scalar coordinate $\beta=4$, let
$B$, $\Gamma_j$ and $\Upsilon_j$ be the sums in the proof of Proposition~\ref{prop:scalar-gap},
and let $C_j^{33}=(M_j^{+-})_{33}$ be as in Lemma~\ref{lem:double-cross-diagonal-sums}.
With $h=2\tau$, set
\begin{equation*}
B_*:=\mathfrak b_n\mu^n\sum_{j=k+1}^{2k}|d_{1j}|^{-n},\qquad c_n:=\frac{n(n+2)}{8(n-2)}.
\end{equation*}
Recall that \eqref{eq:cross-zeroth} implies
\[B_*=(1+o(1))\mathfrak b_n\mu^2\Lambda/2.\]

\begin{lemma}\label{lem:resonant-normal-refinements}
Let $m\geq2$ be fixed with $m^2=n-1$. 
The same-ring $33$ interaction row satisfies
\begin{equation}\label{eq:resonant-same-ring}
\sum_{j=2}^ks^{33}_{1j}
\bigl(\cos(m\theta_j)-\cos\theta_j\bigr)
=(1-m^2)\Gamma_1+o(h^2B_*).
\end{equation}
Moreover, for every fixed nonnegative integer $j$,
\begin{equation}\label{eq:resonant-normal-coefficients}
\begin{aligned}
\frac{C_0^{33}+(n-2)B}{h^2B_*}
&=\frac{(n-2)^2}{4(n-3)}+\frac{2c_n(n-2)}{n-3}+o(1),
\\
\frac{C_j^{33}-C_0^{33}}{h^2B_*}
&=-\frac{j^2(4-n)}{2(n-3)}+o(1),
\\
\frac{\Upsilon_1}{h^2B_*}&=\frac1{2(n-3)}+o(1).
\end{aligned}
\end{equation}
\end{lemma}

\begin{proof}
Since $m\geq2$ and $m^2=n-1$, we have $n\geq5$. 
The required error scale is $h^2B_*\asymp h^2\mu^2\Lambda$.
For the same-ring $33$ and $44$ rows, take $2\leq j\leq k$. The $33$ and $44$ cases of \eqref{eq:double-corrected-expansion} yield
\begin{equation*}
\begin{aligned}
s_{1j}^{33}
&=\mathfrak b_n\mu^2(1+\alpha_n\tau^2\rho^{-2}\sigma_j)\kappa_j
+e_{1j}^{33}+t_{1j}^{33},
\\
s_{1j}^{44}
&=\mathfrak b_n\mu^2\kappa_j+e_{1j}^{44}+t_{1j}^{44}.
\end{aligned}
\end{equation*}
Recall $\Gamma_1=\sum_{j=2}^ks_{1j}^{44}\sigma_j$. 
For fixed $m$, Taylor expansion at angle zero gives
\begin{equation*}
\begin{aligned}
\cos(m\theta_j)-\cos\theta_j
&=(1-m^2)\sigma_j+O_m(\sigma_j^2),
\\
\bigl|\cos(m\theta_j)-\cos\theta_j\bigr|
&\leq C_m\sigma_j.
\end{aligned}
\end{equation*}
Thus
\begin{equation*}
\begin{aligned}
&\left|\sum_{j=2}^ks_{1j}^{33}
\bigl(\cos(m\theta_j)-\cos\theta_j\bigr)
-(1-m^2)\Gamma_1\right|
\leq C_{n,m}\mu^2(1+\tau^2)
\sum_{j=2}^k\sigma_j^2\kappa_j
+C_{n,m}\mu^3\Lambda(\log k)^4
\end{aligned}
\end{equation*}
where we have use $\sigma_j \asymp |d_{1j}|^2$ and \eqref{eq:pair-errors}. Since $\kappa_j=(2r^2)^{-n/2}\mu^{n-2}\sigma_j^{-n/2}$ and
$\Lambda=\sum_{j=2}^k\sigma_j\kappa_j\asymp \mu^{\frac{n - 2}{2}}$, 
\begin{align*}
    \sum_{j=2}^k\sigma_j^2\kappa_j \leq C_n \mu^{n - 2}\sum_{j = 2}^k\sigma_j^{2-\frac{n}{2}}\leq C_n \mu^{n - 2}\mu^{2-\frac{n}{2}}\log k \leq C_n \Lambda \mu\log k.
\end{align*}
Therefore
\begin{equation*}
\left|\sum_{j=2}^ks_{1j}^{33}
\bigl(\cos(m\theta_j)-\cos\theta_j\bigr)
-(1-m^2)\Gamma_1\right|\leq C_{n,m}\mu^3\Lambda(\log k)^4= o(h^2\mu^2\Lambda)=o(h^2B_*),
\end{equation*}
where the last inequality uses $\mu\asymp k^{-2}$ and $\tau\to0$.
Since $h=2\tau\asymp k^{-(n-3)/(n-1)}$,
\begin{equation*}
\frac{\mu(\log k)^4}{h^2}\asymp k^{-4/(n-1)}(\log k)^4\longrightarrow0.
\end{equation*}
Thus the error is $o(h^2\mu^2\Lambda)=o(h^2B_*)$, proving \eqref{eq:resonant-same-ring}.

For the opposite-ring $33$ and $44$ rows, \eqref{eq:double-cross-error-row} and the refined conclusions
following it give $o(h^2B_*)$ for the raw core terms, the two-bubble remainder, and the projected
corrections. The raw exterior integral is $O(h^2B_*)$ and contributes to the leading coefficient.

We compute the leading exterior integral next. For an opposite-ring input $k+1\leq j\leq2k$
and $\alpha\in\{3,4\}$, uniformly for $|\theta|\leq A h$
with $A$ fixed, the leading term is
\begin{equation}\label{eq:resonant-exterior}
\mathfrak b_n\mu^n c_n |d_{1j}|^{2-n}
\left(e_{\alpha1}\cdot e_{\alpha j}
-(n-2)\frac{(e_{\alpha1}\cdot d_{1j})(e_{\alpha j}\cdot d_{1j})}{|d_{1j}|^2}\right)
+o_A(\mu^n h^{2-n}).
\end{equation}
To see this, change coordinates to $x=\xi_1+h y$. On compact subsets away from the two limiting straight
lines through the centers, the satellite sum is $O(h^2)$ by the counting estimate, since
$k\mu^{(n-2)/2}h^{3-n}=O(h^2)$. The correction bounds in \eqref{eq:ring-core-correction-decay}
give $\widetilde\phi=o(1)$ on these sets, so $u_k\to1$ there, and
$p\gamma_n(U_1^{p-1}+U_j^{p-1})\to0$. The exterior region tends to the whole rescaled space outside those lines since
$\sqrt\mu/h\to0$. The two translation fields, divided by $2^{(n-2)/2}\mu^{n/2}h^{1-n}$, converge to
directional derivatives of the Newtonian powers centered at the two points. The potential on $\Omega$
is uniformly bounded. Since the two points stay separated, the integral of the absolute product on a
ball of radius $\delta$ about either point is $O(\delta)$, uniformly in the parameters.
Outside a ball of radius $R$ it is $O(R^{2-n})$, using the decay $|y|^{2-2n}$.
On the remaining region dominated convergence applies; the two limiting lines have measure zero.
Sending $\delta\downarrow0$ and $R\to\infty$ gives the limit, uniformly for $|\theta|\leq Ah$
by subsequence extraction. The inner product of the two directional derivatives is the mixed
derivative in the two centers of
\begin{equation*}
\int_{\mathbb R^n}|x-\xi_1|^{2-n}|x-\xi_j|^{2-n}\,dx
=\frac{(n-2)|\mathbb S^{n-1}|}{2(n-4)}|d_{1j}|^{4-n}.
\end{equation*}
This identity follows by applying $-\Delta$ in the displacement and using radiality and decay.
Differentiation in the two independent centers gives the tensor in \eqref{eq:resonant-exterior}. Its
constant follows from the limiting potential $p\gamma_n$ and $\mathfrak b_n=2^{n-2}(n-2)^2|\mathbb S^{n-1}|$. For $|\theta|>Ah$ the
exterior convolution estimate \eqref{eq:normalized-weighted-convolution} bounds the summed contribution
by $C\mu^n k (Ah)^{3-n}$ for $A\geq2$ fixed and large $k$. After division by $h^2B_*$ this tends to zero
as $A\to\infty$. The explicit model in \eqref{eq:resonant-exterior} has the same tail bound.
On $|\theta|\leq Ah$ there are $O_A(kh)$ grid points, so summing its uniform local remainder gives
$o_A(\mu^nkh^{3-n})=o_A(h^2B_*)$.
Thus the total error in replacing the exact exterior row by this model, divided by $h^2B_*$,
is bounded by $o_A(1)+C_nA^{3-n}$.
Taking $k\to\infty$ first and then $A\to\infty$ proves that the model approximation has row error
$o(h^2B_*)$.

We now calculate the finite sums. Represent $\theta=\theta_j$ in $[-\pi,\pi]$.
The center and frame definitions give
\begin{align*}
e_{31}\cdot e_{3j}
&
=1-\frac{\tau^2}{\rho^2}(1+\cos\theta_j),\qquad (e_{31}\cdot d_{1j})(e_{3j}\cdot d_{1j})
=\frac{r^2h^2}{\rho^2}\cos^4(\theta_j/2).
\end{align*}
For the $44$ entry, $e_{41}=e_{4j}=e_4$ and $d_{1j}$ has zero fourth component, so the corresponding
factors are $1$ and $0$. Set
\begin{equation*}
D(\theta)^2=|d_{1j}|^2=h^2+4r^2\sin^2(\theta/2),\qquad
w=\frac{2r\sin(\theta/2)}h.
\end{equation*}
Then $D(\theta)^2=h^2(1+w^2)$.

All the model sum-to-integral replacements below follow from
Lemma~\ref{lem:opposite-ring-quadrature}. The principal kernels satisfy
$\|D_\theta^NK_h\|_{L^1}+\|D_\theta^N(D^{-n})\|_{L^1}\leq C_{n,N}h^{1-n-N}$.
By \eqref{eq:angular-quadrature-error}, after multiplication by $\mathfrak b_n\mu^n$,
their quadrature errors are bounded by
$C_{n,N}B_*(kh)^{-N}$. Since $h\asymp k^{-(n-3)/(n-1)}$,
\begin{equation*}
\frac{(kh)^{-N}}{h^2}\asymp
k^{-\frac{2(N-n+3)}{n-1}}\longrightarrow0
\qquad\text{if }N>n-3.
\end{equation*}
Choosing such an integer $N$ makes every principal quadrature error $o(h^2B_*)$.
The estimate is uniform for $|m|\leq k/2$ and both grid offsets, and therefore also controls
the finite combinations of cosine sums used below.

For the exterior models in \eqref{eq:resonant-exterior}, remove the factor
$\mathfrak b_n\mu^nc_n$. The $33$ and $44$ kernels are, respectively,
\begin{equation*}
\begin{aligned}
&D^{2-n}\left(1-\frac{h^2}{4\rho^2}(1+\cos\theta)
-(n-2)\frac{r^2}{\rho^2}\left(\frac hD\right)^2\cos^4(\theta/2)\right),
\\
&D^{2-n}.
\end{aligned}
\end{equation*}
Their second derivatives have $L^1$ norm at most $C_nh^{1-n}$.
Applying \eqref{eq:angular-quadrature-error} with $N=2$ and restoring the prefactor bounds
their quadrature errors by
\begin{equation*}
C_n\mu^nkh^{3-n}(kh)^{-2}
\leq C_nh^2B_*(kh)^{-2}=o(h^2B_*).
\end{equation*}
Together with the exterior model approximation proved above, this justifies replacing all
exterior sums by their corresponding integrals at the required accuracy.

To express the coefficients as normalized integrals, define
\begin{equation*}
I_n:=\int_{\mathbb R}(1+w^2)^{-n/2}\,dw,\qquad
\langle a\rangle:=\frac1{I_n}\int_{\mathbb R}a(w)(1+w^2)^{-n/2}\,dw,
\end{equation*}
whenever the latter integral is absolutely convergent. This weight comes from the exact change of
variables
\begin{equation*}
D^{-n}\,d\theta
=\frac{h^{1-n}}r(1+w^2)^{-n/2}
\left(1-\frac{h^2w^2}{4r^2}\right)^{-1/2}\,dw,
\qquad |w|<\frac{2r}h.
\end{equation*}
The interval expands to $\mathbb R$ as $h\to0$.
Applying Lemma~\ref{lem:opposite-ring-quadrature} to the scalar sum and then using this change
of variables gives
\begin{equation*}
B_*=\frac{\mathfrak b_n\mu^nk}{2\pi r}h^{1-n}I_n(1+o(1)).
\end{equation*}
Thus division by $B_*$ turns each leading rescaled interaction integral into the average
$\langle a\rangle$.

We first compute the averages needed below. Since $n\geq5$, both
$w(1+w^2)^{-(n-2)/2}$ and $w(1+w^2)^{-n/2}$ vanish at infinity. Integration of their derivatives gives
\begin{equation*}
\begin{aligned}
0&=\frac1{I_n}\int_{\mathbb R}\frac{d}{dw}
\left[w(1+w^2)^{-(n-2)/2}\right]\,dw
=1-(n-3)\langle w^2\rangle,
\\
0&=\frac1{I_n}\int_{\mathbb R}\frac{d}{dw}
\left[w(1+w^2)^{-n/2}\right]\,dw
=1-n\left\langle\frac{w^2}{1+w^2}\right\rangle.
\end{aligned}
\end{equation*}
Using also $1/(1+w^2)=1-w^2/(1+w^2)$, we obtain
\begin{equation*}
\langle w^2\rangle=\frac1{n-3},\qquad
\left\langle\frac1{1+w^2}\right\rangle=\frac{n-1}{n},\qquad
\left\langle\frac{w^2}{1+w^2}\right\rangle=\frac1n.
\end{equation*}
In particular,
\begin{equation*}
\frac{\int_{\mathbb R}(1+w^2)^{-(n-2)/2}\,dw}{I_n}
=\langle1+w^2\rangle=\frac{n-2}{n-3}.
\end{equation*}

Consider first the principal part of $C_0^{33}+(n-2)B$. The $33$ kernel is $K_h$, and the
scalar $44$ kernel is $D^{-n}$, so their combination is
\begin{equation*}
\mathfrak b_n\mu^nD^{-n}
\left(n-1-\frac{h^2}{4\rho^2}(1+\cos\theta)
-\frac{nr^2h^2}{\rho^2D^2}\cos^4(\theta/2)\right).
\end{equation*}
To expand the bracket, use the exact identities
\begin{equation*}
\cos\theta=1-\frac{h^2w^2}{2r^2},\qquad
\cos^2(\theta/2)=1-\frac{h^2w^2}{4r^2},\qquad
\frac{r^2}{\rho^2}=1-\frac{h^2}{4\rho^2}.
\end{equation*}
For each fixed $w$, since $r,\rho\to1$, these give
\begin{equation*}
\begin{aligned}
e_{31}\cdot e_{3j}
&=1-\frac{h^2}{2}+o(h^2),
\\
\frac{n(e_{31}\cdot d_{1j})(e_{3j}\cdot d_{1j})}{D^2}
&=\frac{n}{1+w^2}\frac{r^2}{\rho^2}
\left(1-\frac{h^2w^2}{4r^2}\right)^2
\\
&=\frac{n}{1+w^2}
-h^2\frac{n(1/4+w^2/2)}{1+w^2}+o(h^2).
\end{aligned}
\end{equation*}
The leading bracket is $n-1-n/(1+w^2)$, and its normalized integral vanishes exactly:
\begin{equation*}
\left\langle n-1-\frac n{1+w^2}\right\rangle
=n-1-n\frac{n-1}{n}=0.
\end{equation*}
The order-$h^2$ coefficient of the bracket is
$-1/2+n(1/4+w^2/2)/(1+w^2)$. The Jacobian supplies a further factor
\begin{equation*}
\left(1-\frac{h^2w^2}{4r^2}\right)^{-1/2}
=1+\frac{h^2w^2}{8}+o(h^2)
\end{equation*}
for fixed $w$. Multiplying this factor by the leading bracket adds
$w^2[n-1-n/(1+w^2)]/8$ to the coefficient. Consequently, the principal contribution divided by
$h^2B_*$ has the following limit:
\begin{equation*}
\begin{aligned}
&-\frac12+n\left\langle\frac{1/4+w^2/2}{1+w^2}\right\rangle
+\frac18\left\langle w^2\left(n-1-\frac n{1+w^2}\right)\right\rangle
\\
&\quad=-\frac12+\frac{n-1}{4}+\frac12
+\frac18\left(\frac{n-1}{n-3}-1\right)
\\
&\quad=\frac{(n-2)^2}{4(n-3)}.
\end{aligned}
\end{equation*}
Only the leading asymptotic formula for $B_*$ is needed here, because the leading integral in the
numerator is zero.

We justify integrating the pointwise expansions as follows. Fix $0<\theta_0<\pi$ and first work on
$|\theta|<\theta_0$. On this region $h^2w^2/(4r^2)\leq\sin^2(\theta_0/2)<1$, and the exact formulas imply
\begin{equation*}
\begin{aligned}
\left|\frac{r^2}{\rho^2}
\left(1-\frac{h^2w^2}{4r^2}\right)^2-1\right|
&\leq Ch^2(1+w^2),
\\
\left|\left(1-\frac{h^2w^2}{4r^2}\right)^{-1/2}-1\right|
&\leq Ch^2w^2.
\end{aligned}
\end{equation*}
The first inequality, together with the factor $1/(1+w^2)$ in the displacement term, bounds the
change of the principal bracket divided by $h^2$ by a constant. The second controls the change of
the Jacobian. After subtracting the leading bracket, the full rescaled integrand divided by $h^2$
is therefore bounded by
\begin{equation*}
C(1+w^2)(1+w^2)^{-n/2}.
\end{equation*}
This is integrable for $n\geq5$, so dominated convergence applies. On $|\theta|\geq\theta_0$ the
principal kernels are uniformly bounded, and their contribution is $O(\mu^nk)$, hence
$O(h^{n-1})$ relative to $B_*$. The tail removed from the zero-average leading integral is bounded by
\begin{equation*}
C\int_{|w|\geq2r\sin(\theta_0/2)/h}(1+w^2)^{-n/2}\,dw=O(h^{n-1}).
\end{equation*}
Both errors are $o(h^2)$ relative to $B_*$, which completes the justification of the principal
coefficient.

For the exterior contribution, the tensor in \eqref{eq:resonant-exterior} has the coefficient
$n-2$ in its displacement term. For fixed $w$, its $33$ bracket tends to
$1-(n-2)/(1+w^2)$, while its $44$ bracket is $1$. Thus the combined bracket tends to
$n-1-(n-2)/(1+w^2)$. Moreover,
\begin{equation*}
D^{2-n}=h^2(1+w^2)D^{-n}.
\end{equation*}
The extra factor $1+w^2$ explains the different weight in the exterior calculation. The
convergence and tail estimates proved above give its coefficient, in units of $h^2B_*$, as
\begin{equation*}
\begin{aligned}
c_n\left\langle(1+w^2)\left(n-1-\frac{n-2}{1+w^2}\right)\right\rangle
&=c_n\bigl((n-1)\langle1+w^2\rangle-(n-2)\bigr)
\\
&=c_n\left(\frac{(n-1)(n-2)}{n-3}-(n-2)\right)
\\
&=\frac{2c_n(n-2)}{n-3}.
\end{aligned}
\end{equation*}
Adding this to the principal coefficient and using the $o(h^2B_*)$ bounds for the remaining
terms proves the first line of \eqref{eq:resonant-normal-coefficients}.

For the two frequency-difference formulas, we first show that the exterior contribution becomes
$o(h^2B_*)$. The relevant weights are $\cos(j\theta)-1$ and $1-\cos\theta$. On $|\theta|\leq Ah$,
each is $O_j(A^2h^2)$, so its product with the exterior row has size $O_j(A^2h^4B_*)$.
On the complement, the exterior tail estimate gives a bound $C_nA^{3-n}h^2B_*$, since the weights
are bounded. Taking $k\to\infty$ with $A$ fixed and then $A\to\infty$ proves the assertion.
The raw core terms, two-bubble remainder and projected corrections are already $o(h^2B_*)$,
and multiplication by either bounded weight preserves that estimate.

It remains to evaluate the principal frequency differences. For fixed $j$ and $w$,
\begin{equation*}
\frac{\cos(j\theta)-1}{h^2}\longrightarrow-\frac{j^2w^2}{2},
\qquad
\frac{|\cos(j\theta)-1|}{h^2}\leq C_jw^2.
\end{equation*}
The bound follows from $1-\cos(j\theta)\leq j^2(1-\cos\theta)$ and
$1-\cos\theta=h^2w^2/(2r^2)$. Since $w^2(1+w^2)^{-n/2}$ is integrable, the leading $33$
bracket $1-n/(1+w^2)$ gives
\begin{equation*}
\begin{aligned}
\frac{C_j^{33}-C_0^{33}}{h^2B_*}
&=-\frac{j^2}{2}
\left\langle w^2\left(1-\frac n{1+w^2}\right)\right\rangle+o(1)
\\
&=-\frac{j^2}{2}\left(\frac1{n-3}-1\right)+o(1)
\\
&=-\frac{j^2(4-n)}{2(n-3)}+o(1).
\end{aligned}
\end{equation*}
Finally, the principal scalar $44$ bracket is $1$, and the exact identity
$1-\cos\theta=h^2w^2/(2r^2)$ yields
\begin{equation*}
\frac{\Upsilon_1}{h^2B_*}
=\frac1{2r^2}\langle w^2\rangle+o(1)
=\frac1{2(n-3)}+o(1).
\end{equation*}
These are the remaining two lines of \eqref{eq:resonant-normal-coefficients}.

\end{proof}

\begin{lemma}\label{lem:resonant-schur}
Let $m\geq2$ be fixed and $m^2=n-1$. Then the positive-character Schur complement satisfies
\begin{equation}\label{eq:resonant-schur-asymptotic}
s^{33}_{m,+}-v_{m,+}^*P_{m,+}^{-1}v_{m,+}
=-\frac{\mathfrak b_n(n^2+3n-6)}{4(n-3)}\,h^2\mu^2\Lambda+o(h^2\mu^2 \Lambda),
\qquad h=2\tau .
\end{equation}
Here $v_{m,\epsilon}=(s^{13}_{m,\epsilon},s^{23}_{m,\epsilon})^{T}$.
\end{lemma}

\begin{proof}
At resonance the leading term
$\mathfrak b_n\mu^2\Lambda(n-1-m^2)$ in the positive-character normal entry vanishes.
We must therefore compute the Schur complement to order $\tau^2\mu^2\Lambda$.
The mixed entries are needed to first order in $\tau$, since they enter quadratically in
$v_{m,+}^*P_{m,+}^{-1}v_{m,+}$.
Use $B_*$, $c_n$ and the normalized averages from
Lemma~\ref{lem:resonant-normal-refinements}. Since $m\geq2$ and $m^2=n-1$, we have $n\geq5$.
In particular, $\eta_k+\varepsilon_k\leq C_n\mu(\log k)^4$, and the parameter scales give
\begin{equation*}
\begin{aligned}
\frac{\eta_k+\varepsilon_k}{h^2}
&\leq C_nk^{-4/(n-1)}(\log k)^4\longrightarrow0,
\\
\frac{\eta_k+\varepsilon_k}{\sqrt\mu\,\tau}
&\leq C_nk^{-2/(n-1)}(\log k)^4\longrightarrow0.
\end{aligned}
\end{equation*}
Also $\eta_k+\varepsilon_k=o(\tau)$, because $h^2=o(\tau)$.
These comparisons allow us to obtain all the mixed-row error estimates below directly from
\eqref{eq:pair-errors}.

Fix a positive frequency $q$ independent of $k$.
For the same-ring $13$ row, the principal entry in \eqref{eq:double-corrected-expansion} has size
$O_n(\mu\tau\sigma_j\kappa_j)$.
The cosine difference satisfies
$|\cos(q\theta_j)-\cos\theta_j|\leq C_q\sigma_j$.
Thus its principal frequency difference is bounded by
\begin{equation*}
C_{n,q}\mu\tau\sum_{j=2}^k\sigma_j^2\kappa_j
\leq C_{n,q}\mu^2\Lambda\tau\log k=o(\mu\Lambda\tau),
\end{equation*}
using the second-moment estimate proved in Lemma~\ref{lem:resonant-normal-refinements}.
For $2\leq j\leq k$, the same cosine difference is at most
$C_q|d_{1j}|^2\leq C_q|d_{1j}|$ after changing the constant.
The first-distance error bound \eqref{eq:pair-errors} therefore contributes at most
$C_{n,q}(\eta_k+\varepsilon_k)\mu\Lambda=o(\mu\Lambda\tau)$.
Adding the principal and error terms gives
\begin{equation*}
\sum_{j=2}^ks^{13}_{1j}
\bigl(\cos(q\theta_j)-\cos\theta_j\bigr)
=o(\mu\Lambda\tau).
\end{equation*}

For the opposite ring, take $k+1\leq j\leq2k$, represent
$\theta=\theta_j$ in $[-\pi,\pi]$, and set $D(\theta)=|d_{1j}|$.
The exact principal entry from \eqref{eq:double-corrected-expansion} is
\begin{equation*}
\begin{aligned}
\mathring{s}_{1j}^{13}
&=\mathfrak b_n\alpha_n\rho\mu^{n-1}
(e_{3j}\cdot d_{1j})D^{-n}
\\
&=\mathfrak b_n\alpha_n r h\mu^{n-1}
\cos^2(\theta/2)D^{-n}.
\end{aligned}
\end{equation*}
The second derivative of $h\cos^2(\theta/2)D^{-n}$ has $L^1$ norm at most $C_nh^{-n}$.
After restoring its prefactor $\mathfrak b_n\alpha_n r\mu^{n-1}$,
\eqref{eq:angular-quadrature-error} with $N=2$ gives quadrature error
$O_n(\mu\Lambda h(kh)^{-2})=o(\mu\Lambda\tau)$.
In the resulting integrals, the substitution $t=r\theta/h$ and dominated convergence give,
for fixed $q$,
\begin{equation*}
\frac{\int_{-\pi}^{\pi}D(\theta)^{-n}\cos^2(\theta/2)\cos(q\theta)\,d\theta}
{\int_{-\pi}^{\pi}D(\theta)^{-n}\,d\theta}
\longrightarrow1.
\end{equation*}
The total opposite-ring error in this row is bounded by
$C_n(\eta_k+\varepsilon_k)\mu\Lambda/h=o(\mu\Lambda\tau)$, by
\eqref{eq:pair-errors} and $D\geq h$. Consequently,
\begin{equation*}
\begin{aligned}
\sum_{j=k+1}^{2k}s^{13}_{1j}\cos(q\theta_j)
&=\frac{\alpha_n r h}{\mu}B_*(1+o(1))
=(\alpha_n+o(1))\mathfrak b_n\mu\Lambda\tau.
\end{aligned}
\end{equation*}
The input normal field has exchange sign $E_{33}=-1$. The Fourier formula for the $13$ entry
therefore gives the exact subtraction
\begin{equation*}
\begin{aligned}
s^{13}_{m,+}-s^{13}_{1,-}
&=\sum_{j=2}^ks^{13}_{1j}
\bigl(\cos(m\theta_j)-\cos\theta_j\bigr)-\sum_{j=k+1}^{2k}s^{13}_{1j}
\bigl(\cos(m\theta_j)+\cos\theta_j\bigr)
\\
&=-2\mathfrak b_n\alpha_n\mu\Lambda\tau+o(\mu\Lambda\tau).
\end{aligned}
\end{equation*}
In particular, the common term $s^{13}_{11}$ cancels from this subtraction.

We next compute the $23$ entry. Its principal same-ring sine sum is
\begin{equation*}
\frac{i\mathfrak b_n\alpha_n\mu^2\tau}{\rho}
\sum_{j=2}^k\sin\theta_j\sin(q\theta_j)\kappa_j.
\end{equation*}
The weights $\sigma_j\kappa_j/\Lambda$ have total mass one and concentrate
at angle zero. Since
$\sin\theta\sin(q\theta)/(1-\cos\theta)\to2q$, this sum is
$i(2\alpha_nq+o(1))\mathfrak b_n\mu^2\Lambda\tau$.
To control the error, use $|\sin(q\theta)|\leq C_q|d_{1j}|$.
The same-ring separation is at least $C_n^{-1}\sqrt\mu$, while the opposite-ring separation is at
least $h$. Removing one of the two distance weights in \eqref{eq:pair-errors} therefore bounds
the two sine-weighted error sums, respectively, by
\begin{equation*}
C_{n,q}\frac{\eta_k+\varepsilon_k}{\sqrt\mu}\mu^2\Lambda
=o(\mu^2\Lambda\tau),
\qquad
C_{n,q}\frac{\eta_k+\varepsilon_k}{h}\mu^2\Lambda
=o(\mu^2\Lambda\tau).
\end{equation*}

For the opposite-ring principal $23$ entry, the frame formulas give
\begin{equation*}
\mathring{s}_{1j}^{23}
=\mathfrak b_n\mu^nD^{-n}
\left(\frac{\tau}{\rho}\sin\theta
+\frac{nr^2h}{\rho D^2}\sin\theta\cos^2(\theta/2)\right).
\end{equation*}
After multiplication by $i\sin(q\theta)$, the first term has sum
$O_{n,q}(\tau h^2B_*)=o(\mu^2\Lambda\tau)$, by
\eqref{eq:cross-principal-weighted-sums} with angular weight $\theta^2$.
For the second term, at fixed $w=2r\sin(\theta/2)/h$,
\begin{equation*}
\frac{r^2\sin\theta\sin(q\theta)\cos^2(\theta/2)}{D^2}
\longrightarrow \frac{q w^2}{1+w^2}.
\end{equation*}
To pass from its sum to an integral, apply Lemma~\ref{lem:opposite-ring-quadrature} to
$h\sin\theta\cos^2(\theta/2)D^{-n-2}$, whose $N$th derivative has $L^1$ norm at most
$C_{n,N}h^{1-n-N}$.
For any integer $N>n-3$, the quadrature error after multiplication by its prefactor is bounded by
\begin{equation*}
C_{n,N}\mu^2\Lambda(kh)^{-N}
=o(h^2B_*)=o(\mu^2\Lambda\tau).
\end{equation*}
The displayed quotient is uniformly bounded for fixed $q$, so dominated convergence applies to
the resulting rescaled integral. Using the average
$\langle w^2/(1+w^2)\rangle=1/n$ from
Lemma~\ref{lem:resonant-normal-refinements}, and adding the entry errors estimated above, yields
\begin{equation*}
\begin{aligned}
i\sum_{j=k+1}^{2k}s^{23}_{1j}\sin(q\theta_j)
&=\frac{i n q h}{\rho}B_*
\left\langle\frac{w^2}{1+w^2}\right\rangle+o(hB_*)
\\
&=i(q+o(1))\mathfrak b_n\mu^2\Lambda\tau.
\end{aligned}
\end{equation*}
Combining the same-ring sum with $-\epsilon$ times the opposite-ring sum gives
\begin{equation}\label{eq:resonant-mixed-23}
s^{23}_{q,\epsilon}
=i q(n-2-\epsilon)\mathfrak b_n\mu^2\Lambda\tau+o(\mu^2\Lambda\tau).
\end{equation}

We now use the exact geometric kernel at frequency $1$ in the negative character to calibrate
the mixed entry and determine $s^{33}_{1,-}$. The proof of
Lemma~\ref{lem:double-geometric-coefficients} gives the
normalized vector
\begin{equation*}
g_3=1,\qquad g_1=o(\mu\tau),\qquad
g_2=-\frac{i\tau}{\rho}+o(\mu^{\alpha_n})=-i\tau+o(\tau).
\end{equation*}
Here $\mu^{\alpha_n}=o(\tau)$ for $n\geq5$. Equation
\eqref{eq:double-geometric-calibration}, together with
$s^{11}_{1,-}=O(\Lambda)$ and
$s^{12}_{1,-}=-2i\mathfrak b_n\alpha_n\mu\Lambda+o(\mu\Lambda)$, gives
\begin{equation*}
\begin{aligned}
s^{13}_{1,-}
&=-s^{11}_{1,-}g_1-s^{12}_{1,-}g_2=2\mathfrak b_n\alpha_n\mu\Lambda\tau+o(\mu\Lambda\tau).
\end{aligned}
\end{equation*}
This cancels the opposite-ring difference computed above, so
\begin{equation*}
s^{13}_{m,+}
=s^{13}_{1,-}-2\mathfrak b_n\alpha_n\mu\Lambda\tau+o(\mu\Lambda\tau)
=o(\mu\Lambda\tau).
\end{equation*}
Next, \eqref{eq:resonant-mixed-23} at $(q,\epsilon)=(1,-1)$ gives
$s^{23}_{1,-}=i(n-1)\mathfrak b_n\mu^2\Lambda\tau+o(\mu^2\Lambda\tau)$.
In \eqref{eq:double-normal-calibration}, the product
$\overline{s^{13}_{1,-}}g_1$ is $o(\mu^2\Lambda\tau^2)$. The other product therefore determines
the required normal entry:
\begin{equation*}
\begin{aligned}
s^{33}_{1,-}
&=-\overline{s^{13}_{1,-}}g_1-\overline{s^{23}_{1,-}}g_2=(n-1)\mathfrak b_n\mu^2\Lambda\tau^2+o(\mu^2\Lambda\tau^2).
\end{aligned}
\end{equation*}
This determines the normal symbol entry to the same order as the Schur correction.

We next compute that correction. The concentration of
$\sigma_j\kappa_j/\Lambda$ at angle zero gives, for fixed $m$,
\begin{equation*}
\frac{B_m}{\Lambda}\longrightarrow1,\qquad
\frac{A_m}{\Lambda}\longrightarrow2m,\qquad
\frac{C_m}{\Lambda}\longrightarrow(n-1)m^2.
\end{equation*}
Indeed, after division by $\sigma_j$ the factors in the last two sums tend to $2m$
and $(n-1)m^2$, respectively. Substitution into \eqref{eq:double-planar-entries} gives
\begin{equation*}
\begin{aligned}
s^{11}_{m,+}&=(\alpha_n+o(1))\mathfrak b_n\Lambda,
\\
s^{12}_{m,+}&=(-2i\alpha_n m+o(1))\mathfrak b_n\mu\Lambda,
\\
s^{22}_{m,+}&=((n-1)m^2+o(1))\mathfrak b_n\mu^2\Lambda.
\end{aligned}
\end{equation*}
Since $\alpha_n=(n-2)/2$, eliminating coordinate $1$ from this planar block yields
\begin{equation*}
\begin{aligned}
s^{22}_{m,+}-\frac{|s^{12}_{m,+}|^2}{s^{11}_{m,+}}
&=\bigl(n-1-4\alpha_n+o(1)\bigr)\mathfrak b_n m^2\mu^2\Lambda
\\
&=-(n-3+o(1))\mathfrak b_n m^2\mu^2\Lambda.
\end{aligned}
\end{equation*}
For a Hermitian matrix of order two, the inverse formula gives the exact identity
\begin{equation*}
\begin{aligned}
v_{m,+}^*P_{m,+}^{-1}v_{m,+}
&=\frac{|s^{13}_{m,+}|^2}{s^{11}_{m,+}}
+\frac{\left|s^{23}_{m,+}
-\overline{s^{12}_{m,+}}s^{13}_{m,+}/s^{11}_{m,+}\right|^2}
{s^{22}_{m,+}-|s^{12}_{m,+}|^2/s^{11}_{m,+}}.
\end{aligned}
\end{equation*}
The first term is $o(\mu^2\Lambda\tau^2)$. Also
\begin{equation*}
\frac{\overline{s^{12}_{m,+}}s^{13}_{m,+}}{s^{11}_{m,+}}
=o(\mu^2\Lambda\tau),
\end{equation*}
so the second numerator is determined by
$s^{23}_{m,+}=im(n-3)\mathfrak b_n\mu^2\Lambda\tau+o(\mu^2\Lambda\tau)$.
Consequently,
\begin{equation*}
\begin{aligned}
v_{m,+}^*P_{m,+}^{-1}v_{m,+}
&=\frac{m^2(n-3)^2\mathfrak b_n^2\mu^4\Lambda^2\tau^2(1+o(1))}
{-(n-3)m^2\mathfrak b_n\mu^2\Lambda(1+o(1))}
+o(\mu^2\Lambda\tau^2)
\\
&=-(n-3)\mathfrak b_n\mu^2\Lambda\tau^2+o(\mu^2\Lambda\tau^2).
\end{aligned}
\end{equation*}

It remains to determine the change in the normal entry from $(1,-1)$ to $(m,+1)$.
The common term $s^{33}_{11}$ cancels in this subtraction. The same-ring difference is given by
\eqref{eq:resonant-same-ring}, and the opposite-ring terms have opposite exchange signs. Thus
\begin{equation*}
\begin{aligned}
s^{33}_{m,+}-s^{33}_{1,-}
&=(1-m^2)\Gamma_1-C_m^{33}-C_1^{33}+o(h^2B_*)
\\
&=(n-2)\Upsilon_1
-\bigl(C_m^{33}+C_1^{33}+2(n-2)B\bigr)+o(h^2B_*).
\end{aligned}
\end{equation*}
The second line uses $1-m^2=-(n-2)$ and the exact geometric identity
$\Gamma_1=2B-\Upsilon_1$. To apply Lemma~\ref{lem:resonant-normal-refinements}, write
\begin{equation*}
\begin{aligned}
C_m^{33}+C_1^{33}+2(n-2)B
&=2\bigl(C_0^{33}+(n-2)B\bigr)
\\
&\quad+(C_m^{33}-C_0^{33})+(C_1^{33}-C_0^{33}).
\end{aligned}
\end{equation*}
The first term contains the frequency-independent cancellation, and the other two contain the
frequency differences. Since $m^2+1=n$, \eqref{eq:resonant-normal-coefficients} gives
\begin{equation*}
\begin{aligned}
\frac{C_m^{33}+C_1^{33}+2(n-2)B}{h^2B_*}
&=\frac{(n-2)^2}{2(n-3)}+\frac{4c_n(n-2)}{n-3}
-\frac{n(4-n)}{2(n-3)}+o(1).
\end{aligned}
\end{equation*}
Together with the formula for $\Upsilon_1$, this yields
\begin{equation*}
\begin{aligned}
\frac{s^{33}_{m,+}-s^{33}_{1,-}}{h^2B_*}
&=\frac{n-2}{2(n-3)}-\frac{(n-2)^2}{2(n-3)}
-\frac{4c_n(n-2)}{n-3}
+\frac{n(4-n)}{2(n-3)}+o(1).
\end{aligned}
\end{equation*}
Finally, $h=2\tau$ and $B_*=(1+o(1))\mathfrak b_n\mu^2\Lambda/2$ imply
\begin{equation*}
\begin{aligned}
s^{33}_{1,-}-v_{m,+}^*P_{m,+}^{-1}v_{m,+}
&=\bigl((n-1)+(n-3)+o(1)\bigr)\mathfrak b_n\mu^2\Lambda\tau^2
\\
&=(n-2+o(1))h^2B_*.
\end{aligned}
\end{equation*}
Adding the last two formulas gives the coefficient of $h^2B_*$ in the full Schur complement.
Substituting $c_n=n(n+2)/(8(n-2))$, that coefficient is
\begin{equation*}
\begin{aligned}
&(n-2)+\frac{n-2}{2(n-3)}
-\frac{(n-2)^2}{2(n-3)}-\frac{4c_n(n-2)}{n-3}
+\frac{n(4-n)}{2(n-3)}
=-\frac{n^2+3n-6}{2(n-3)}.
\end{aligned}
\end{equation*}
Since $h^2B_*=(1+o(1))\mathfrak b_n h^2\mu^2\Lambda/2$, this is precisely
\eqref{eq:resonant-schur-asymptotic}.

\end{proof}

\end{document}